\documentclass{article}
\usepackage[margin=2cm]{geometry}
\usepackage{graphicx}
\usepackage{amsmath}
\usepackage{amssymb}
\usepackage{dsfont}
\usepackage{amsthm}
\usepackage{bbm}
\usepackage{hyperref}
\usepackage{physics}
\usepackage{xcolor}
\usepackage[normalem]{ulem}
\usepackage{cancel}

\usepackage{algpseudocode}
\usepackage{algorithm}
\usepackage{bm}

\newtheorem{definition}{Definition}
\newtheorem{lemma}{Lemma}
\newtheorem{proposition}{Proposition}
\newtheorem{cor}{Corollary}
\newtheorem{theorem}{Theorem}
\newtheorem{remark}{Remark}

\DeclareMathOperator{\deltao}{\delta_0}
\DeclareMathOperator{\deltaF}{\delta_F}
\DeclareMathOperator{\elll}{ell}

\newcommand{\balpha}{\boldsymbol{\alpha}}
\newcommand{\bx}{\boldsymbol{x}}
\newcommand{\bgamma}{\boldsymbol{\gamma}}
\newcommand{\bnu}{\boldsymbol{\nu}}
\newcommand{\Q}{\mathbb{Q}}
\newcommand{\R}{\mathbb{R}}
\renewcommand{\L}{{\mathcal{L}}_{\bx}}
\DeclareMathOperator{\Id}{Id}

\newcommand{\Ppt}{\Pi^{\partial_t^2}}
\newcommand{\Pg}{\Pi^{\L}}

\newcommand{\bh}{\boldsymbol{h}}

\newcommand{\A}{\mathcal{A}}
\newcommand{\cL}{\mathcal{L}}
\newcommand{\cP}{\mathcal{P}}
\newcommand{\cD}{\mathcal{D}}
\newcommand{\N}{\mathbb{N}}
\newcommand{\V}{\mathcal{V}}

\newcommand{\bv}{\mathbf{v}}

\newcommand{\Vx}{V_{h_{\bx}}^{p_{\bx}}(\Omega)}
\newcommand{\Vt}{V_{h_t}^{p_t}(0,T)}

\renewcommand{\a}{a}

\newcommand{\dimx}{N_{\bx}^{\text{dof}}}
\newcommand{\dimt}{N_t^{\text{dof}}}

\newcommand{\tildePpt}{\widetilde{\Pi}^{\partial_t^2}}
\newcommand{\tildePg}{\widetilde{\Pi}^{\L}}

\title{Exponential convergence of $hp$ timestepping \\ 
       in space--time discretization of wave equations}

\author{Matteo Ferrari\footnote{University of Pavia, Pavia, Italy, m.ferrari@unipv.it}, 
Ilaria Perugia\footnote{University of Vienna, Vienna, Austria, ilaria.perugia@univie.ac.at}, 
Christoph Schwab\footnote{ETH Z\"urich, Z\"urich, Switzerland, christoph.schwab@sam.math.ethz.ch}}
\date{\today}

\begin{document}

\maketitle

\begin{abstract}
For initial-boundary value problems of linear evolution equations 
that are ``second order in time'' with linear, elliptic, 
self-adjoint differential operator of even order $2m$ in space, with $m=1,2,...$, 
comprising in particular ($m=1$) the hyperbolic linear, acoustic wave equation and 
($m=2$) the equation modelling bending vibrations of thin elastic plates, 
we introduce a class of conforming space--time discretizations which allows for $hp$-timestepping. 
We develop an elementary proof of Gevrey-class time regularity of weak solutions.
We show root-exponential rates of a time-semidiscrete $hp$-timestepping method.
We obtain an abstract error bound of fully discrete approximations, 
allowing for general, $H^m$-conforming Galerkin finite element discretizations in the spatial variable.
We detail the convergence rates for so-called $h$ and $hp$ finite element spatial discretizations. 
Numerical experiments confirm the theory.
\end{abstract}

\section{Introduction}
The numerical analysis of combined, so-called ``space--time'' discretizations of 
evolution equations has received considerable attention in recent years.
The terminology ``space--time'' refers to obtaining the solution function in a bounded physical domain 
$\Omega\subset \mathbb R^n$, $n\in \mathbb{N}$, 
over a time interval $[0,T]$ (with finite or infinite time-horizon $T>0$), 
in one approximate solve of the evolution \emph{operator equation}, 
in suitable (Bochner--Sobolev) function spaces on the space--time cylinder 
$Q_T = \Omega \times (0,T)$. This is distinct from traditional, so-called
``time-stepping'' approaches.
 Forward-in-time causality of evolution PDEs is, however, also 
often leveraged in space-time solution algorithms.

Without claiming completeness, 
we mention only \cite{SS2000,ChSRSt2009,AmrWihler2017,FK21,JKVY23} for parabolic evolution equations, 
where \emph{analytic temporal solution regularity} 
is provided by \emph{analytic semigroups} (see, e.g., \cite{PazySG83}). 
Unlike parabolic evolution equations,
linear, 2nd order in time evolutions feature, in the hyperbolic (wave) equations case,
\emph{finite propagation speed},  and \emph{propagation of singularities}.

Strong compatibility conditions on initial
and boundary data and a smooth boundary $\partial\Omega$ are required
to yield solutions which are smooth in space and time in 
$\overline{Q_T} = \overline{\Omega} \times [0,T]$.
We refer to the classical accounts \cite{LM3, LionsMagenes1966} for detailed statements.  
Solution smoothness is well-known to fail in the absence  of such conditions. 
See, e.g., \cite{Plam98,KNPlam2000} for  space--time regularity, 
and \cite{BMPS21} for singularity-resolving space--time numerical approximation.

Space--time numerical methods provide in one numerical solve 
an approximation of the entire evolution of the solution 
over $Q_T$, as opposed to traditional, time-marching and time-stepping
algorithms which employ causal time-stepping, updating spatially 
discrete solution approximations at discrete time instants.
This is advantageous in certain settings, 
such as numerical optimal control problems, 
where the control depends on the entire forward evolution in $Q_T$.
Classical time-marching methods achieve only algebraic rates 
of convergence in terms of the number of 
time-steps or temporal unknowns, 
even if the solutions' time-dependence is smooth.
To keep the number of unknowns in space--time numerical approximations
moderate, one resorts either to sparse space--time approximations 
(as, e.g., in \cite{ChSRSt2009, HarbrechtSchwabZank2025, FerrariMoiolaPerinatiPerugia2026}) 
or to 
exponentially convergent discretizations under temporal analyticity (as, e.g., in~\cite{SS2000, PerugiaSchwabZank2023}).

Of particular interest in the present work 
are space--time numerical methods with (root-)exponential approximation 
rates.
To develop space--time discretizations which furnish such rates, for linear
second-order in time evolution equations, is the purpose of 
the present paper. Necessarily (see, e.g., \cite[Remark~11.1.1]{LM3}) this 
requires a) spectral or $hp$-type time-discretizations and 
b) analytic or, at least, Gevrey regularity of solutions. 
The latter is indispensable in order to quantify temporal and spatial
solution smoothness for wave equations \cite[Remark~11.1.1]{LM3}.

\subsection{Previous Results}

Let us mention that analytic and/or Gevrey regularity with respect to the time variable 
of evolution equations is well-known to hold for a wide range of PDEs.
First, linear parabolic evolution equations related to analytic semigroups 
generically admit, in the presence of time-analytic forcing, solutions 
which depend analytically (hence, Gevrey-regular) 
on the time variable $t$ (see, e.g., \cite{PazySG83,AmannVolI}).
In \cite{SS2000}, this was used for exponentially convergent time-discretizations.
Linear, ``second-order in time'' and \emph{Nonlinear} evolution equations 
generically admit solutions with only Gevrey-regular time dependence. 
Let us mention perfect incompressible fluids~\cite{Chemin1998}, 
Navier--Stokes equations~\cite{FoiasTemam89},
and, closer to the presently considered evolution equations, 
the classical results on wave and Schr\"odinger equations~\cite{LionsMagenes1966}.
While we consider in the present work only \emph{local, differential} equation evolution
problems, corresponding regularity results are also available for \emph{nonlocal} evolution equations, see \cite{Rodino1993} and the references there.

Space--time Galerkin discretizations received considerable attention in recent years. 
We mention only \cite{FrenchPeterson1996, OStMZ20, Zank2025, FerrariPerugia2026,FerrariPerugiaZampa2026, BanjaiGeorgoulisHennessy2025}
for conforming and \cite{Walkington2014, BGL17, MoPeTrefftz, PSSWTent,BMPS21,dong:hal-04768144,hugot:hal-05670166} 
for non-conforming space--time numerical methods for the wave equation. 
\cite{Gomez2026} has a recent comprehensive survey for space--time methods for heat and wave equations. 
\subsection{Contribution}
\label{sc:Contr}
We perform our $hp$-convergence analysis for a 
model class of linear evolution equations that are 
``second order in time'', in the terminology of \cite{LM3}. In the spatial domain $\Omega$, 
we admit  a linear elliptic, self-adjoint differential operator of order $2m$, with integer $m\geq 1$.
This spatial elliptic differential operator has discrete spectrum,
the prototypical one being the Dirichlet Laplacian in the linear, acoustic wave equation
which arises in the hyperbolic case $m=1$.
Our regularity and space--time discretization error analysis 
extends readily to any linear, elliptic operator 
whose eigenfunctions are complete in an energy space continuously embedded in $L^2$.
Our analysis includes acoustic wave propagation, elastic wave propagation,
and the bending vibrations of linearly elastic plates.
For this class of initial-boundary value problems, 
we study the temporal solution regularity, 
and develop an elementary proof of temporal Gevrey-regularity (see Appendix~\ref{sec:4}), 
complementing classical results in \cite{LM3}. 
We remark that such regularity is available in considerably more general settings. 
See, e.g., \cite[Chap.9 \& 11]{LM3}.

The proposed variational $hp$-timestepping scheme is based on an exponentially weighted inner product and makes use of $C^1$ splines (see \cite{FerrariPerugia2026}). 
The $p$-convergence analysis extends that in~\cite{SS2000} for parabolic IBVPs 
to weighted temporal inner products.
Our $hp$-convergence result, 
combined with (herein established) temporal Gevrey regularity, 
gives \emph{root-exponential convergence} in time. 
To the best of our knowledge, 
the present work is the first paper with theoretical results 
of exponential type under realistic data regularity
for linear second-order-in-time problems.
This $t$-semidiscretization can be combined with any stable, conforming elliptic projection in the spatial domain $\Omega$. E.g., an $h$-version finite element discretization at fixed polynomial order with spatial mesh refinement. This will result in algebraic convergence in terms of the spatial mesh parameter. In all, the cost of computing a discrete solution is comparable, up to logarithmic terms, to that of solving a single elliptic problem when~$n=1$, and, for~$n=2,3$, to that of a solving a single Helmholtz-like problem. 
In terms of the number of DoFs, the work it is comparable (modulo logarithmic terms) to 
to the work for solving one elliptic problem on a sequence of isotropically refined grids in spatial dimension~$n\in\{1,2,3\}$.  
Furthermore, our methodology is ``monolithic'' in space--time, 
in that it provides \emph{in one solve} an approximation of the entire time-evolution of the solution. 

Alternatively, a spectral element method could be employed in $\Omega$. 
We prove for Gevrey-$s$ smooth data (domains, forcing, initial- and boundary data) 
\emph{root-exponential convergence} in $L^2(Q_T)$, in terms of the 
overall number of degrees of freedom.

\subsection{Outline}
\label{sc:outline}

The paper is organized as follows. In Section~\ref{sec:modelpbl}, we introduce the model problem and discuss the Gevrey regularity in time of its solution. In Section~\ref{sec:method}, we present the space--time variational formulation from~\cite{FerrariPerugia2026} and its semidiscretization in time. In Section~\ref{sec:hpconv}, we derive $hp$-error estimates for a temporal projection, which yield root-exponential convergence in the temporal polynomial degree under Gevrey regularity assumptions. In Section~\ref{sec:xtErrBd}, we then analyze the fully discrete method. Section~\ref{sec:numerical} describes the solver, analyzes its computational cost, and presents numerical experiments to verify the theoretical convergence results. Section~\ref{sec:extensions} discusses possible extensions.

\paragraph{Notation} 

Let~$D\subset \R^d$, $d\in \mathbb{N}$, be a bounded domain. For~$k\in\mathbb{N}$, we denote by~$H^k(D)$ 
the Sobolev space of index~$k$, and by~$\|\cdot\|_{H^k(D)}$ and~$| \cdot |_{H^k(D)}$ 
the standard Sobolev norm and seminorm, respectively.  
Throughout,~$\Omega \subset \mathbb R^n$, $n\in \mathbb{N}$, 
denotes a bounded spatial domain, 
and the temporal domain~$(0,T)$, where~$T>0$ is a finite time-horizon.
We set
\begin{equation*}
H_0^m(\Omega) := \overline{C_0^\infty(\Omega)}^{\,\|\cdot\|_{H^m(\Omega)}}, 
\qquad 
H^2_{0,\bullet}(0,T) := \{ u \in H^2(0,T) : u(0)=0\}.
\end{equation*}
We also use Bochner-type function spaces $H^k(0,T; H^\ell(\Omega))$ 
for nonnegative integers $k,\ell$.
If~$\partial\Omega \in C^{m-1,1}$, 
then
\begin{equation*}
    H_0^m(\Omega) = \{ u \in H^m(\Omega): u=\partial_{\bnu_{\bx}}\, 
    u=\ldots=\partial_{\bnu_{\bx}}^{m-1} u = 0 \ \text{on}\ \partial\Omega\}, 
\end{equation*}
where~$\partial_{\bnu_{\bx}}^k$ denotes the $k$-th outward normal derivative.

\section{Initial Boundary Value Problem} \label{sec:modelpbl}
Let $Q_T:=\Omega \times (0,T)$ be a space--time cylinder, 
where $\Omega \subset \R^n$, $n=1,2,3$, is a  bounded, Lipschitz, polytopal domain 
with boundary $\partial \Omega$,  and  $T>0$ is a given finite time-horizon (we do not consider long-term evolutions).

\subsection{Abstract Setting. Existence and Uniqueness}
\label{sec:ExUniq}
We consider abstract ``linear evolution initial-boundary value problems
of order $2$ in time'' in the sense of \cite[Chap.~3.8]{LionsMagenes1972}, 
with the acoustic wave equation as important special case. We recap 
from \cite[Chap.~3.8]{LionsMagenes1972} classical results on existence 
and uniqueness of solutions.

Let $V\subset H\simeq H^* \subset V^*$ be a Gel'fand triplet 
of real, separable Hilbert spaces, 
endowed with norms $\| \cdot \|_V$, $\| \cdot \|_H$ and $\| \cdot \|_{V^*}$, respectively. 
Here and throughout, 
we identify the `pivot' space $H$ with its dual $H^*$ 
and assume that the embedding $V\subset H$ is compact and dense. 
We assume given a continuous, symmetric bilinear form 
$a(\cdot,\cdot): V\times V\to \mathbb{R}$ which is $V$-coercive, 
i.e. there exists $c_a > 0$ such that
\begin{equation} \label{eq:Coerc}
	\forall v\in V: \quad a(v,v)\geq  c_a \| v \|_V^2 \;.
\end{equation}
\begin{remark}[Time-dependent bilinear form]
	The ensuing analysis will \emph{not} directly extend to 
	time-dependent bilinear forms $a(t;\cdot,\cdot)$ for $t\in [0,T]$ 
	as considered in \cite[Chap.~3.8]{LionsMagenes1972}, \cite[Chap.~9]{LM3}. 
	In particular, 
	the coercivity property~\eqref{eq:10} of the corresponding space--time form may fail.
\end{remark}

For initial data $u_0\in V$, $v_0 \in H$, and for $F \in L^2(0,T;H)$ consider the
\emph{abstract initial boundary-value problem}: 
find $U \in L^2(0,T;V)\cap H^1(0,T;H)$ such that, in the sense of distributions,
\begin{equation}\label{eq:Evol}
	(\partial_t^2 U)(t) + A U(t) =  F(t) \quad \mbox{in}\ (0,T) \;,
\end{equation}
with 
\begin{equation}\label{eq:Cauchy}
	U(0) = u_0 \quad \mbox{in}\ V,\quad U'(0) = v_0 \quad \mbox{in}\ H \;.
\end{equation}
Here, $A\in \cL(V,V^*)$ is the unique self-adjoint representer of the bilinear form $a(\cdot,\cdot)$ in \eqref{eq:Coerc}.
The abstract initial-boundary value problem \eqref{eq:Evol}, \eqref{eq:Cauchy} 
admits a unique solution (see, e.g., \cite[Thm.~8.1, Remark~8.2]{LionsMagenes1972})
$$
U \in L^2(0,T;V)\cap H^1(0,T;H) \cap H^2(0,T;V^*) \;.
$$

\subsection{Linear Evolution Differential Equation}

We introduce a specific instance of the abstract evolution equation \eqref{eq:Evol}. 
In the abstract setup Section~\ref{sec:ExUniq}, we choose throughout the text
for suitable $m\in \mathbb{N}$
$$
H := L^2(\Omega), \quad   V:=H^m_0(\Omega).
$$
We recall that we identify $H \simeq H^*$.
The abstract operator $A$ in \eqref{eq:Evol} is in the present paper as follows.
Let~$\L$ be a linear, elliptic differential operator of order~$2m$, 
$m\in\N$, acting on functions on~$\Omega$, 
with constant coefficients\footnote{While the constant coefficient assumption 
is not required for the definition of the space--time method, see~Section~\ref{sec:method} and~Section~\ref{sec:xtErrBd}, 
it is used in the time regularity analysis of Section~\ref{sect:Gevrey} and Appendix~\ref{sec:4}; see Remark~\ref{rem:constcoeff}.}. 
We set
\begin{equation*}
	D(\L):=\{v\in H^m_0(\Omega):\, \L v \in L^2(\Omega)\}.
\end{equation*}
We assume that~$\L$ is elliptic, self-adjoint 
with associated symmetric bilinear form~$\a(\cdot,\cdot): H_0^m(\Omega)\times H_0^m(\Omega)\to \R$ 
satisfying
\begin{equation} \label{eq:1}
\begin{aligned}
    \a(u,v) & = (\L u,v)_{L^2(\Omega)} \quad \text{for all~} u \in D(\L), v \in H^m_0(\Omega),
    \\ \a(u, u) & \ge C_{\text{ell}} | u |^2_{H^m(\Omega)} \quad\ \, \text{for all~} u \in H^m_0(\Omega),
\end{aligned}
\end{equation}
with a coercivity constant~$C_{\text{ell}}>0$. 
The constant coefficients of~$\L$ imply the continuity of $\a(\cdot,\cdot): H^m(\Omega)\times H^m(\Omega) \to \mathbb{R}$: 
there exists a constant~$C_{\text{cont}}>0$ such that
\begin{equation}\label{eq:cont}
	|\a(u, v)|\le C_{\text{cont}}\| u \|_{H^m(\Omega)}\| v \|_{H^m(\Omega)} \quad\ \, \text{for all~} u,v \in H^m(\Omega).
\end{equation}
We consider the following initial-boundary value problem with homogeneous 
Dirichlet boundary conditions: 
find~$U: Q_T \rightarrow \mathbb{R}$ such that
\begin{equation} \label{eq:2}
\begin{cases}
    \partial_t^2 U + \L U = F &\text{in}\ Q_T,
    \\ U=\partial_{\bnu_{\bx}} U =\ldots =\partial_{\bnu_{\bx}}^{m-1}U = 0 \quad & \text{on}\ \partial \Omega \times (0,T),
    \\ U(\cdot,0) = u_0, \quad \partial_t U(\cdot,0) = v_0 & \text{in}\ \Omega.
\end{cases}
\end{equation}
The initial data are assumed to satisfy $u_0 \in H_0^m(\Omega)$ and $v_0 \in L^2(\Omega)$, and the source term $F \in L^2(Q_T)$.
\begin{remark}[Particular cases of~\eqref{eq:2}]
Problem~\eqref{eq:2} covers several well-known evolution equations as particular cases. 
For $m=1$ and $\L u = -\nabla_{\bx} \cdot (c \nabla_{\bx} u)$, 
with $c \in \R^{n \times n}$ a constant, symmetric, positive-definite matrix, 
equation \eqref{eq:2} becomes the anisotropic wave equation 
$\partial_t^2 U - \nabla_{\bx} \cdot (c \nabla_{\bx} U) =  F,$ with homogeneous Dirichlet boundary conditions.

For $m=2$ and $\L u = \Delta_{\bx}^2 u$, 
equation~\eqref{eq:2} corresponds to the equation $\partial_t^2 U + \Delta_{\bx}^2 U = F$ 
describing the bending vibrations of a thin, linearly-elastic plate 
subject to clamped boundary conditions 
$U = \partial_{\bnu_{\bx}} U = 0$ on $\partial\Omega \times (0,T)$, 
a normal load~$F$, and initial conditions $u_0\in H^2_0(\Omega)$ and $v_0 \in L^2(\Omega)$.
\end{remark}
\begin{remark}[Friedrichs systems]
Problem~\eqref{eq:2} also includes Friedrichs systems 
(see, e.g.,  \cite{ErnGuermon2021, HochbruckKoehlerScheifinger2026}). 
Consider the first-order-in-time system 
\begin{equation} \label{eq:friedrichs}
	(\partial_t \boldsymbol{U})(t) = (\mathcal{L}_{\bx}^w \boldsymbol{W})(t), \qquad 
        (\partial_t \boldsymbol{W})(t) = (\mathcal{L}_{\bx}^u \boldsymbol{U})(t) \quad \text{in~} (0,T),
\end{equation}
for the unknowns~$\boldsymbol{U}$ and~$\boldsymbol{W}$ with~$d_u\ge 1$ and~$d_w\ge 1$ components, respectively. Here, $\mathcal{L}_{\bx}^u$ is a closed, 
densely defined operator of integer order $m$ with constant coefficients, defined in~$D(\mathcal{L}_{\bx}^u) := [H_0^m(\Omega)]^{d_u}$ with values in
$[L^2(\Omega)]^{d_w}$, and satisfying
$$
\| \mathcal{L}_{\bx}^u \boldsymbol{u} \|^2_{[L^2(\Omega)]^{d_w}} 
\ge 
C_{\elll} | \boldsymbol{u} |_{[H^m(\Omega)]^{d_u}}^2 \quad \text{on } D(\mathcal{L}_{\bx}^u).
$$ 
This implies~$d_w \ge d_u$. Furthermore, $\mathcal{L}_{\bx}^w := -(\mathcal{L}_{\bx}^u)^*$ is its negative adjoint, with domain
$D(\mathcal{L}_{\bx}^w) = \{ \boldsymbol{w} \in [L^2(\Omega)]^{d_w} : \mathcal{L}_{\bx}^w \boldsymbol{w} \in [L^2(\Omega)]^{d_u}\}$, where $\mathcal{L}_{\bx}^w \boldsymbol{w}$ is understood in the sense of distributions. Differentiating with respect to the temporal variable the first equation in \eqref{eq:friedrichs} 
and inserting the second one, we obtain
	\begin{equation*}
		(\partial_t^2 \boldsymbol{U})(t) - (\mathcal{L}_{\bx}^w \mathcal{L}_{\bx}^u \boldsymbol{U})(t) = \boldsymbol{0}\quad \text{in~} (0,T),
	\end{equation*}
which is~\eqref{eq:2} with the elliptic operator 
$\L = -\mathcal{L}_{\bx}^w \mathcal{L}_{\bx}^u = (\mathcal{L}_{\bx}^u)^*\mathcal{L}_{\bx}^u$ 
of order $2m$, 
with domain 
$D(\L) = \{\boldsymbol{u} \in D(\mathcal{L}_{\bx}^u) : \mathcal{L}_{\bx}^u \boldsymbol{u} \in D(\mathcal{L}_{\bx}^w)\}$, 
which is self-adjoint by, e.g., \cite[Thm.~V.3.24, p.~275]{Kato1995}. 
Coercivity follows from
	\begin{equation*}
		(\L \boldsymbol{u}, \boldsymbol{u})_{[L^2(\Omega)]^{d_u}} = -(\mathcal{L}_{\bx}^w \mathcal{L}_{\bx}^u \boldsymbol{u},\boldsymbol{u})_{[L^2(\Omega)]^{d_u}} = (\mathcal{L}_{\bx}^u \boldsymbol{u}, \mathcal{L}_{\bx}^u \boldsymbol{u})_{[L^2(\Omega)]^{d_w}} = \|\mathcal{L}_{\bx}^u \boldsymbol{u}\|_{[L^2(\Omega)]^{d_w}}^2 \ge C_{\elll} | \boldsymbol{u} |^2_{[H^m(\Omega)]^{d_u}}.
	\end{equation*}
For example, 
$\mathcal{L}_{\bx}^u = \nabla$ on $H^1_0(\Omega)$ gives 
$\mathcal{L}_{\bx}^w = \operatorname{div}$ on $H(\operatorname{div};\Omega)$ and 
$\L = -\Delta$ with homogeneous Dirichlet boundary conditions.
\end{remark}
\subsection{Temporal Gevrey Regularity}
\label{sect:Gevrey}
We assume that the initial data satisfy~$u_0, v_0 \in C_0^\infty(\Omega)$ 
and are Gevrey-$\deltao$ regular, i.e.,
there exist $\delta_0 \geq 1$, $C^{\mathcal{G}}_0 > 0$, 
and $d_0 > 0$ 
such that
\begin{equation} \label{eq:3}
\|\partial_{\bx}^{\balpha} u_0\|_{L^2(\Omega)}+\|\partial_{\bx}^{\balpha} v_0\|_{L^2(\Omega)} 
\le 
C^{\mathcal{G}}_0 d_0^{|\balpha|} (\balpha!)^{\delta_0} 
\quad 
\text{for all~} \balpha = (\alpha_1,\ldots,\alpha_n), \quad \text{with~} \alpha_j \in \mathbb{N}_0.
\end{equation}
We also assume that the source $F$ belongs to $C_0^\infty(Q_T)$ 
and is uniformly Gevrey-$\delta_F$ regular in time with values in~$L^2(\Omega)$, 
i.e., there exist $\deltaF \geq 1$, $C^{\mathcal{G}}_F > 0$, and $d_F > 0$ such that
\begin{equation} \label{eq:gevF}
\|\partial_t^\ell F(\cdot,t) \|_{L^2(\Omega)} \le  C_F^{\mathcal{G}} d_F^\ell (\ell!)^{\delta_F} \quad \text{for all~}   \ell \in \mathbb{N}_0, \quad \text{for all~} t \in [0,T].
\end{equation}
\begin{remark}[Compatibility conditions]
Since $u_0, v_0 \in C_0^\infty(\Omega)$ and $F \in C_0^\infty(Q_T)$, all compatibility conditions of the initial-boundary value problem \eqref{eq:2} are satisfied.
\end{remark}
\begin{remark}[Definition of Gevrey regularity]
In the standard definition of $\delta$-Gevrey regularity of a function~$z$ on an open set $D$ (see, e.g., \cite[Definition 1.4.1]{Rodino1993}), the bound on the derivatives is required to hold locally, i.e., for every compact $K \subset D$, 
there exist constants $C^{\mathcal{G}}_K, d_K > 0$ (possibly depending on~$K$) such that
\begin{equation*}
	\| \partial^{\balpha} z \|_{L^2(K)} \le C^{\mathcal{G}}_K\, d_K^{|\balpha|} (\balpha!)^\delta \quad \text{for all~} \balpha \in \mathbb{N}_0^d,
\end{equation*}
where~$d$ is the dimension of the variable with respect to which Gevrey regularity is considered. Since the functions under consideration, $u_0$, $v_0$, and~$F$, are compactly supported in their respective domains, the local Gevrey bounds are equivalent to global bounds in the corresponding domains.
\end{remark}
\begin{theorem}[Gevrey time-regularity]\label{th:tregmain}
The assumptions in~\eqref{eq:3} on the data $u_0,v_0$ and in~\eqref{eq:gevF} 
on the source $F$ imply the following regularity property for the solution of \eqref{eq:2}: there exist constants~$d, C>0$ and $\ell_0 \in \mathbb{N}$  independent of~$T$ 
such that
\begin{equation} \label{eq:newgev}
	\| \partial_t^\ell U \|_{L^2(Q_T)} \le C \sqrt{T}\left(d^{\ell} (\ell!)^{m\delta_0}
	 + T C_F^{\mathcal{G}} d_F^\ell (\ell!)^{\delta_F}\right) \qquad \text{for all } \ell \ge \ell_0.
\end{equation}
\end{theorem}
\begin{proof}
The proof is given in Appendix~\ref{sec:4}.
\end{proof}
Estimate~\eqref{eq:newgev} implies the temporal Gevrey-regularity bound
\begin{equation}\label{eq:Gevrey_simple}
 \| \partial_t^\ell U \|_{L^2(Q_T)} \lesssim \overline{d}^{\ell} (\ell!)^{\delta}
 \qquad \text{for all } \ell \ge \ell_0,
\end{equation}
with~$\overline{d}:=\max\{d,d_F\}$, $\delta:=\max\{m\delta_0,\delta_F\}$, 
and an hidden constant also depending
on~$T$.
With slight modifications of the proofs of 
Theorems~\ref{th:timereg} and~\ref{th:timeregtris} in the Appendix \ref{sec:4}, 
upon increasing~$\overline{d}$ if necessary, one can also derive the following estimate: 
	\begin{equation}\label{eq:Gevrey_high}
		\| \partial_t^\ell U \|_{L^2(0,T;H^m(\Omega))} + \|\L\partial_t^\ell U\|_{L^2(Q_T)}
\lesssim \overline{d}^{\ell} (\ell!)^{\delta} 
		\qquad \text{for all } \ell \ge \ell_0.
	\end{equation}
\begin{remark}[Relation to abstract regularity theory] \label{rem:LM3}
Time-regularity results of this type are classical and hold in the considerably more general setting of abstract evolution operators $A(t) \in \mathcal{L}(V,V^*)$; see \cite[Theorem~9.2.2]{LM3}, with the parameters $M_k$ therein chosen as in \cite[Chapter 11.1.2, Equation (1.13)]{LM3}. In Appendix~\ref{sec:4}, we provide
instead a self-contained, elementary proof tailored to problem~\eqref{eq:2}, which yields the explicit Gevrey exponent and constants used in the convergence analysis below.
\end{remark}
\begin{remark}[Gevrey regularity and temporal discretization error estimates] \label{hpG}
Suppose that we have a time discretization with parameter~$p_t$ that, for all $1 \le s \le p_t$, yields the error estimate
\begin{equation*}
    \| U - U_{p_t} \|^2_{L^2(Q_T)} \lesssim \frac{1}{p_t^{q}} \frac{(p_t-s)!}{(p_t+s)!} \| \partial_t^s U \|^2_{L^2(Q_T)}
\end{equation*}
for some $q \in \mathbb{Z}$, with an implicit constant independent of $s$ and $p_t$. If~\eqref{eq:Gevrey_simple} 
applies, then we obtain that, 
for sufficiently large~$s$,
\begin{equation*}
\| U - U_{p_t} \|^2_{L^2(Q_T)} \lesssim \frac{1}{p_t^{q}} \frac{(p_t-s)!}{(p_t+s)!} \;{\overline{d}}^{\,2s} (s!)^{2\delta}. 
\end{equation*}
Using Proposition \ref{prop:a1} in Appendix~\ref{app:AuxRes} with $\alpha =  \delta$, 
we deduce that choosing $s = \lceil (p_t/\overline{d})^{1/\alpha} \rceil$ in the inequality above gives
\begin{equation*}
    \| U - U_{p_t} \|^2_{L^2(Q_T)} \lesssim \exp\left( - \beta p_t^{{1}/{\delta}} 
    \right) \qquad \text{as $p_t \to \infty$},
\end{equation*}
for some constant $\beta > 0$ independent of $p_t$.
The convergence is root-exponential in~$p_t$. 
In particular, it is faster than any algebraic rate.
\end{remark}
\begin{remark}[Estimates in case of finite regularity]
In case of solutions with a fixed Sobolev regularity~$s>0$, 
the convergence rate in Remark~\ref{hpG} is only algebraic in~$p_t$: 
as~$p_t\to \infty$, $ \| U - U_{p_t} \|^2_{L^2(Q_T)} \le C p_t^{-2s-q}$.
\end{remark}

\section{Space--Time Formulation and Semidiscretization in Time} 
\label{sec:method}
We are interested in the numerical approximation of a weak solution of problem~\eqref{eq:2}, 
following the conforming space--time approach of~\cite{FerrariPerugia2026}. 
We begin by introducing the underlying continuous space--time variational formulation (Section~\ref{sec:1.1}) and subsequently present its Galerkin discretization in time (Section~\ref{sec:1.2}). As in \cite{FerrariPerugia2026}, this variational formulation of \eqref{eq:2} crucially depends on a weighted inner product in $L^2(0,T)$, 
which we define in Section~\ref{sec:WgtInnPrd}.

\subsection{Weighted Temporal Inner Product}  \label{sec:WgtInnPrd}

For $u, v \in L^2(0,T)$, we define the exponentially weighted inner product and norm
\begin{equation*}
    (u,v)_{L^2_e(0,T)} := \int_0^T  u(t)\, v(t)\, e^{-t/T} \, \dd t, \qquad \| u \|_{L^2_e(0,T)} := \sqrt{(u,u)_{L^2_e(0,T)}}.
\end{equation*}
The norm is equivalent to the classical $L^2(0,T)$ norm with equivalence constants independent of~$T$:
\begin{equation*}
    \frac{1}{e} \| u \|_{L^2(0,T)} \le \| u \|_{L_e^2(0,T)} \le \| u \|_{L^2(0,T)} \quad \text{for all~} u \in L^2(0,T).
\end{equation*}
The weighted inner product satisfies
\begin{equation} \label{eq:4}
    (u, v')_{L_e^2(0,T)} = -(u', v)_{L_e^2(0,T)} + \frac{1}{T}(u, v)_{L_e^2(0,T)} + \frac{1}{e}u(T)v(T) - u(0)v(0) \quad \text{for all~} u, v \in H^1(0,T).
\end{equation}
A key consequence is the following property, 
which motivates the use of the exponential weight in the method:
\begin{equation} \label{eq:5}
    (w, w')_{L_e^2(0,T)} + 
    |w(0)|^2 = \frac{1}{2T}\|w\|^2_{L_e^2(0,T)} + \frac{1}{2e}|w(T)|^2+\frac12 
    |w(0)|^2  \quad \text{for all } w \in H^1(0,T).
\end{equation}
This property allows us to establish coercivity of terms in which the trial and test functions carry different numbers of temporal derivatives. For space--time functions $U, V \in L^2(Q_T)$, we extend the definition of the weighted inner product and norm by
\begin{equation*}
    (U,V)_{L^2_e(Q_T)} := \int_0^T \int_\Omega U(\bx,t)\, V(\bx,t)\, e^{-t/T} \, \dd \bx \, \dd t, \qquad \| U \|_{L^2_e(Q_T)} := \sqrt{(U,U)_{L^2_e(Q_T)}}.
\end{equation*}
\subsection{Continuous Space--Time Variational Formulation}\label{sec:1.1}

We define the intersection-type space 
\begin{equation} \label{eq:6}
    \V^m(Q_T) := H^1(0,T;H_0^m(\Omega)) \cap H^2_{0,\bullet}(0,T;L^2(\Omega)) ,
\end{equation}
and associate with it the norm $\| \circ \|_{\mathcal{V}^m(Q_T)}$ given by
\begin{equation} \label{eq:7}
\begin{aligned} 
    \| U \|^2_{\mathcal{V}^m(Q_T)}  :=  \frac{1}{T}\big(\| \partial_t U \|_{L^2_e(Q_T)}^2 + | U |^2_{L^2_e(0,T;H^m(\Omega))} \big) + \| \partial_t U (\cdot,T)\|^2_{L^2(\Omega)}+ \| \partial_t U(\cdot,0)\|^2_{L^2(\Omega)} + | U(\cdot,T)|^2_{H^m(\Omega)}.
\end{aligned}
\end{equation}
Defining the bilinear form $\A : \V^m(Q_T) \times \V^m(Q_T) \to \R$ by
\begin{equation} \label{eq:8}
\begin{aligned}
    \A(U,W) := (\partial_t^2 U, \partial_t W)_{L_e^2(Q_T)}  + (\partial_t U(\cdot,0), \partial_t W(\cdot,0))_{L^2(\Omega)} 
    + \int_0^T \a\big(U(\cdot,t),\partial_t W(\cdot,t)\big) e^{-t/T} \dd t,
\end{aligned}
\end{equation}
we consider the following weak formulation of~\eqref{eq:2}: find $U \in \V^m(Q_T)$ such that
\begin{equation} \label{eq:9}
    \A(U,W) = (F,\partial_t W)_{L^2_e(Q_T)} + (v_0, \partial_t W(\cdot,0))_{L^2(\Omega) } - \int_0^T \a\big(u_0, \partial_t W(\cdot,t)\big) e^{-t/T} \dd t \quad \text{for all } W \in \V^m(Q_T).
\end{equation}
Then, $U+u_0$ is a weak solution of~\eqref{eq:2}, 
where~$u_0$ also denotes the constant extension in time of the initial condition~$u_0$.
The following coercivity property holds.
\begin{proposition}[Coercivity]
For all $U \in \V^m(Q_T)$,
\begin{equation} \label{eq:10}
	\mathcal{A}(U,U) \ge \frac{\min\{1,C_{\elll}\}}{2e}  \| U \|^2_{\mathcal{V}^m(Q_T)},
\end{equation}
where $C_{\elll}$ is the constant from~\eqref{eq:1}.
\end{proposition}
\begin{proof}
The proof is essentially contained in \cite{FerrariPerugia2026} for~$\L = -\Delta_{\bx}$. 
For completeness, we report it here for the general operator $\L$. 
Take~$W=U$ in~\eqref{eq:8}. 
By applying~\eqref{eq:5}, we obtain  
\begin{equation*}
	(\partial_t^2 U, \partial_t U)_{L_e^2(Q_T)} + \|\partial_t U(\cdot, 0)\|^2_{L^2(\Omega)} = \frac{1}{2T}\|\partial_t U\|^2_{L_e^2(Q_T)} + \frac{1}{2e}\|\partial_t U(\cdot,T)\|^2_{L^2(\Omega)} + \frac{1}{2} \|\partial_t U(\cdot,0)\|^2_{L^2(\Omega)}.
\end{equation*}
Since the form $\a(\cdot,\cdot)$ is symmetric and bilinear, 
$\frac{\dd}{\dd t} \a(U(\cdot,t), U(\cdot,t)) = 2 \a(U(\cdot,t), \partial_t U(\cdot,t))$. 
Then, for the integral term, using again~\eqref{eq:5}, 
the initial condition $U(\cdot,0)=0$ in $H_0^m(\Omega)$, and the coercivity in \eqref{eq:1}, 
we get
\begin{equation*}
	\int_0^T \a\big(U(\cdot,t), \partial_t U(\cdot,t)\big)\, e^{-t/T}\, \dd t \ge \frac{C_{\elll}}{2T} |U|^2_{L_e^2(0,T;H^m(\Omega))} + \frac{C_{\elll}}{2e} |U(\cdot,T)|^2_{H^m(\Omega)}.
\end{equation*}
Summing the two estimates and recalling the 
definition of $\| \cdot \|_{\V^m(Q_T)}$ in \eqref{eq:7}, we deduce \eqref{eq:10}.
\end{proof}

\subsection{Galerkin Semidiscretization in Time}
\label{sec:1.2}

For the time discretization, we consider a discrete space
\begin{equation*}
    \Vt\subset H_{0,\bullet}^2(0,T),
\end{equation*}
depending on a mesh parameter~$h_t$ and an approximation degree $p_t \in \N$, $p_t\ge 2$. The Galerkin semidiscrete approximation in time of~\eqref{eq:9} reads as follows: find~$U_{h_t} \in H_0^m(\Omega) \otimes \Vt$ such that
\begin{equation} \label{eq:11}
	\mathcal{A}(U_{h_t}, W_{h_t}) =  (F,\partial_t W_{h_t})_{L^2_e(Q_T)} + (v_0, \partial_t W_{h_t}(\cdot,0))_{L^2(\Omega)} - \int_0^T \a\big(u_0, \partial_t W_{h_t}(\cdot,t)\big) e^{-t/T} \dd t
\end{equation}
for all~$W_{h_t} \in H_0^m(\Omega) \otimes \Vt$. 
From the coercivity in \eqref{eq:10}, the problem is well-posed for any choice of discrete space $\Vt$. 
 
For the analysis, it is useful to introduce the following projection operator: 
$\tildePpt_{h_t,p_t} : H^2_{0,\bullet}(0,T;L^2(\Omega)) \to L^2(\Omega) \otimes \Vt$, defined by
\begin{equation} \label{eq:13}
\begin{aligned}
    \big(\partial_t^2 (\tildePpt_{h_t,p_t} - \Id) W,  \partial_t W_{h_t}\big)_{L_e^2(Q_T)} 
+ \left( \partial_t(\tildePpt_{h_t,p_t} - \Id) W(\cdot,0),  \partial_t W_{h_t}(\cdot,0)\right)_{L^2(\Omega)} = 0
\end{aligned} 
\end{equation}
for all $W_{h_t} \in L^2(\Omega) \otimes \Vt$. Here, $\Id$ is the space--time identity operator, while~$\Id^{\bx}$ and~$\Id^t$ are used in the following to denote the identity operators in space and time, respectively. 

In the next proposition, we derive an abstract error estimate in terms of the projection errors.

\begin{proposition}[Abstract error estimate for the semidiscretization in time] \label{prop:semidiscr}
Assume that the solution~$U$ of~\eqref{eq:9} satisfies
\begin{equation*}
    \L U \in H^2_{0,\bullet}(0,T;L^2(\Omega)).
\end{equation*}
Then the semidiscrete solution~$U_{h_t}$ of~\eqref{eq:11} satisfies the following error estimate:
\begin{equation} \label{eq:14}
\begin{aligned}
	\| U- U_{h_t} \|_{\mathcal{V}^m(Q_T)} \le \| (\Id -  \tildePpt_{h_t,p_t}) U \|_{\V^m(Q_T)} + \frac{2e}{\min\{1,C_{\elll}\}}\, \sqrt{T} \, \|(\Id - \tildePpt_{h_t,p_t}) \L U \|_{L^2(Q_T)}.
\end{aligned}
\end{equation}
\end{proposition}
\begin{proof}
We adapt the argument of \cite[Lemma 4.1]{FerrariPerugia2026} for $\L = - \Delta_{\bx}$ 
to the generic operator $\L$. 
By the triangle inequality, we obtain
\begin{equation} \label{eq:15}
    \| U - U_{h_t} \|_{\V^m(Q_T)} \le \| U - \tildePpt_{h_t,p_t} U \|_{\V^m(Q_T)} 
+ \| U_{h_t} - \tildePpt_{h_t,p_t} U \|_{\V^m(Q_T)}.
\end{equation}
To estimate the second term, the coercivity property~\eqref{eq:10}, 
together with the consistency of problem~\eqref{eq:11} with~\eqref{eq:9}, 
gives
\begin{equation} \label{eq:17}
\begin{aligned}
	\frac{\min\{1,C_{\elll}\}}{2e} \| U_{h_t} - \tildePpt_{h_t,{p_t}} U \|^2_{\V^m(Q_T)} \le \A(U_{h_t} - \tildePpt_{h_t,{p_t}} U, U_{h_t}  -  \tildePpt_{h_t,{p_t}} U) = \A(U - \tildePpt_{h_t,p_t} U, U_{h_t} - \tildePpt_{h_t,p_t} U).
\end{aligned}
\end{equation}
Setting for convenience~$W_{h_t} := U_{h_t} - \tildePpt_{h_t,p_t} U$, 
and using the definition of $\tildePpt_{h_t,p_t}$ in \eqref{eq:13}, 
we obtain
\begin{equation} \label{eq:17bis}
\begin{aligned}
\A(U - \tildePpt_{h_t,{p_t}} U, W_{h_t}) 
& = \left[\left(\partial_t^2 (\Id -  \tildePpt_{h_t,{p_t}}) U, \partial_t W_{h_t}\right)_{L^2_e(Q_T)} 
+ 
\left(\partial_t (\Id - \tildePpt_{h_t,p_t}) U(\cdot,0), \partial_t W_{h_t}(\cdot,0)\right)_{L^2(\Omega)}\right]
\\ &\quad+\int_0^T \a\big((\Id - \tildePpt_{h_t,p_t}) U(\cdot,t), \partial_t W_{h_t}(\cdot,t)\big)\, e^{-t/T}\, \dd t
\\ &=\int_0^T \a\big((\Id - \tildePpt_{h_t,p_t}) U(\cdot,t), \partial_t W_{h_t}(\cdot,t)\big)\, e^{-t/T}\, \dd t.
\end{aligned}
\end{equation}
Using the first identity in~\eqref{eq:1}, 
and the commutativity of~$\tildePpt_{h_t,p_t}$ with~$\L$, 
we get
\begin{equation*}
\begin{aligned}
	\int_0^T \a\big((\Id - \tildePpt_{h_t,p_t}) U(\cdot,t), \partial_t W_{h_t}(\cdot,t)\big)\, e^{-t/T}\, \dd t = ( \L (\Id - \tildePpt_{h_t,p_t}) U, \partial_t W_{h_t})_{L^2_e(Q_T)} = ((\Id - \tildePpt_{h_t,p_t}) \L U, \partial_t W_{h_t})_{L^2_e(Q_T)}.
\end{aligned}
\end{equation*}
Then, the Cauchy--Schwarz inequality and~\eqref{eq:7} 
imply
\begin{equation} \label{eq:19}
\begin{aligned}
\int_0^T \a\big((\Id - \tildePpt_{h_t,p_t}) U(\cdot,t), \partial_t W_{h_t}(\cdot,t)\big)\, e^{-t/T}\, \dd t 
\le 
\sqrt{T} \, 
\| (\Id - \tildePpt_{h_t,p_t})  \L U \|_{L^2_e(Q_T)} \| W_{h_t} \|_{\V^m(Q_T)}.
\end{aligned}
\end{equation}
Combining \eqref{eq:15} with \eqref{eq:17}--\eqref{eq:19}, we obtain \eqref{eq:14}.
\end{proof}
From \eqref{eq:14}, we see that the error of the semidiscretization in \eqref{eq:11} depends only on the error of the projection operator $\tildePpt_{h_t,p_t}$. The $h$-convergence of this projection was analyzed in \cite[Appendix B]{FerrariPerugia2026}. In the next section, we study its $p$-convergence and obtain $hp$-convergence under weaker regularity assumptions on the solution than those required in~\cite[Appendix B]{FerrariPerugia2026}.

\section{\texorpdfstring{$hp$-Convergence with Exponential Weight}{}} \label{sec:hpconv}

In this section, we generalize classical $hp$-approximation results for Legendre polynomials~\cite{Schwab1998,SS2000} 
to the case of orthogonal polynomials with respect to a weighted $L^2$-inner scalar product. 
Upon establishing some results on weighted orthogonal projections in Section~\ref{sec:aux}, 
under general assumptions on the weight~$\omega$, in Sections~\ref{sec:p} and~\ref{sec:hp} 
we derive $p$- and $hp$-convergence estimates for an auxiliary projection 
on a single element and on a partition of~$(0,T)$, respectively. 
The main results of Section~\ref{sec:hp} are specialized to the exponential weight 
$\omega(t) = e^{\kappa t/T}$ with $\kappa \in \{-1,0,1\}$. 
These are instrumental to the derivation, in Section~\ref{sec:Pideltat}, 
of error estimates for the projection operator~$\Ppt_{h_t,p_t}$ 
introduced in Section~\ref{sec:1.2}.
\subsection{Auxiliary Results}\label{sec:aux}
For $a,b \in \mathbb{R}$, with $a<b$, 
consider a weight function~$\omega$ satisfying the following assumption: 
\begin{equation} \label{hp:H1} \tag{H1}
    \omega : [a,b] \to [0,+\infty)
    \text{ ~belongs to~$C^0([a,b])$ and has a finite number of zeros in $(a,b)$.}
\end{equation}
With such $\omega$, define the weighted space 
$L_\omega^2(a,b) := \{ u \in L^2(a,b) : \, \int_a^b u^2(t) \omega (t) \dd t < \infty\}$ 
and the corresponding weighted inner product
\begin{equation*}
    (u,v)_{L^2_\omega(a,b)} := \int_a^b u(t) v(t) \omega(t) \dd t, \qquad u,v \in L^2_\omega(a,b).
\end{equation*}
Let $\mathbb{P}_p(a,b)$ be the set of polynomials with real coefficients with degree at most $p$ on~$(a,b)$. 
Let $\{P_r\}_{r\ge0}$, with~$P_r\in \mathbb{P}_r(a,b)$, 
be the orthogonal polynomial basis of $L^2_\omega(a,b)$, 
normalized so that~$P_r(a)=1$. 
Denote by~$\Pi^\omega_p$ the $L^2_\omega(a,b)$-orthogonal projection into $\mathbb{P}_p(a,b)$.
Given $u \in H^1(a,b)$ and $p \in \mathbb{N}_0$,
we are interested in estimating, for $x \in [a,b]$,
the pointwise projection error
\begin{equation*}
    \big| u(x) - \Pi^\omega_p u(x) \big|.
\end{equation*}
The goal of this section is to establish the estimate stated in Theorem~\ref{th:1}. 
Additional assumptions on~$\omega$ beyond~\eqref{hp:H1} 
will be introduced at the point where they are needed. 
We also introduce the following hypothesis
\begin{equation} \tag{H2} \label{hp:H2}
\text{there exists~} C\ge 1 \text{~independent of~$a$ and~$b$ such~that}\  
C^{-1} \le \omega(t) \le C \quad \text{for a.e. $t$ in~} (a,b).
\end{equation}
We write $Q_1 \lesssim Q_2$ if the constant hidden in $\lesssim$ 
only depends on the constant~$C$ appearing in~\eqref{hp:H2}, 
unless otherwise stated.

Following~\cite[Ch. III, \S3.1–3.2]{Szego1975}, let us define the reproducing kernel 
\begin{equation*}
    K_p(s,t) := \sum_{r=0}^p \frac{P_r(s) P_r(t)}{\| P_r \|^2_{L^2_\omega(a,b)}}, \qquad s,t\in [a,b].
\end{equation*}
\begin{proposition}[Properties of the reproducing kernel]
Assume \eqref{hp:H1}. 
Then, the following properties hold true.
\begin{enumerate}
\item  For all $u \in L^2_\omega(a,b)$, it holds
\begin{equation} \label{eq:30}
    \int_a^b K_p(s,t) u(s) \omega(s) \dd s = \Pi_p^\omega u(t),
\end{equation}
and, in particular, for all $q_p \in \mathbb{P}_p(a,b)$, 
it holds
\begin{equation} \label{eq:31}
    \int_a^b K_p(s,t) q_p(s) \omega(s) \dd s = q_p(t).   
\end{equation}
\item 
If also \eqref{hp:H2} is satisfied, then, for all $x \in [a,b]$, 
we have
\begin{equation} \label{eq:32}
    \| K_p(\cdot,x) \|_{L^2_\omega(a,b)} \lesssim \frac{p+1}{\sqrt{b-a}}.
\end{equation}
\end{enumerate}
\end{proposition}
\begin{proof}
Let $u \in L^2_\omega(a,b)$ 
and set $u_r := \| P_r \|^{-2}_{L^2_\omega(a,b)} \int_a^b u(s) P_r(s) \omega(s) \dd s$, 
so that $\Pi^\omega_p u=\sum_{r=0}^p u_r P_r$.
We have
\begin{equation*}
\begin{aligned}
\int_a^b K_p(s,t) u(s) \omega(s) \dd s 
= 
\int_a^b \left( \sum_{r=0}^p \frac{P_r(s) P_r(t)}{\| P_r \|^2_{L^2_\omega(a,b)}} \right) u(s) \omega(s) \dd s  
& =  \sum_{r=0}^p \left(\frac{1}{\| P_r \|^2_{L^2_\omega(a,b)}}\int_a^b P_r(s) u(s) \omega(s) \dd s \right) P_r(t)
\\ 
& = \sum_{r=0}^p u_r P_r(t),
\end{aligned}
\end{equation*}
which gives \eqref{eq:30}. 
The identity in~\eqref{eq:31} immediately follows. 
We now show \eqref{eq:32}. 
Let us compute
\begin{equation*}
    \| K_p(\cdot,x) \|^2_{L^2_\omega(a,b)} = \sum_{r=0}^p \frac{(P_r(x))^2}{\| P_r \|^2_{L^2_\omega(a,b)}} = K_p(x,x).
\end{equation*}
We recall from \cite{KozhanVaktnas2026} (see also references therein)
\begin{equation*}
    \big(K_p(x,x)\big)^{-1} = \min_{Q_p \in \mathbb{P}_p(a,b), Q_p(x)=1} \int_a^b (Q_p(s))^2 \omega(s) \dd s.
\end{equation*}
Let~$\{L_r\}_{r \ge 0}$ be the Legendre polynomials in $(a,b)$, 
normalized so that $L_r(a)=1$ 
(i.e., $L_r=P_r$ for $\omega\equiv1$ and, in particular, $|L_r|\le1$ on~$[a,b]$), 
for which, for $r\geq 1$,
\begin{equation} \label{eq:28} 
\| L_r \|^2_{L^2(a,b)} = \frac{b-a}{2r+1}, \quad  
\int_a^x L_r(s) \, \dd s = \frac{b-a}{2(2r+1)} \big(L_{r-1}(x) - L_{r+1}(x)\big).
\end{equation}
Using~\eqref{hp:H2}, the bound $|L_r(x)|\le 1$, and the first identity in~\eqref{eq:28}, 
we obtain
\begin{equation*}
    \big(K_p(x,x)\big)^{-1} \gtrsim \min_{Q_p \in \mathbb{P}_p(a,b), Q_p(x)=1} \int_a^b (Q_p(s))^2 \dd s = \Bigg(\sum_{r=0}^p \frac{(L_r(x))^2}{\| L_r \|^2_{L^2(a,b)}}\Bigg)^{-1} \ge \frac{b-a}{(p+1)^2},
\end{equation*}
which gives \eqref{eq:32}.
\end{proof}
\begin{lemma}[Pointwise representation of the projection error]\label{lem:pointwise}
Assume~\eqref{hp:H1}. 
For $p\in\mathbb{N}_0$ and $x\in[a,b]$, define
\begin{equation} \label{eq:33}
    F_p(s,x) := \mathbbm{1}_{[a,x]}(s) -\int_s^b K_p(t,x) \omega(t) \dd t, \qquad s\in[a,b],
\end{equation}
with $\mathbbm{1}_{[a,x]}$ the characteristic function of $[a,x]$.
Then, for all $u\in H^1(a,b)$, it holds
\begin{equation}\label{eq:pointwise}
    u(x)-\Pi^\omega_p u(x) = \int_a^b F_p(s,x)\,u'(s) \dd s.
\end{equation}
Moreover, $F_p(\cdot,x)$ is $L^2(a,b)$-orthogonal to $\mathbb{P}_{p-1}(a,b)$ 
(with the convention $\mathbb{P}_{-1}(a,b):=\{0\}$), 
and consequently
\begin{equation}\label{eq:pointwise-inf}
\big|u(x)-\Pi^\omega_p u(x)\big| 
\le 
\|F_p(\cdot,x)\|_{L^2(a,b)} \inf_{q_{p-1}\in\mathbb{P}_{p-1}(a,b)} \|u'-q_{p-1}\|_{L^2(a,b)}.
\end{equation}
\end{lemma}
\begin{proof}
Let $u\in H^1(a,b)$. 
Then, using  \eqref{eq:30}, $u(t)=u(a)+\int_a^t u'(s)\dd s$, and \eqref{eq:31} with $q_p\equiv1$, 
we have
\begin{equation*}
\Pi^\omega_p u(x) = \int_a^b K_p(t,x)\, u(t)\, \omega(t) \dd t
= u(a) + \int_a^b K_p(t,x)\, \omega(t) \Big(\int_a^t u'(s) \dd s\Big) \dd t.
\end{equation*}
Fubini's theorem gives
\begin{equation*}
\Pi^\omega_p u(x) = u(a) + \int_a^b u'(s) \Big(\int_s^b K_p(t,x)\, \omega(t) \dd t\Big) \dd s.
\end{equation*}
Subtracting this identity from $u(x)=u(a)+\int_a^b \mathbbm{1}_{[a,x]}(s)\,u'(s)\dd s$ 
yields~\eqref{eq:pointwise}.

For the orthogonality, let $p\ge1$, $q_{p-1}\in\mathbb{P}_{p-1}(a,b)$, and $Q_p(t):=\int_a^t q_{p-1}(s)\dd s$.
Since $Q_p\in\mathbb{P}_p(a,b)$, we have $\Pi^\omega_p Q_p=Q_p$, and~\eqref{eq:pointwise} applied to~$Q_p$ gives
$\int_a^b F_p(s,x)\,q_{p-1}(s)\dd s = 0$. 
As a consequence, we deduce 
\begin{equation*}
	\int_a^b F_p(s,x)u'(s)\dd s=\int_a^b F_p(s,x)\big(u'(s)-q_{p-1}(s)\big)\dd s
\end{equation*}
for all $q_{p-1}\in\mathbb{P}_{p-1}(a,b)$,
and~\eqref{eq:pointwise-inf} follows 
from~\eqref{eq:pointwise} and the Cauchy--Schwarz inequality.
\end{proof}
Assume in addition 
\begin{equation} \tag{H3} \label{hp:H3}
	\begin{split}
	& \text{$\omega$ is analytic in $[a,b]$ and its derivatives satisfy} 
         \\
        &|\omega^{(m)}(a)| \lesssim \frac{m!}{R^m} \quad 
                                     \text{for all $m\ge 0$ and for some constant $R > b-a$}
\end{split}
\end{equation}
(we recall that the hidden constant in~$\lesssim$ only depends on~$C$ in~\eqref{hp:H2}).
\begin{proposition}[Estimates for the orthogonal polynomial basis] \label{prop:2}
Assume \eqref{hp:H1}, \eqref{hp:H2},  and \eqref{hp:H3}. 
Then, we have
\begin{equation*}
    \| P_p \|^2_{L^2_\omega(a,b)} = \frac{(b-a)\omega(a)}{2p} \big( 1 + \mathcal{O}(p^{-1})\big) \qquad \text{as $p \to \infty$}.
\end{equation*}
Moreover, it holds
\begin{equation*}
    P_p(b) = (-1)^p \sqrt{\frac{\omega(a)}{\omega(b)}}\big( 1+ \mathcal{O}(p^{-1}) \big) \qquad \text{as $p \to \infty$}.
\end{equation*}
In particular, 
there exists a constant $C_\omega\ge1$, depending on~$\omega$ and on~$(a,b)$, 
such that
\begin{equation} \label{eq:normbounds}
C_\omega^{-1}\,\frac{b-a}{r+1} 
\le 
\|P_r\|^2_{L^2_\omega(a,b)} 
\le 
C_\omega\,\frac{b-a}{r+1} \qquad \text{for all } r\in\mathbb{N}_0.
\end{equation}
\end{proposition}
\begin{proof}
We use \cite[Theorem 1.13]{KuijlaarsMcLaughlinVanAssche2004}\footnote{The results in \cite{KuijlaarsMcLaughlinVanAssche2004} hold for a weight of the type $\omega(x)=(1-x)^\alpha(1+x)^\beta h(x)$ with $\alpha,\beta>-1$ and with $h(x)$ 
real, analytic, and strictly positive in $[-1,1]$.  Here, we are in the case $\alpha=\beta=0$.}. 
We report the result for completeness. 
Let $\widetilde{\omega}$ be a real, analytic, and strictly positive weight function on $[-1,1]$, 
and define the constant
\begin{equation*}
    D_\infty := \text{exp} \left( \frac{1}{2\pi} \int_{-1}^1 \frac{\log \widetilde{\omega}(x)}{\sqrt{1-x^2}} \dd x \right).
\end{equation*}
Let $\{\widetilde{\pi_i}\}_{i \ge 0}$ 
be the sequence of monic orthogonal polynomials in $[-1,1]$ with respect to the weight~$\widetilde{\omega}$. 

Then, there exists $\eta > 0$ such that for, $x \in (1-\eta,1)$,
\begin{equation*}
\begin{aligned}
    \widetilde{\pi}_p(x) = \frac{\sqrt{\pi}\,D_{\infty}}{2^p \sqrt{\widetilde{\omega}(x)}} \frac{(p\arccos x)^{1/2}}{(1-x^2)^{1/4}} \Big( & \big(1+ \mathcal{O}(p^{-1})\big) \big(\cos\zeta_1(x) J_0(p\arccos x) +\sin\zeta_1(x) J'_0(p\arccos x)\big) 
    \\ & \quad + \mathcal{O}(p^{-1}) \big(\cos\zeta_2(x)\,J_0(p\arccos x) +\sin\zeta_2(x)\,J'_0(p\arccos x)\big) \Big),
\end{aligned}
\end{equation*}
as $p \to \infty$. This equality holds uniformly for $x \in (1-\eta,1)$. Here, $J_0$ is the Bessel function of the first kind of order~$0$, and
\begin{equation*}
    \zeta_{1,2}(x) := \pm \frac{1}{2}\arccos x+\psi(x),
\end{equation*}
where the $+$ holds for $\zeta_1$, the $-$ for $\zeta_2$, and where $\psi$ is given by
\begin{equation*}
    \psi(x) := \frac{\sqrt{1-x^2}}{2\pi}\,  \text{p.v.} \int_{-1}^1 \frac{\log \widetilde{\omega}(y)}{\sqrt{1-y^2}(y-x)} \dd y.
\end{equation*}
We now compute $\lim_{x \to 1^-} \widetilde{\pi}_p(x)$. We preliminarily note that
\begin{equation*}
    \lim_{x \to 1^-} \frac{(p \arccos x)^{1/2}}{(1-x^2)^{1/4}} = \sqrt{p} \lim_{\theta \to 0^+} \frac{\sqrt{\theta}}{\sqrt{\sin \theta}} = \sqrt{p},
\end{equation*}
and
\begin{equation*}
    \lim_{x \to 1^-} \psi(x) = 0, \quad \lim_{x \to 1^-} \zeta_{1,2}(x) = 0, \quad \lim_{\theta \to 0^+} J_0(p \theta) = 1, \quad \lim_{\theta \to 0^+} J_0'(p \theta) = 0.
\end{equation*}
Thus, we obtain
\begin{equation*}
    \widetilde{\pi}_p(1) = \lim_{x \to 1^-} \widetilde{\pi}_p(x) = \frac{\sqrt{\pi} D_\infty}{2^p \sqrt{\widetilde{\omega}(1)}} \sqrt{p} \big(1+ \mathcal{O}(p^{-1})\big).
\end{equation*}
Let $\widehat \omega(x) := \widetilde \omega(-x)$ for $x \in [-1,1]$. 
It holds $\widehat \pi_p(x) = (-1)^p \widetilde{\pi}_p(-x)$. 
We also have $\widehat D_\infty = D_\infty$. 
We obtain
\begin{equation*}
    \widetilde \pi_p(-1) = (-1)^p \widehat \pi_p(1) = (-1)^p \frac{\sqrt{\pi} D_\infty}{2^p \sqrt{\widetilde \omega(-1)}} \sqrt{p} \big( 1 + \mathcal{O}(p^{-1}) \big)
\end{equation*}
as $p \to \infty$. 
Let now $\{\widetilde{p}_i\}_{i \ge 0}$ be the sequence of orthonormal polynomials in $[-1,1]$ 
with respect to the weight~$\widetilde{\omega}$. 
These orthogonal polynomials satisfy
\begin{equation*}
    \widetilde{p}_p(x) = \widetilde{\gamma}_p \widetilde{\pi}_p(x),
\end{equation*}
and \cite[Theorem 1.6]{KuijlaarsMcLaughlinVanAssche2004} gives
\begin{equation*}
    \frac{\widetilde{\gamma}_p}{2^p}= \frac{1}{\sqrt{\pi}D_\infty} \big(1 + \mathcal{O}(p^{-1}) \big)
\end{equation*}
as $p \to \infty$. 
Thus, we have, as $p \to \infty$,
\begin{equation}\label{eq:ptilde}
    \widetilde{p}_p(1) = \frac{\sqrt{p}}{\sqrt{\widetilde{\omega}(1)}}\big(1+\mathcal{O}(p^{-1})\big), \quad\quad \widetilde{p}_p(-1) = (-1)^p \frac{\sqrt{p}}{\sqrt{\widetilde{\omega}(-1)}}\big(1+\mathcal{O}(p^{-1})\big).
\end{equation}

We turn now to our case. By a change of variables, the weight~$\omega$, which is real, analytic, and strictly positive in~$[a,b]$, defines~$\widetilde{\omega}(x) := \omega\left(\frac{a+b}{2} + \frac{b-a}{2}x\right)$ on $[-1,1]$. 
Recall 
\[
\begin{aligned}
&\{P_r\}_{r \ge 0} \quad\text{orthogonal in~$L^2_{\omega}(a,b)$ with~$P_r(a)=1$,}\qquad
&\{\widetilde{p}_r\}_{r \ge 0} \quad\text{orthonormal in~$L^2_{\widetilde\omega}(-1,1)$,}\\	
\end{aligned}
\]
and let~$\{p_r\}_{r \ge 0}$ be the orthonormal basis in~$L^2_{\omega}(a,b)$. 
Then we have
\begin{equation*}
    \widetilde{p}_p(x) = \sqrt{\frac{b-a}{2}}\, p_p\left(\frac{a+b}{2} + \frac{b-a}{2}x\right), \quad x \in [-1,1].
\end{equation*}
In particular, from $P_p(x) = p_p(x)/p_p(a)$, 
we deduce from~\eqref{eq:ptilde} that
\begin{equation*}
\| P_p \|_{L^2_\omega(a,b)} 
= \frac{1}{|p_p(a)|} = \frac{\sqrt{b-a}}{\sqrt{2} |\widetilde{p}_p(-1)|} 
= \frac{\sqrt{b-a}\sqrt{\omega(a)}}{\sqrt{2} \sqrt{p}} \big( 1 + \mathcal{O}(p^{-1})\big),
\end{equation*}
as $p \to \infty$, 
which proves the first part of the statement. 

For the second part, again with~\eqref{eq:ptilde}, 
we compute
\begin{equation*}
    P_p(b) = \frac{p_p(b)}{p_p(a)} = \frac{\widetilde{p}_p(1)}{\widetilde{p}_p(-1)} = 
    (-1)^p \sqrt{\frac{\omega(a)}{\omega(b)}}\big( 1+ \mathcal{O}(p^{-1}) \big),
\end{equation*}
as $p \to \infty$, which proves the second part of the statement.

Finally, by the first part of the statement, there exists $r_0\in\mathbb{N}$ such that
\begin{equation*}
	\frac{1}{2}\,\frac{(b-a)\,\omega(a)}{2r}\le \|P_r\|^2_{L^2_\omega(a,b)}\le 2\,\frac{(b-a)\,\omega(a)}{2r} \qquad \text{for all~} r\ge r_0.
\end{equation*}
Since $\omega$ is continuous on~$[a,b]$ by~\eqref{hp:H3}, 
assumption~\eqref{hp:H2} gives $C^{-1}\le\omega(a)\le C$. 
Hence, \eqref{eq:normbounds} holds for all $r\ge r_0$ with $C_\omega=4C$. 
The two-sided bound~\eqref{eq:normbounds} holds 
for all $r\in\mathbb{N}_0$ upon possibly enlarging~$C_\omega$.
\end{proof}
We emphasize that Proposition~\ref{prop:2} 
is an asymptotic statement for a fixed weight on a fixed interval.
The degree beyond which the asymptotic expansions hold, 
the constants in the terms~$\mathcal{O}(p^{-1})$, 
and hence~$C_\omega$ in \eqref{eq:normbounds}, depend on~$\omega$ and on~$(a,b)$.
Proposition~\ref{prop:2} provides no uniformity with respect to families of weights or intervals.
For the exponential weights used in the subsequent sections, 
such uniformity, as well as non-asymptotic versions of the statements in Proposition~\ref{prop:2}, 
are provided in Proposition~\ref{prop:expweight} below.
\begin{lemma}[Estimate for~$F_p$]\label{lem:4}
Assume \eqref{hp:H1}, \eqref{hp:H2}, \eqref{hp:H3}. 
For all $x \in [a,b]$ and all $p\ge1$, 
it holds
\begin{equation*}
\| F_p(\cdot,x) \|^2_{L^2(a,b)} 
\lesssim 
\frac{b-a}{p} 
\left(
1+ \left(\frac{R}{b-a}\right)^2 \frac{1}{(1-\frac{b-a}{R})^5} \max_{r=0,\ldots,p} |P_r(x)|^2 
\right)
\end{equation*}
with $R$ as in \eqref{hp:H3}.
Here the implicit constant  
depends only on~$C$ in~\eqref{hp:H2}, 
on the constant hidden in~\eqref{hp:H3}, 
and on~$C_\omega$ in~\eqref{eq:normbounds}.
\end{lemma}
\begin{proof}
By Lemma~\ref{lem:pointwise}, 
$F_p(\cdot,x)$ is $L^2(a,b)$-orthogonal to~$\mathbb{P}_{p-1}(a,b)$.
Hence, its expansion in the Legendre basis~$\{L_q\}_{q \ge 0}$ is of the form 
\begin{equation*}
F_p(t,x) = \sum_{q=p}^\infty f_{p,q}(x) L_q(t), \quad \text{where} \quad 
f_{p,q}(x) = \frac{2q+1}{b-a} \int_a^b F_p(t,x) L_q(t) \dd t,
\end{equation*}
due to \eqref{eq:28}. 
Let $v_q(t) := \int_a^t L_q(s) \dd s = \frac{b-a}{2(2q+1)} ( L_{q-1}(t) - L_{q+1}(t) )$, 
see again~\eqref{eq:28}. 
We have, from the definition of~$F_p$ in~\eqref{eq:33},
\begin{equation*}
    \int_a^b F_p(t,x) L_q(t) \dd t = v_q(x) - \int_a^b K_p(s,x) \omega(s) v_q(s) \dd s = \frac{b-a}{2(2q+1)} \Big( \big(L_{q-1}(x) - L_{q+1}(x)\big) - \big(c_{p,q-1}(x) - c_{p,q+1}(x)\big) \Big),
\end{equation*}
where $c_{p,q}(x) := \int_a^b K_p(s,x) L_q(s) \omega(s) \dd s$. Substituting this into the expression for $f_{p,q}$, we obtain
\begin{equation*}
    f_{p,q}(x) = \frac{1}{2} \Big( \big(L_{q-1}(x) - L_{q+1}(x)\big) - \big(c_{p,q-1}(x) - c_{p,q+1}(x)\big) \Big).
\end{equation*}
Taking into account the first identity in~\eqref{eq:28}, we estimate the squared $L^2$-norm of $F_p$ as
\begin{equation*}
    \| F_p(\cdot,x) \|^2_{L^2(a,b)} 
= (b-a)\sum_{q=p}^\infty \frac{(f_{p,q}(x))^2}{2q+1} 
\le 2 (b-a)\Bigg( \underbrace{\sum_{q=p}^\infty \frac{(L_{q-1}(x) - L_{q+1}(x))^2}{2q+1}}_{=:S_1} 
+ \underbrace{\sum_{q=p}^\infty \frac{(c_{p,q-1}(x))^2 + (c_{p,q+1}(x))^2}{2q+1}}_{=:S_2}\Bigg).
\end{equation*}
For the sum~$S_1$, 
we use the estimate
\begin{equation}\label{eq:29bis}
	|L_{q-1}(x) - L_{q+1}(x)| \le \frac{2}{\sqrt{q}}, \qquad q\ge1,
\end{equation}
which holds uniformly in $x \in [a,b]$ 
(see, e.g., \cite[Equation~27]{AntonovKholshevnikovShaidulin2010}),
and gives~$S_1\le 4/p$.
\\ 
For the sum~$S_2$, we estimate $c_{p,q}(x)$ for $q \ge p-1$ and $p \ge 1$. 
Using the definition of $K_p(s,x)$ and the 
Taylor expansion of $\omega(s)$ about~$a$ (which converges in $[a,b]$ due to \eqref{hp:H3})
we get
\begin{equation*}
c_{p,q}(x) = \sum_{r=0}^p \frac{P_r(x)}{\| P_r \|^2_{L^2_\omega(a,b)}} 
\sum_{m=0}^\infty \frac{\omega^{(m)}(a)}{m!} \int_a^b P_r(s) (s-a)^m L_q(s) \dd s.
\end{equation*}
By the $L^2(a,b)$-orthogonality of the Legendre polynomials $L_q$,
the integral vanishes for $r+m < q$.
We can write the second sum only for $m \ge \max\{q-r,0\}$.  
We compute, 
with \eqref{eq:normbounds}, \eqref{hp:H2}, 
and assumption \eqref{hp:H3},
\begin{equation} \label{eq:34}
\begin{aligned}
    \left| \sum_{m={\max\{q-r,0\}}}^\infty \frac{\omega^{(m)}(a)}{m!} \int_a^b P_r(s) (s-a)^m L_q(s) \dd s \right|  
    &\lesssim 
      \sum_{m={\max\{q-r,0\}}}^\infty \| P_r \|_{L^2(a,b)} \| L_q \|_{L^2(a,b)} \left(\frac{b-a}{R}\right)^m
    \\ &\lesssim 
       \frac{b-a}{\sqrt{{(r+1)(q+1)}}} \sum_{m={\max\{q-r,0\}}}^\infty \left(\frac{b-a}{R}\right)^m
       \\ & \le 
           \frac{b-a}{\sqrt{{(r+1)(q+1)}}} \frac{1}{1-\frac{b-a}{R}} \left(\frac{b-a}{R}\right)^{q-r},
\end{aligned}
\end{equation}
and arrive at 
\begin{equation*}
\begin{aligned}
    |c_{p,q}(x)| & \lesssim \max_{r=0,\ldots,p} |P_r(x)| \frac{1}{1-\frac{b-a}{R}} 
    \sum_{r=0}^p \frac{r+1}{b-a} \frac{b-a}{\sqrt{{(r+1)(q+1)}}} \left(\frac{b-a}{R}\right)^{q-r}  
    \\ & \lesssim \max_{r=0,\ldots,p} |P_r(x)|  \frac{1}{(1-\frac{b-a}{R})^2} 
    \frac{\sqrt{p}}{\sqrt{q+1}} \left(\frac{b-a}{R}\right)^{q-p},
\end{aligned}
\end{equation*}
where we used~\eqref{eq:normbounds} and, 
for $p\ge1$,
$\sum_{r=0}^p\sqrt{r+1}\,\big(\frac{b-a}{R}\big)^{p-r}\le\sqrt{2p}\,\big(1-\frac{b-a}{R}\big)^{-1}$.
Finally, summing over $q \ge p-1$
\begin{equation*}
\begin{aligned}
   S_2\lesssim\sum_{q=p-1}^{\infty} \frac{(c_{p,q}(x))^2}{2q+1} 
& \lesssim \max_{r=0,\ldots,p} |P_r(x)|^2 \frac{1}{(1-\frac{b-a}{R})^{4}} 
   \sum_{q=p-1}^{\infty} \frac{1}{2q+1}\frac{p}{{(q+1)}} \left(\frac{b-a}{R}\right)^{2(q-p)}
  \\ & \lesssim \left(\frac{R}{b-a}\right)^2 \frac{1}{(1-\frac{b-a}{R})^5} 
       \frac{1}{p} \max_{r=0,\ldots,p} |P_r(x)|^2.
\end{aligned}
\end{equation*}
Combining the estimates of~$S_1$ and~$S_2$ yields the claim.
\end{proof}
The following theorem is an immediate consequence of \eqref{eq:pointwise-inf} and Lemma~\ref{lem:4}.

\begin{theorem}[Final pointwise estimate] \label{th:1}
Let~$\omega$ be a weight on~$(a,b)$ satisfying~\eqref{hp:H1},
\eqref{hp:H2}, and~\eqref{hp:H3}.
Then, for $p\ge1$ and $u \in H^1(a,b)$,
the following holds, for all $x \in [a,b]$:
\begin{equation*}
    \big| u(x)-\Pi^\omega_p u(x) \big|^2
    \lesssim \frac{b-a}{p} \left(1+\left(\frac{R}{b-a}\right)^2 \frac{1}{(1-\frac{b-a}{R})^5}
              \max_{r=0,\ldots,p} | P_r(x)|^2 \right)
              \inf_{q_{p-1}\in\mathbb{P}_{p-1}(a,b)}\| u'-q_{p-1} \|^2_{L^2(a,b)}.
\end{equation*}
Here, the constant hidden in $\lesssim$ 
depends only on~$C$ in~\eqref{hp:H2}, 
on the constant hidden in~\eqref{hp:H3}, 
and on~$C_\omega$ in~\eqref{eq:normbounds}.
\end{theorem}
\begin{remark}[{Estimate with non-optimal dependence on~$p$}] \label{rem:10}
Let $\omega$ be a weight satisfying \eqref{hp:H1} and \eqref{hp:H2}.
Then, for all $p \in \mathbb{N}_0$, $u \in H^1(a,b)$, and $x\in[a,b]$, we have
\begin{equation}\label{eq:fixedp}
	\big| u(x)-\Pi^\omega_p u(x) \big|^2
	\lesssim \, (p+1)^2\,(b-a) \inf_{q_{p-1}\in\mathbb{P}_{p-1}(a,b)}\| u'-q_{p-1} \|^2_{L^2(a,b)},
\end{equation}
where the hidden constant depends only on the constant~$C$ in~\eqref{hp:H2}.
The factor $(p+1)^2$ in~\eqref{eq:fixedp} is not optimal. 
On the other hand, 
\eqref{eq:fixedp} requires neither~\eqref{hp:H3} 
nor any asymptotic information on~$\{P_r\}_{r\ge0}$,
and it is sufficient whenever the dependence on~$p$ is irrelevant, 
as in the $h$-version of Theorem~\ref{th:4} below, where $p_t$ is fixed. 
To see~\eqref{eq:fixedp}, 
we estimate $\|F_p(\cdot,x)\|_{L^2(a,b)}$ in~\eqref{eq:pointwise-inf}
in a different way than the argument in the proof of Lemma \ref{lem:4}. 
By~\eqref{eq:32}, 
by the Cauchy--Schwarz inequality, 
and~\eqref{hp:H2}, 
for all $s\in[a,b]$, it holds 
\begin{equation*}
\Big|\int_s^b K_p(t,x)\,\omega(t)\dd t\Big| 
\le 
\|K_p(\cdot,x)\|_{L^2_\omega(a,b)}\Big(\int_a^b\omega(t)\dd t\Big)^{1/2} 
\lesssim p+1.
\end{equation*}
Hence, 
$\|F_p(\cdot,x)\|_{L^2(a,b)}
\le \|\mathbbm{1}_{[a,x]}\|_{L^2(a,b)} + (b-a)^{1/2}\sup_{s\in[a,b]}\big|\int_s^b K_p(t,x)\,\omega(t)\dd t\big| 
\lesssim (p+1)(b-a)^{1/2}$,
and~\eqref{eq:fixedp} follows from~\eqref{eq:pointwise-inf}.
\end{remark}

\subsection{\texorpdfstring{$p$-Convergence on a Single Interval}{}} \label{sec:p}
We derive~$p$-version projection errors for the following projector. 
\begin{definition} \label{def:1}
Let $u \in L_\omega^2(a,b)$ be a function that is right-continuous at $t=a$.
We define $\mathcal{P}^p u \in \mathbb{P}_p(a,b)$, $p \ge 1$, 
as the unique polynomial satisfying the following~$p+1$ conditions:
\begin{equation} \label{eq:35}
	\begin{aligned}	
(\mathcal{P}^{p} u - u, q_{p-1})_{L^2_\omega(a,b)} = 0 \qquad \text{for all~} 
q_{p-1} \in \mathbb{P}_{p-1}(a,b),
\end{aligned}
\end{equation}
and
\begin{equation} \label{eq:36}
    \mathcal{P}^{p} u(a) = u(a).
\end{equation}
For $p=0$, define $\mathcal{P}^0 u \in \mathbb{P}_0(a,b)$ using only~\eqref{eq:36}.
\end{definition}
\begin{lemma}[$\mathcal{P}^{p}$ is well-defined]
Assume \eqref{hp:H1}. Then, for any $p\ge 0$, the operator~$\mathcal{P}^{p}$ in Definition \ref{def:1} is well-defined.
\end{lemma}
\begin{proof}
Given $u \in L_\omega^2(a,b)$ that is right-continuous at $t=a$, let~$u^1_{p}$ and~$u^2_{p}$ be two polynomials in $\mathbb{P}_{p}(a,b)$ satisfying~\eqref{eq:35}--\eqref{eq:36}. We can write
\begin{equation*}
    u_{p}^1 - u_{p}^2 = \sum_{r=0}^{p} v_r P_r, \qquad v_r := \frac{(u^1_{p}-u^2_{p}, P_r)_{L^2_\omega(a,b)}}{\| P_r \|^2_{L^2_\omega(a,b)}}.
\end{equation*}
From \eqref{eq:35}, it follows that~$(u_{p}^1-u_{p}^2, P_r)_{L^2_\omega(a,b)} = 0$ 
for $r=0,\ldots,p-1$, which implies that~$v_r=0$ for~$r=0,\ldots,p-1$. 
Thus, $u_{p}^1 - u_{p}^2 = v_{p} P_{p}$. 
By~\eqref{eq:36} and~$P_{p}(a)=1$, we deduce that~$v_{p}=0$. 
This proves uniqueness, and existence follows by finite-dimensionality. 
\end{proof}
For~$u$ as in Definition~\ref{def:1}, it holds
\begin{equation}\label{eq:38}
	\mathcal{P}^p u = \Pi^\omega_p u + \big(u(a)-\Pi^\omega_p u(a)\big)\,P_p.
\end{equation}
Indeed, for $p\ge1$, both $\mathcal{P}^p u$ and $\Pi^\omega_p u$ satisfy~\eqref{eq:35},
so that $\mathcal{P}^p u-\Pi^\omega_p u\in\mathbb{P}_p(a,b)$ 
is $L^2_\omega(a,b)$-orthogonal to~$\mathbb{P}_{p-1}(a,b)$, 
i.e., it is a multiple of~$P_p$. 
Evaluating at~$t=a$ and using~\eqref{eq:36} and $P_p(a)=1$ gives~\eqref{eq:38}.
For $p=0$, \eqref{eq:38} reduces to $\mathcal{P}^0u\equiv u(a)$, since $P_0\equiv1$.
\begin{lemma}[Preliminary estimate of the projection error] \label{lem:5}
Let~$\omega$ be a weight satisfying~\eqref{hp:H1}, 
and let $u \in L_\omega^2(a,b)$ be right-continuous at $t=a$. 

Then, for any~$p \in \mathbb{N}_0$, we have
\begin{equation} \label{eq:51bis}
	\| u - \mathcal{P}^{p} u \|^2_{L_\omega^2(a,b)} 
= 
\| u -  \Pi_{p}^\omega u \|^2_{L_\omega^2(a,b)} 
+ \| P_{p} \|^2_{L_\omega^2(a,b)} \big| u(a) - \Pi^\omega_p u(a) \big|^2.
\end{equation}
\end{lemma}
\begin{proof}
By~\eqref{eq:38}, 
we have $u - \mathcal{P}^{p} u = (u - \Pi_{p}^\omega u) - \big(u(a)-\Pi^\omega_p u(a)\big) P_{p}$. 
Since $u - \Pi_{p}^\omega u$ 
is $L^2_\omega(a,b)$-orthogonal to $P_p \in \mathbb{P}_p(a,b)$, 
the statement follows.
\end{proof}
\begin{theorem}[Estimate of the projection error] \label{th:2}
Let~$\omega$ be a weight defined on~$(a,b)$ 
satisfying~\eqref{hp:H1}, \eqref{hp:H2}, and~\eqref{hp:H3}, 
and let $u \in$ $H^1(a,b)$. 

Then, for any $p\ge1$, 
we have
\begin{equation*}
\| u - \mathcal{P}^{p} u \|^2_{L^2_\omega(a,b)}
\lesssim
\| u  - \Pi_{p} u \|^2_{L^2(a,b)}
+ \frac{(b-a)^2}{p^2} \left(1+\left(\frac{R}{b-a}\right)^2 \frac{1}{(1-\frac{b-a}{R})^5} \right)
    \inf_{q_{p-1}\in \mathbb{P}_{p-1}(a,b)} \| u' - q_{p-1} \|^2_{L^2(a,b)},
\end{equation*}
with the constant hidden in $\lesssim$ 
depending only on~$C$ in~\eqref{hp:H2}, 
on the constant hidden in~\eqref{hp:H3}, 
and on~$C_\omega$ in~\eqref{eq:normbounds}.
It is independent of~$u$ and~$p$,
where $\Pi_{p}$ is the $L^2(a,b)$ projector ($\omega=1$) into $\mathbb{P}_{p}(a,b)$,
and the constant  $R > b-a $ is as in~\eqref{hp:H3}.
\end{theorem}
\begin{proof}
The statement follows from \eqref{eq:51bis}, \eqref{eq:normbounds}, 
and Theorem~\ref{th:1} with $x=a$ (recall that $P_r(a)=1$ for all~$r$),
together with $\| u  - \Pi_{p}^\omega u \|^2_{L^2_\omega(a,b)}\lesssim \| u  - \Pi_{p} u \|^2_{L^2(a,b)}$, 
which holds by~\eqref{hp:H2}, 
since $\Pi_{p}^\omega u$ is the best approximation of~$u$ in $\mathbb{P}_{p}(a,b)$ 
with respect to the $L^2_\omega(a,b)$ norm.
\end{proof}
\begin{cor}[Estimate of the projection error for high Sobolev regularity] \label{cor:1}
Let~$\omega$ be a weight defined on~$(a,b)$ satisfying~\eqref{hp:H1}, \eqref{hp:H2}, and~\eqref{hp:H3}. 
Let  $p\ge1$, and let~$v \in H^{s+1}(a,b)$, for some integer $1 \le s \le p$.

Then, 	
\begin{equation*}
\| v - \mathcal{P}^{p} v \|^2_{L^2(a,b)} 
\lesssim 
\left(\frac{b-a}{2}\right)^{2(s+1)}\frac{1}{p^2} \frac{(p-s)!}{(p+s)!} 
\left(1+\left(\frac{R}{b-a}\right)^2 \frac{1}{(1-\frac{b-a}{R})^5} \right) | v |^2_{H^{s+1}(a,b)} 
\end{equation*}
where the constant implicit in $\lesssim$ 
depends on~$\omega$ only as in Theorem~\ref{th:2} and is independent of~$s$ and~$p$.
\end{cor}
\begin{proof}
The estimate follows from Theorem~\ref{th:2} 
by applying standard polynomial approximation estimates 
for~$\| v  - \Pi_{p} v \|^2_{L^2(a,b)}$ and~$\inf_{q_{p-1}\in \mathbb{P}_{p-1}(a,b)} \| v' - q_{p-1} \|^2_{L^2(a,b)}$; 
see~\cite[Chap.~3]{Schwab1998}.
\end{proof}
\subsection{\texorpdfstring{$hp$-Error Bound in Weighted Norm}{}}\label{sec:hp}
Consider a uniform mesh of~$[0,T]$ 
defined by~$0=t_0 < t_1 < \ldots < t_{N_t} = T$, 
with~$t_j = h_tj$ for~$j=0,\ldots,N_t$, and $h_t=T/{N_t}$. 
On this mesh, for~$k\ge 0$, 
we denote by~$S_{h_t}^{p_t,k}(0,T)$ 
the space of splines of regularity at least~$C^k([0,T])$ 
and uniform polynomial degree~$p_t$. 
In this section, 
we will restrict ourselves to the case of an exponential weight (see~\eqref{hp:H4} below). 
In particular, the $hp$-convergence analysis requires the property $\omega(s)\omega(t) = \omega(s+t)$.
\begin{definition} \label{def:2}
Let $\omega$ be a weight satisfying~\eqref{hp:H1}. 
For $p_t \ge 1$, 
we define the projection 
operator~$\mathcal{P}_{h_t}^{p_t} : C^0([0,T]) \to S_{h_t}^{p_t,0}(0,T)$ 
by the following conditions: 
for all~$i=1,\ldots, N_t$,
\begin{equation} \label{eq:Ppt1}
(\mathcal{P}_{h_t}^{p_t} v-v,  q_{p_t-1})_{L_\omega^2(t_{i-1},t_i)} = 0 \qquad \text{for all~} q_{p_t-1} \in \mathbb{P}_{p_t-1}(t_{i-1},t_i),
\end{equation}
and
\begin{equation} \label{eq:Ppt2}
	\mathcal{P}_{h_t}^{p_t} v (t_{i-1}^+) = \mathcal{P}_{h_t}^{p_t} v (t_{i-1}^-),
\end{equation}
where 
$\mathcal{P}_{h_t}^{p_t} v (t_i^{\pm}) := \lim_{t \to t_i^{\pm}} \mathcal{P}_{h_t}^{p_t} v (t)$, 
with the initial condition $\mathcal{P}_{h_t}^{p_t} v (t_0^-) =  v(0)$.
\end{definition}
 
Let $\{P_r^i\}_{r \ge 0}$ be the orthogonal polynomial basis of~$L_\omega^2(t_{i-1},t_i)$, 
normalized so that $P_r^i(t_{i-1})=1$. 
We emphasize that the weight~$\omega$ is defined globally on~$(0,T)$. 
The orthogonality on each subinterval is therefore taken 
with respect to the restriction of~$\omega$ to that subinterval.
\begin{proposition}[$\mathcal{P}_{h_t}^{p_t}$ is well-defined]
Assume \eqref{hp:H1}. 
Then, for any $p_t\ge 1$, the operator~$\mathcal{P}_{h_t}^{p_t}$ in Definition \ref{def:2} is well-defined.
\end{proposition}
\begin{proof}
Given~$v\in C^0([0,T])$, 
for any~$i=1,\ldots, N_t$, let~$v_1^i$ and $v_2^i$ be two polynomials in~$\mathbb{P}_{p_t}(t_{i-1},t_i)$ satisfying~\eqref{eq:Ppt1}. 
We can write
	\begin{equation*}
		v_1^i(t) - v_2^i(t) = \sum_{r=0}^{p_t} c_r^i P_r^i(t) \quad \text{for~} t \in [t_{i-1},t_i], \qquad c_r^i = \frac{(v_1^i-v_2^i,  P_r^i)_{L_\omega^2(t_{i-1},t_i)}}{(P_r^i,  P_r^i)_{L_\omega^2(t_{i-1},t_i)}}.
	\end{equation*}
From~\eqref{eq:Ppt1}, 
we obtain~$c_r^i = 0$ for $r=0,\ldots,p_t-1$.	
Thus, $v_1^i-v_2^i = c_{p_t}^i P_{p_t}^i$ on~$[t_{i-1},t_i]$.
By induction on~$i$, we show that~$c_{p_t}^i = 0$ for all~$i=1,\ldots,N_t$.
For~$i=1$, the initial condition in the definition of~$\mathcal{P}_{h_t}^{p_t}$ implies that~$v_1^1(t_0)-v_2^1(t_0)=0$. 
From this and~$P_r^1(t_{0})=1$, we deduce~$c_{p_t}^1 = 0$. Assume that~$c_{p_t}^i = 0$ for a given~$i\ge 1$. 
Then, by~\eqref{eq:Ppt2}, we have that~$v_1^{i+1}(t_{i})-v_2^{i+1}(t_{i})=0$. 
From this and~$P_r^{i+1}(t_{i})=1$, 
we deduce~$c_{p_t}^{i+1} = 0$, and the induction argument is complete. 
This proves uniqueness, and existence follows from finite-dimensionality.
\end{proof}
For~$v\in C^0([0,T])$ and $i=0,\ldots,N_t$, define the nodal error
\begin{equation} \label{eq:40}
	E^i_{p_t}(v):= v(t_i)- \mathcal{P}_{h_t}^{p_t} v (t_i).
\end{equation}
By definition, $E_{p_t}^0(v) = 0$. 
We also define, for $j=1,\ldots,N_t$, the weighted nodal increment
\begin{equation} \label{eq:43}
	R_{p_t}^j(v) :=  P_{p_t}^j(t_j) E_{p_t}^j(v)\omega(t_j) - E_{p_t}^{j-1}(v)\omega(t_{j-1}).
\end{equation} 
We now prove a generalization of \eqref{eq:51bis}.
\begin{proposition}[Preliminary estimate of the projection error] \label{prop:3}
Assume \eqref{hp:H1}.
Let $v\in C^0([0,T])$ and, for $i=1,\ldots,N_t$, 
denote by~$\Pi^{\omega,i}_{p_t}$ the $L^2_\omega(t_{i-1},t_i)$-orthogonal projection into~$\mathbb{P}_{p_t}(t_{i-1},t_i)$.

Then, for $i=1,\ldots,N_t$, it holds
\begin{equation} \label{eq:54bis}
\begin{aligned}
	\| v-\mathcal{P}_{h_t}^{p_t} v \|^2_{L_\omega^2(t_{i-1},t_i)} \le & \inf_{q_{p_t} \in \mathbb{P}_{p_t}(t_{i-1},t_i)} \| v - q_{p_t}  \|^2_{L_\omega^2(t_{i-1},t_i)} 
	\\ \quad & + 2\,\Big(\big| \big(v-\Pi^{\omega,i}_{p_t} v\big)(t_{i-1}) \big|^2 + |E_{p_t}^{i-1}(v)|^2\Big)\ \|P_{p_t}^i \|^2_{L_\omega^2(t_{i-1},t_i)}.
\end{aligned}
\end{equation}
\end{proposition}
\begin{proof}
Fix $i\in\{1,\ldots,N_t\}$.
Both $(\mathcal{P}_{h_t}^{p_t} v)_{|_{[t_{i-1},t_i]}}$ and $\Pi^{\omega,i}_{p_t} v$ 
satisfy~\eqref{eq:Ppt1} on~$(t_{i-1},t_i)$. 
Hence, it holds 
\begin{equation*}
	(\mathcal{P}_{h_t}^{p_t} v)_{|_{[t_{i-1},t_i]}} = \Pi^{\omega,i}_{p_t} v + \alpha^i_{p_t} P^i_{p_t}
\end{equation*}
for some $\alpha^i_{p_t}\in\R$. 
Evaluating this identity at~$t_{i-1}^+$, 
and using $P^i_{p_t}(t_{i-1})=1$, \eqref{eq:Ppt2}, 
and the definition~\eqref{eq:40}
(for $i=1$, recall the initial condition in Definition~\ref{def:2} and $E^0_{p_t}(v)=0$), 
we get
\begin{equation*}
	\Pi^{\omega,i}_{p_t} v(t_{i-1}) + \alpha^i_{p_t} = \mathcal{P}_{h_t}^{p_t} v(t_{i-1}^+) = \mathcal{P}_{h_t}^{p_t} v(t_{i-1}^-) = v(t_{i-1}) - E^{i-1}_{p_t}(v),
\end{equation*}
which gives 
$\alpha^i_{p_t} = \big(v-\Pi^{\omega,i}_{p_t} v\big)(t_{i-1}) - E^{i-1}_{p_t}(v)$. 
As a consequence, $v-\mathcal{P}_{h_t}^{p_t} v = (v-\Pi^{\omega,i}_{p_t} v) - \alpha^i_{p_t} P^i_{p_t}$ on~$(t_{i-1},t_i)$. 
Since $v-\Pi^{\omega,i}_{p_t} v$ is $L^2_\omega(t_{i-1},t_i)$-orthogonal to 
$P^i_{p_t} \in \mathbb{P}_{p_t}(t_{i-1},t_i)$, 
and $\Pi^{\omega,i}_{p_t} v$ is the best approximation of~$v$ 
in~$\mathbb{P}_{p_t}(t_{i-1},t_i)$ with respect to the $L^2_\omega(t_{i-1},t_i)$ norm,
we obtain~\eqref{eq:54bis}.
\end{proof}
In \eqref{eq:54bis}, the term $|E_{p_t}^{i-1}(v)|^2$ appears. 
This is the additional term arising in the analysis of the $hp$-convergence with respect to the $p$-convergence. 
In the next two lemmas, 
we derive identities for the weighted nodal error in terms of the increments $R_{p_t}^j$ defined in~\eqref{eq:43}.
\begin{lemma}[Preliminary identity for the weighted nodal error] \label{lem:7}
Assume \eqref{hp:H1}. 
For $i=1,\ldots,N_t$, we have
\begin{equation*}
	E_{p_t}^i(v)\omega(t_i) = \sum_{j=1}^i\Big[\prod_{\ell=j}^{i}P_{p_t}^\ell(t_\ell)\Big]^{-1}  R_{p_t}^j(v).
\end{equation*}
\end{lemma}
\begin{proof}
	We prove the claim by induction on $i$. Using $E_{p_t}^0(v) = 0$, 
	we readily obtain $ E_{p_t}^1(v)\omega(t_1) = \big(P_{p_t}^1(t_1)\big)^{-1} R_{p_t}^1(v)$.
	We make the inductive hypothesis that, for a generic $k \ge 1$, 
	\begin{equation*}
		E_{p_t}^k(v)\omega(t_k) = \sum_{j=1}^k \Big[\prod_{\ell=j}^{k}P_{p_t}^\ell(t_\ell)\Big]^{-1} R_{p_t}^j(v),
	\end{equation*}
	and prove that the formula is valid for~$k+1$.
	From the definition in~\eqref{eq:43}, we write
	\begin{equation*}
		P_{p_t}^{k+1}(t_{k+1}) E_{p_t}^{k+1}(v)\omega(t_{k+1}) = E_{p_t}^k(v)\omega(t_k) + R_{p_t}^{k+1}(v),
	\end{equation*}
	from which, by the inductive hypothesis, we obtain
	\begin{equation*}
		\begin{aligned}
			P_{p_t}^{k+1}(t_{k+1}) E_{p_t}^{k+1}(v)\omega(t_{k+1}) = \sum_{j=1}^k \Big[\prod_{\ell=j}^{k}P_{p_t}^\ell(t_\ell)\Big]^{-1} R_{p_t}^j(v) + R_{p_t}^{k+1}(v) = \sum_{j=1}^{k+1} \Big[\prod_{\ell=j}^{k}P_{p_t}^\ell(t_\ell)\Big]^{-1} R_{p_t}^j(v).
		\end{aligned}
	\end{equation*}
	Dividing both sides by~$P_{p_t}^{k+1}(t_{k+1})$ completes the argument.
\end{proof}
\begin{lemma}[Identity for the weighted nodal error] \label{lem:8}
Assume \eqref{hp:H1}. Set $R_{p_t}^0 := 0$. Then, for $i=1,\ldots,N_t$, we have
	\begin{equation*}
		E_{p_t}^i(v)\omega(t_i) =  \sum_{j=1}^i \big( R_{p_t}^j(v) - R_{p_t}^{j-1}(v) \big) 
		\Big(\sum_{k=j}^{i}\Big[\prod_{\ell=k}^{i}P_{p_t}^\ell(t_\ell)\Big]^{-1}\Big). 
	\end{equation*}
\end{lemma}
\begin{proof}
	We combine Lemma~\ref{lem:7} with a summation-by-parts formula 
	and obtain
	\begin{equation*}
		\begin{aligned}
			E_{p_t}^i(v)\omega(t_i) 
			&= \sum_{j=1}^{i-1} \Big[\prod_{\ell=j}^iP_{p_t}^{\ell}(t_{\ell})\Big]^{-1} 
			R_{p_t}^j(v)+
			\big(P_{p_t}^{i}(t_{i})\big)^{-1} 
			R_{p_t}^i(v) \\
			&= \sum_{j=1}^{i-1} R_{p_t}^j(v) 
			\Big(\sum_{k=j}^{i}\Big[\prod_{\ell=k}^{i}P_{p_t}^{\ell}(t_{\ell})\Big]^{-1}-\sum_{k=j+1}^{i}\Big[\prod_{\ell=k}^{i}P_{p_t}^{\ell}(t_{\ell})\Big]^{-1}\Big) 
			+ 	\big(P_{p_t}^{i}(t_{i})\big)^{-1}
			R_{p_t}^i(v) \\
			& = \sum_{j=1}^i R_{p_t}^j(v) \Big(\sum_{k=j}^{i}\Big[\prod_{\ell=k}^{i}P_{p_t}^{\ell}(t_{\ell})\Big]^{-1}\Big)
			- \sum_{j=1}^{i-1} R_{p_t}^j(v) 
			\Big(\sum_{k=j+1}^{i}\Big[\prod_{\ell=k}^{i}P_{p_t}^{\ell}(t_{\ell})\Big]^{-1}\Big)
			\\
			&=\sum_{j=1}^i R_{p_t}^j(v) \Big(\sum_{k=j}^{i}\Big[\prod_{\ell=k}^{i}P_{p_t}^{\ell}(t_{\ell})\Big]^{-1}\Big)
			-\sum_{j=1}^i R_{p_t}^{j-1}(v)\Big(\sum_{k=j}^{i}\Big[\prod_{\ell=k}^{i}P_{p_t}^{\ell}(t_{\ell})\Big]^{-1}\Big),
			\\ 
		\end{aligned}
	\end{equation*}
	where, in the last step, we used~$R_{p_t}^0(v) \equiv 0$. Factoring out $\sum_{k=j}^{i}\Big[\prod_{\ell=k}^{i}P_{p_t}^{\ell}(t_{\ell})\Big]^{-1}$
	yields the result.
\end{proof}
From now on, we fix the weight to be of the form
\begin{equation} \tag{H4} \label{hp:H4}
	\omega(t) := e^{\kappa t/T}, \qquad \kappa \in \{-1,0,1\}.
\end{equation}
We specialize the estimate of  Proposition~\ref{prop:2} to the exponential weight.
\begin{proposition}[Estimates for the orthogonal polynomial basis with exponential weight]
\label{prop:expweight} 
Let $\omega$ be as in~\eqref{hp:H4}, and let $0\le a<b\le T$. Then, for all $p\ge1$, we have
\begin{equation}\label{eq:expnorm}
    \frac{(b-a)\,\omega(a)}{2p+2} \le \| P_p \|^2_{L^2_\omega(a,b)} \le \frac{(b-a)\,\omega(a)}{2p}.
\end{equation}
Moreover, it holds
\begin{equation}\label{eq:expend}
	\bigg| (-1)^p \sqrt{\frac{\omega(b)}{\omega(a)}}\,P_p(b) - 1 \bigg| \le \frac{b-a}{2pT}.
\end{equation}
\end{proposition}
\begin{proof}
Note that $\omega'(t)=\frac{\kappa}{T} \omega(t)$. 
Since $P_p'$ and $(t-a)P_p'-p\,P_p$ belong to~$\mathbb{P}_{p-1}(a,b)$, 
the orthogonality of~$P_p$ gives
\begin{equation*}
\int_a^b P_p(t) P_p'(t)\,\omega(t)\dd t = 0, \qquad \int_a^b (t-a)\,P_p(t) P_p'(t)\,\omega(t)\dd t = p\,\|P_p\|^2_{L^2_\omega(a,b)}.
\end{equation*}
We integrate over~$(a,b)$ the identities 
\begin{equation*}
\begin{aligned}
	\big((P_p)^2\,\omega\big)' & =2P_pP_p'\,\omega+\frac{\kappa}{T} (P_p)^2\,\omega,
	\\ \big((t-a)(P_p)^2\,\omega\big)' & =(P_p)^2\,\omega+2(t-a)P_pP_p'\,\omega+\frac{\kappa}{T}(t-a)(P_p)^2\,\omega.
\end{aligned}
\end{equation*} 
Using $P_p(a)=1$, we obtain
\begin{align}
	\label{eq:new_eq} \omega(b)\,(P_p(b))^2 &= \omega(a)+\frac{\kappa}{T}\,\|P_p\|^2_{L^2_\omega(a,b)}, 
	\\ (b-a)\,\omega(b)\,(P_p(b))^2 &= (2p+1)\,\|P_p\|^2_{L^2_\omega(a,b)} + \frac{\kappa}{T}\int_a^b (t-a)\,(P_p(t))^2\,\omega(t) \dd t, \nonumber 
\end{align}
and, inserting the first identity into the second one,
\begin{equation*}
	(2p+1)\,\|P_p\|^2_{L^2_\omega(a,b)} = (b-a)\,\omega(a) + \frac{\kappa}{T}\int_a^b (b-t)\,(P_p(t))^2\,\omega(t) \dd t.
\end{equation*}
Using that $0\le\int_a^b (b-t)\,(P_p(t))^2\,\omega(t) \dd t\le(b-a)\|P_p\|^2_{L^2_\omega(a,b)}$ and $\frac{|\kappa|}{T}(b-a)\le1$, we thus obtain \eqref{eq:expnorm}.

Since $P_p$ has $p$ simple zeros in~$(a,b)$ and $P_p(a)=1$, 
we have $\text{sign}\,P_p(b)=(-1)^p$. 
Hence, by~\eqref{eq:new_eq}, we have
\begin{equation*}
	(-1)^p \sqrt{\frac{\omega(b)}{\omega(a)}}\,P_p(b) - 1 = \left(1+\frac{\kappa}{T}\,\frac{\|P_p\|^2_{L^2_\omega(a,b)}}{\omega(a)}\right)^{1/2}-1,
\end{equation*}
and \eqref{eq:expend} follows from \eqref{eq:expnorm}, 
and $\frac{|\kappa|}{T}\,\frac{\|P_p\|^2_{L^2_\omega(a,b)}}{\omega(a)}\le\frac{b-a}{2pT}$.
\end{proof}
\begin{remark}[Final pointwise estimate with exponential weight] \label{rem:3}
{The weight $\omega$ as in~\eqref{hp:H4} in $[a,b]$, with $0\le a<b\le T$, satisfies \eqref{hp:H1}, \eqref{hp:H2} with $C=e$, and \eqref{hp:H3} with $R=2(b-a)$, 
since 
\begin{equation*}
	|\omega^{(m)}(a)|=\big(\frac{|\kappa|}{T}\big)^m\omega(a)\le 2e\,\frac{m!}{(2(b-a))^m} \quad\quad \text{for all} \quad m\in\mathbb{N}_0.
\end{equation*}
Moreover, \eqref{eq:expnorm} and~\eqref{hp:H2} give~\eqref{eq:normbounds} with $C_\omega=2e$.
Therefore, the hidden constants in Lemma~\ref{lem:4}, Theorem~\ref{th:1}, Theorem~\ref{th:2}, and Corollary~\ref{cor:1} are independent of~$a$, $b$, $T$, $\kappa$, and~$p$.
In particular, since $P_r(a)=1$, Theorem~\ref{th:1} with $x=a$ gives, for all $p\ge1$ and $u\in H^1(a,b)$,
\begin{equation}\label{eq:rem3a}
    \big| u(a)-\Pi^\omega_p u(a) \big|^2
\lesssim
\frac{b-a}{p}\, \inf_{q_{p-1}\in\mathbb{P}_{p-1}(a,b)}\| u'-q_{p-1} \|^2_{L^2(a,b)}.
\end{equation}}
\end{remark}
Remark~\ref{rem:3} applies to each element~$(t_{i-1},t_i)$, 
with hidden constants independent of~$h_t$, $p_t$, $i$, and~$T$.
\begin{lemma}[Identity for the weighted nodal increment] \label{lem:6}
Let~$\omega$ be as in~\eqref{hp:H4}. Then, for all $v \in$ $H^1(0,T)$ and for $i=1,\ldots,N_t$, we have 
\begin{equation} \label{eq:44}
	R^i_{p_t}(v) = \frac{\kappa}{T}(v - \mathcal{P}_{h_t}^{p_t} v, P_{p_t}^i)_{L^2_{\omega}(t_{i-1},t_i)} + (v', P_{p_t}^i)_{L_\omega^2(t_{i-1},{t_i})}.
\end{equation}
\end{lemma}
\begin{proof}
From~\eqref{eq:Ppt1} tested with $q_{p_t-1} = (P_{p_t}^i)'$, applying integration by parts and using~$\omega'(t)=\frac{\kappa}{T}\omega(t)$, we obtain
\begin{equation*}
	\begin{aligned}
		0 & =(\mathcal{P}_{h_t}^{p_t} v-v, (P_{p_t}^i)')_{L_\omega^2(t_{i-1},t_i)}
		\\ &= -((\mathcal{P}_{h_t}^{p_t} v-v)', P_{p_t}^i)_{L_\omega^2(t_{i-1},t_i)} - \frac{\kappa}{T}(\mathcal{P}_{h_t}^{p_t} v-v, P_{p_t}^i)_{L^2_{\omega}(t_{i-1},t_i)} + [(\mathcal{P}_{h_t}^{p_t} v-v) \, P_{p_t}^i \, \omega]_{t_{i-1}}^{t_i}
		\\ & = (v', P_{p_t}^i)_{L_\omega^2(t_{i-1},t_i)} +\frac{\kappa}{T}(v-\mathcal{P}_{h_t}^{p_t} v, P_{p_t}^i)_{L^2_{\omega}(t_{i-1},t_i)} + P_{p_t}^i(t_i) (\mathcal{P}_{h_t}^{p_t} v-v)(t_i) \omega(t_i) - (\mathcal{P}_{h_t}^{p_t} v-v)(t_{i-1}) \omega(t_{i-1}),
	\end{aligned}
\end{equation*}
where, in the last step, we have used the fact that~$(\mathcal{P}_{h_t}^{p_t}v)_{|_{[t_{i-1},t_i]}}' \in \mathbb{P}_{p_t-1}(t_{i-1},t_i)$ and $P_{p_t}^i$ is $L_\omega^2(t_{i-1},t_i)$-orthogonal to $\mathbb{P}_{p_t-1}$, as well as $P_{p_t}^i(t_{i-1})=1$. The result then follows from the definitions in~\eqref{eq:40} and~\eqref{eq:43}.
\end{proof}
\begin{lemma}[Estimate of the weighted nodal increments] \label{lem:9}
Let $\omega$ be as in \eqref{hp:H4}. 
Then, for all $v \in H^2(0,T)$ and $i=1,\ldots,N_t$, it holds true that
\begin{equation*}
\begin{aligned}
	\sum_{j=1}^i \big| R_{p_t}^j(v) - R_{p_t}^{j-1}(v) \big| \lesssim & \|P_{p_t}^1\|_{L^2_\omega(t_0,t_1)} \inf_{q_{p_t-1} \in \mathbb{P}_{p_t-1}(t_0,t_1)} \| v' - q_{p_t-1}\|_{L^2_\omega(t_0,t_1)}
	\\ & + \frac{1}{T} \sum_{j=1}^i \|P_{p_t}^j\|_{L^2_\omega(t_{j-1},t_j)}\| v - \mathcal{P}_{h_t}^{p_t} v \|_{L_\omega^2(t_{j-1},t_j)}
	\\ & + h_t \sum_{j=2}^i \|P_{p_t}^j\|_{L^2_\omega(t_{j-1},t_j)}\Big(  \inf_{q_{p_t-1} \in \mathbb{P}_{p_t-1}(t_{j-2},t_j)} \| v'' - q_{p_t-1} \|_{L^2_\omega(t_{j-2},t_j)} 
	\\ & \hspace{2.5cm} + \frac{1}{T}  \inf_{q_{p_t-1} \in \mathbb{P}_{p_t-1}(t_{j-2},t_{j-1})} \| v' - q_{p_t-1} \|_{L^2_\omega(t_{j-2},t_{j-1})} \Big)
\end{aligned}
\end{equation*}
where the hidden constant is independent of $h_t$, $p_t$, $i$, and $T$.
\end{lemma}
\begin{proof}
Recalling \eqref{eq:44} in Lemma~\ref{lem:6}, we have
\begin{equation*}
    R_{p_t}^j(v) = \frac{\kappa}{T} (v - \mathcal{P}_{h_t}^{p_t} v, P_{p_t}^j)_{L^2_\omega(t_{j-1},t_j)} + (v', P_{p_t}^j)_{L^2_\omega(t_{j-1},t_j)} =: S^j_{p_t}(v) + I_{p_t}^j(v).
\end{equation*}
The triangle inequality yields 
\begin{equation*}
  \sum_{j=1}^i \big| R_{p_t}^j(v) - R_{p_t}^{j-1}(v) \big| 
\lesssim 
|S^1_{p_t}(v)| + |I^1_{p_t}(v)| + 
\sum_{j=2}^i \Big( |I^j_{p_t}(v) - I^{j-1}_{p_t}(v)| + |S_{p_t}^j(v)| + |S^{j-1}_{p_t}(v)| \Big).
\end{equation*}
Applying the Cauchy--Schwarz inequality, for~$j=1,\ldots, N_t$, 
we have
\begin{equation*}
|S^j_{p_t}(v)| \le \frac{1}{T} \| v - \mathcal{P}_{h_t}^{p_t} v \|_{L_\omega^2(t_{j-1},t_j)} \| P_{p_t}^j \|_{L_\omega^2(t_{j-1},t_j)}.
\end{equation*} 
For the single $I_{p_t}^1(v)$, 
using the orthogonality of $P_{p_t}^1$ to subtract any $q_{p_t-1} \in \mathbb{P}_{p_t-1}(t_0,t_1)$ from $v'$, 
the Cauchy--Schwarz inequality yields
\begin{equation*}
|I^1_{p_t}(v)| \le \| v'-q_{p_t-1} \|_{L^2_\omega(t_0,t_1)} \| P_{p_t}^1 \|_{L^2_\omega(t_0,t_1)}.
\end{equation*}
For the difference $I^j_{p_t}(v) - I^{j-1}_{p_t}(v)$, 
we observe that $P_{p_t}^j(s) = P_{p_t}^{j-1}(s-h_t)$ on $(t_{j-1},t_j)$. 
Using \eqref{hp:H4}, we obtain
\begin{equation*}
I^j_{p_t}(v) - I^{j-1}_{p_t}(v) 
= 
\int_{t_{j-1}}^{t_j} \big(v'(s) - \omega(-h_t) v'(s-h_t)\big) P_{p_t}^j(s) \omega(s) \dd s.
\end{equation*}
Adding and subtracting~$\int_{t_{j-1}}^{t_j} v'(s-h_t) P_{p_t}^j(s) \omega(s) \dd s$, we obtain
\begin{equation*}
	I^j_{p_t}(v) - I^{j-1}_{p_t}(v) = \int_{t_{j-1}}^{t_j} \big(v'(s) - v'(s-h_t)\big) P_{p_t}^j(s) \omega(s) \dd s - \big(\omega(-h_t)-1\big)\int_{t_{j-1}}^{t_j} v'(s-h_t) P_{p_t}^j(s) \omega(s) \dd s =: A^j_{p_t}(v) - B^j_{p_t}(v).
\end{equation*}
For $A^j_{p_t}(v)$, we write
\begin{equation*}
	A^j_{p_t}(v)  = h_t \int_{t_{j-1}}^{t_j} \big(\int_0^1 v''(s-\tau h_t) \dd \tau \big) P_{p_t}^j(s) \omega(s) \dd s.	
\end{equation*}
Given $q_{p_t-1} \in \mathbb{P}_{p_t-1}(t_{j-2},t_j)$, 
using orthogonality we subtract the polynomial $h_t \int_0^1 q_{p_t-1}(s-\tau h_t) \dd \tau$  
(note this is a polynomial of degree $p_t-1$ in $s$) and 
applying Cauchy--Schwarz inequality, together with the Minkowski integral inequality, we get
\begin{equation*}
\begin{aligned}
	A^j_{p_t}(v)  = h_t \int_{t_{j-1}}^{t_j} \Big(\int_0^1 \big(v''(s-\tau h_t) -q_{p_t-1}(s-\tau h_t)\big) \dd \tau \Big) P_{p_t}^j(s) \omega(s) \dd s & \lesssim h_t \| v'' - q_{p_t-1} \|_{L^2_\omega(t_{j-2},t_j)} \| P_{p_t}^j \|_{L^2_\omega(t_{j-1},t_j)}.
\end{aligned}
\end{equation*}
For $B^j_{p_t}(v)$, using \eqref{hp:H4} with a Taylor expansion, we have~$(\omega(-h_t)-1\big)\lesssim h_t/T$. Using this and orthogonality, we obtain
\begin{equation*}
\begin{aligned}
	B^j_{p_t}(v) \lesssim \frac{h_t}{T} \int_{t_{j-1}}^{t_j} v'(s-h_t) P_{p_t}^j(s) \omega(s) \dd s & = \frac{h_t}{T} \int_{t_{j-1}}^{t_j} (v'(s-h_t)-q_{p_t-1}(s-h_t)) P_{p_t}^j(s) \omega(s) \dd s
    \\ & \lesssim \frac{h_t}{T} \| v' - q_{p_t-1} \|_{L^2_\omega(t_{j-2},t_{j-1})} \| P_{p_t}^j \|_{L^2_\omega(t_{j-1},t_j)}. 
\end{aligned}
\end{equation*}
Combining all the derived bounds concludes the proof.
\end{proof}
For $\omega$ as in \eqref{hp:H4}, \eqref{eq:expnorm} and~\eqref{eq:expend}, applied on~$(t_{i-1},t_i)$, 
give, for all $p_t\ge1$ and $i= 1,\ldots,N_t$,
\begin{align}
	\frac{h_t}{2p_t+2}\, e^{\kappa t_{i-1}/T} \le \| P_{p_t}^i \|^2_{L^2_\omega(t_{i-1},t_i)} & \le \frac{h_t}{2p_t}\, e^{\kappa t_{i-1}/T},
	\label{eq:42pp}
	\\ \Big| (-1)^{p_t} e^{\kappa h_t/(2T)}\,P_{p_t}^i(t_i) - 1 \Big| & \le \frac{h_t}{2p_tT}.
	\label{eq:42}
\end{align}
We also recall from 
\cite[Lemma A.1.]{FerrariPerugia2026} and \cite[Proposition A.1.]{FerrariPerugia2026} 
that, for fixed~$p_t$,
\begin{align}
	\| P_{p_t}^i \|^2_{L^2_\omega(t_{i-1},t_i)} & = \mathcal{O}_{p_t}(h_t) \hspace{2.47cm} \text{as~} h_t \to 0, \qquad \text{for $i= 1,\ldots,N_t$,} \label{eq:hversion}
	\\ P_{p_t}^i(t_i) & = (-1)^{p_t} + \frac{1}{T}\mathcal{O}_{p_t}(h_t) \qquad \text{as~} h_t \to 0, \qquad \text{for $i= 1,\ldots,N_t$}, \label{eq:hversionpp}
\end{align}
with the implicit constant independent of $i$, $h_t$, and $T$ but depending on $p_t$. 
These estimates motivate the study of the error estimates in the following two regimes:
\begin{align}
	& N_t=\frac{T}{h_t}\le C_up_t 
\text{ with a constant~$C_u>0$ independent of~$h_t$, $p_t$, and~$T$ }, 
\label{eq:reg1}	
	\\ & p_t \ \text{fixed\quad and} \quad h_t \to 0. \label{eq:reg2}
\end{align}
\begin{remark}[$h$-error estimates]
	\label{rem:hversion}
The~$h$-error estimates were derived in~\cite{FerrariPerugia2026}. 
Nevertheless, we also consider here the~$h$-asymptotics~\eqref{eq:hversion} since, 
with the present analysis, we require weaker regularity assumptions 
(namely, $v\in H^{p_t+2}(0,T)$ instead of~$v^{(p_t+2)}\in L^{\infty}(0,T)$). 
This is beneficial, for instance, in the derivation of 
convergence estimates of a space-time sparse-grid version of the 
method~\cite{FerrariMoiolaPerinatiPerugia2026}.
\end{remark}

\begin{lemma}[Auxiliary estimate on the evaluation of $P_{p_t}^\ell(t_\ell)$] \label{lem:new2}
Let~$\omega$ be as in~\eqref{hp:H4}. Let $i,j \in \mathbb{N}$ be such that $1 \le j \le i \le N_t$. 
Then, it holds true
\begin{equation} \label{eq:58bis}
\bigg|  \sum_{k=j}^{i}\Big[\prod_{\ell=k}^{i}P_{p_t}^\ell(t_\ell)\Big]^{-1} \bigg| 
\lesssim 1 + \frac{T}{h_t}\,\mathds{1}_{\{p_t \text{ even}\}},
\end{equation}
where the hidden constant is independent of $h_t$, $p_t$, $i$, and $j$ and $T$. 
\end{lemma}
\begin{proof} 
By \eqref{eq:42}, for all $p_t\ge1$, we have
\begin{equation} \label{eq:60bis}
	\Big| (-1)^{p_t} e^{\kappa h_t/(2T)}\,P_{p_t}^\ell(t_\ell) - 1 \Big| \le \frac{h_t}{2p_tT} \le \frac12,
\end{equation}
since $h_t\le T$. 
In particular, $(-1)^{p_t}P_{p_t}^\ell(t_\ell) > 0$, 
so that the sign of $P_{p_t}^\ell(t_\ell)$ equals $(-1)^{p_t}$ for every $\ell$. 
Consequently, for $j \le k \le i$, we have
\begin{equation} \label{eq:61bis}
	\text{sign} \Big[\prod_{\ell=k}^{i}P_{p_t}^\ell(t_\ell)\Big]^{-1} = (-1)^{p_t(i-k+1)} ,
\end{equation}
and, since $i-k+1 \le N_t$
and $N_t h_t = T$, 
using the inequality in~\eqref{eq:60bis},
\begin{equation} \label{eq:46bb}
\bigg|\Big[\prod_{\ell=k}^{i}P_{p_t}^\ell(t_\ell)\Big]^{-1}\bigg| 
= 
\exp\Big(\frac{\kappa}{2T}(i-k+1) h_t\Big)
\prod_{\ell=k}^{i}\Big|(-1)^{p_t} e^{\kappa h_t/(2T)}\,P_{p_t}^\ell(t_\ell)\Big|^{-1} 
\le 
e^{|\kappa|/2}\,\left(1-\frac{h_t}{2p_tT}\right)^{-N_t} 
\le 
e^{|\kappa|/2}\, e^{1/p_t} \lesssim 1,
\end{equation}
where we have used $(1-x)\ge e^{-2x}$ for all $0\le x\le\frac12$. 
If $p_t$ is even, then, by \eqref{eq:61bis}, 
all terms in the sum in~\eqref{eq:58bis} are positive. 
Thus, the triangle inequality and \eqref{eq:46bb} give
	\begin{equation*}
		\bigg| \sum_{k=j}^{i} \Big[\prod_{\ell=k}^{i}P_{p_t}^\ell(t_\ell)\Big]^{-1} \bigg| \le \sum_{k=j}^{i} \bigg|\Big[\prod_{\ell=k}^{i}P_{p_t}^\ell(t_\ell)\Big]^{-1}\bigg| \lesssim \frac{T}{h_t} .
	\end{equation*}
	If $p_t$ is odd, then \eqref{eq:61bis} shows that the sum is alternating. 
        Then, for $j \le k \le i$,
	\begin{equation}\label{eq:noAbel}
	\Big[\prod_{\ell=k}^{i}P_{p_t}^\ell(t_\ell)\Big]^{-1}
	= 
        (-1)^{i-k+1} \bigg|\Big[\prod_{\ell=k}^{i}P_{p_t}^\ell(t_\ell)\Big]^{-1}\bigg| .
	\end{equation}
	For $j \le k \le i-1$, we have
	\begin{equation} \label{eq:62bis}
		\bigg|\Big[\prod_{\ell=k}^{i}P_{p_t}^\ell(t_\ell)\Big]^{-1}\bigg|
		= q_{k,p_t} \bigg|\Big[\prod_{\ell=k+1}^{i}P_{p_t}^\ell(t_\ell)\Big]^{-1}\bigg| ,
		\qquad
		\text{with~} q_{k,p_t} := |P_{p_t}^k(t_k)|^{-1} .
	\end{equation}
	Hence, by~\eqref{eq:62bis}, 
two consecutive terms as in~\eqref{eq:noAbel} combine, for $j \le k \le i-1$, as
		\begin{equation} \label{eq:noAbel1}
			\begin{aligned}
				\Big[\prod_{\ell=k}^{i}P_{p_t}^\ell(t_\ell)\Big]^{-1}
				+ \Big[\prod_{\ell=k+1}^{i}P_{p_t}^\ell(t_\ell)\Big]^{-1}
				&= (-1)^{i-k+1}\big( q_{k,p_t} - 1 \big)
				\bigg|\Big[\prod_{\ell=k+1}^{i}P_{p_t}^\ell(t_\ell)\Big]^{-1}\bigg| .
			\end{aligned}
		\end{equation}
		We now group the terms of the sum in~\eqref{eq:58bis} into consecutive pairs
		$(k,k+1)$ with $k = j, j+2, j+4, \dots$.
		If $i-j+1$ is odd, the last term $\big[P_{p_t}^i(t_i)\big]^{-1}$ remains unpaired.
		If $i-j+1$ is even, all terms are paired.
		In both cases, the triangle inequality and~\eqref{eq:noAbel1} yield
		\begin{equation}\label{eq:66n}
		\begin{aligned}
			\bigg| \sum_{k=j}^{i} \Big[\prod_{\ell=k}^{i}P_{p_t}^\ell(t_\ell)\Big]^{-1} \bigg|
			&\le \big| P_{p_t}^i(t_i) \big|^{-1}
			+ \sum_{\substack{j \le k \le i-1\\ k-j \text{ even}}} |q_{k,p_t} - 1| \,
			\bigg|\Big[\prod_{\ell=k+1}^{i}P_{p_t}^\ell(t_\ell)\Big]^{-1}\bigg| \\
			&\le \big| P_{p_t}^i(t_i) \big|^{-1}
			+ \sum_{k=j}^{i-1} |q_{k,p_t} - 1| \,
			\bigg|\Big[\prod_{\ell=k+1}^{i}P_{p_t}^\ell(t_\ell)\Big]^{-1}\bigg|.
		\end{aligned}
		\end{equation}
Since 
$q_{k,p_t}\,(-1)^{p_t} e^{\kappa h_t/(2T)}P_{p_t}^k(t_k) = e^{\kappa h_t/(2T)}$, 
we have 
$$
q_{k,p_t} - 1 
= 
\big(e^{\kappa h_t/(2T)} - 1\big) - q_{k,p_t}\Big((-1)^{p_t} e^{\kappa h_t/(2T)}P_{p_t}^k(t_k)-1\Big).
$$
Using the Taylor expansion to estimate~$(e^{\kappa h_t/(2T)} - 1\big)$ 
and the inequality in~\eqref{eq:60bis} and the bound in~\eqref{eq:46bb} for~$i=k$ to estimate~the last term, 
we obtain
\begin{equation} \label{eq:63bis}
	|q_{k,p_t} - 1| \lesssim \frac{h_t}{T}, \qquad j \le k \le i-1 .
\end{equation}
Finally, inserting \eqref{eq:63bis} and \eqref{eq:46bb} into \eqref{eq:66n} gives
\begin{equation*}
\bigg| \sum_{k=j}^{i} \Big[\prod_{\ell=k}^{i}P_{p_t}^\ell(t_\ell)\Big]^{-1} \bigg| 
\lesssim 1 + \sum_{k=j}^{i-1} \frac{h_t}{T} \lesssim 1 + \frac{N_t h_t}{T}
\lesssim 1,
\end{equation*}
where in the last inequality we used $N_t h_t = T$. 
\end{proof}
\begin{theorem}[Estimate of the projection error] \label{th:4}
Let the weight $\omega$ be as in \eqref{hp:H4}. 
Then, for~$\mathcal{P}_{h_t}^{p_t}$ as in Definition~\ref{def:2}, 
we have the following error estimates.

\noindent 
\textbf{(i) $hp$-version.} 
Consider the regime in~\eqref{eq:reg1}. 
Then, for any~$v \in H^2(0,T)$,
\begin{equation*}
\begin{aligned}
	\| v - \mathcal{P}_{h_t}^{p_t} v \|^2_{L^2(0,T)} \lesssim \left(1+\frac{T}{h_t} \mathds{1}_{\{p_t \text{even}\}}\right)^2 \Big[ & \sum_{i=1}^{N_t} \inf_{q_{p_t} \in \mathbb{P}_{p_t}(t_{i-1},t_i)} \| v - q_{p_t} \|^2_{L_\omega^2(t_{i-1},t_i)}
	\\ & \quad + \frac{h_t^2}{p_t^2} \sum_{i=1}^{N_t} \inf_{q_{p_t-1} \in \mathbb{P}_{p_t-1}(t_{i-1},t_i)} \| v' - q_{p_t-1} \|^2_{L_\omega^2(t_{i-1},t_i)}
	\\ & \quad + \frac{h_t^2}{p_t^2} T^2 \sum_{i=2}^{N_t} \inf_{q_{p_t-1} \in \mathbb{P}_{p_t-1}(t_{i-2},t_i)} \| v'' - q_{p_t-1} \|^2_{L^2_\omega(t_{i-2},t_i)} 
		\\ & \quad + \frac{h_t\, T}{p_t^2} \inf_{q_{p_t-1} \in \mathbb{P}_{p_t-1}(t_0,t_1)} \| v' - q_{p_t-1} \|^2_{L_\omega^2(t_0,t_1)} \Big]
\end{aligned}
\end{equation*}
with the hidden constant independent of $h_t$, $p_t$ and $T$.

\noindent 
\textbf{(ii) $h$-version.} Consider the asymptotic regime in~\eqref{eq:reg2} with $p_t$ odd. 
Then, for any~$v \in H^2(0,T)$, 
\begin{equation*}
\begin{aligned}
	\| v - \mathcal{P}_{h_t}^{p_t} v \|^2_{L^2(0,T)} \lesssim & \sum_{i=1}^{N_t} \inf_{q_{p_t} \in \mathbb{P}_{p_t}(t_{i-1},t_i)} \| v - q_{p_t} \|^2_{L_\omega^2(t_{i-1},t_i)}
	\\ & \quad + h_t^2 \sum_{i=1}^{N_t} \inf_{q_{p_t-1} \in \mathbb{P}_{p_t-1}(t_{i-1},t_i)} \| v' - q_{p_t-1} \|^2_{L_\omega^2(t_{i-1},t_i)}
	\\ & \quad + h_t^2 T^2 \sum_{i=2}^{N_t} \inf_{q_{p_t-1} \in \mathbb{P}_{p_t-1}(t_{i-2},t_i)} \| v'' - q_{p_t-1} \|^2_{L^2_\omega(t_{i-2},t_i)} 
		\\ & \quad + h_t\, T \inf_{q_{p_t-1} \in \mathbb{P}_{p_t-1}(t_0,t_1)} \| v' - q_{p_t-1} \|^2_{L_\omega^2(t_0,t_1)}
\end{aligned}
\end{equation*}
with the hidden constant independent of $h_t$ and $T$.
\end{theorem}
\begin{proof}
	We prove \textbf{\emph{(i)}} and \textbf{\emph{(ii)}} separately.
\\ 
\textbf{Proof of~\emph{(i)}.} 
We start from~\eqref{eq:54bis}. 
We estimate first the nodal error term $|E_{p_t}^{i-1}(v)|^2$. 
From Lemma \ref{lem:8}, we get 
\begin{equation*}
	|E_{p_t}^{i-1}(v)| 
	\lesssim  
	|E_{p_t}^{i-1}(v)| \omega(t_{i-1}) = 
	\Big| \sum_{j=1}^{i-1} \big( R_{p_t}^j(v) - R_{p_t}^{j-1}(v) \big) \Big(\sum_{k=j}^{i-1}\Big[\prod_{\ell=k}^{i-1} P_{p_t}^\ell(t_\ell)\Big]^{-1}\Big) \Big|.
\end{equation*}
Then, applying Lemmas~\ref{lem:new2} and~\ref{lem:9}, 
and since~$\|P_{p_t}^j\|_{L^2_\omega(t_{j-1},t_j)} \lesssim (h_t/p_t)^{1/2}$ by~\eqref{eq:42pp}, 
we obtain
\begin{equation} \label{eq:ebound}
\begin{aligned}
    |E_{p_t}^{i-1}(v)| \lesssim\; \Big(1+ \tfrac{T}{h_t} \mathds{1}_{\{p_t \text{ even}\}}\Big) \Bigg[ 
    & \Big(\frac{h_t}{p_t}\Big)^{1/2}\inf_{q_{p_t-1} \in \mathbb{P}_{p_t-1}(t_0,t_1)} \| v' - q_{p_t-1}\|_{L^2_\omega(t_0,t_1)} \\
    &+ \Big(\frac{h_t}{p_t}\Big)^{1/2}\,\frac{1}{T} \sum_{j=1}^{i-1} \| v - \mathcal{P}_{h_t}^{p_t} v \|_{L_\omega^2(t_{j-1},t_j)} \\
    & + \Big(\frac{h_t}{p_t}\Big)^{1/2}h_t \sum_{j=2}^{i-1} \Big( \inf_{q_{p_t-1} \in \mathbb{P}_{p_t-1}(t_{j-2},t_j)} \| v'' - q_{p_t-1} \|_{L^2_\omega(t_{j-2},t_j)} \\
    & \hspace{2.5cm} + \frac{1}{T} \inf_{q_{p_t-1} \in \mathbb{P}_{p_t-1}(t_{j-2},t_{j-1})} \| v' - q_{p_t-1} \|_{L^2_\omega(t_{j-2},t_{j-1})} \Big) \Bigg],
\end{aligned}
\end{equation}
where the hidden constant is independent of~$h_t$, $p_t$, $i$, and~$T$. 
Then, 
for the term~$\big| \big(v-\Pi^{\omega,i}_{p_t} v\big)(t_{i-1}) \big|^2$, 
we apply~\eqref{eq:rem3a} on the interval~$(t_{i-1},t_i)$, 
whose hidden constant is independent of~$h_t$, $p_t$, $i$, and~$T$. 
Using also~\eqref{hp:H2}, 
we obtain
\begin{equation*}
\big| \big(v-\Pi^{\omega,i}_{p_t} v\big)(t_{i-1}) \big|^2
\lesssim 
\frac{h_t}{p_t} 
\inf_{q_{p_t-1} \in \mathbb{P}_{p_t-1}(t_{i-1},t_i)} \| v' - q_{p_t-1} \|^2_{L^2_\omega(t_{i-1},t_i)}.
\end{equation*}
Substituting the above bounds into the local estimate~\eqref{eq:54bis}, 
squaring~\eqref{eq:ebound}, applying the discrete Cauchy--Schwarz inequality, 
and collecting the best-approximation terms separately from the 
terms involving previous projection errors, we obtain the recurrence
\begin{equation} \label{eq:50new}
		\begin{aligned}
			\|v-\mathcal{P}_{h_t}^{p_t}v\|^2_{L_\omega^2(t_{i-1},t_i)}
			\le\;&
			C_0 \Big(1+\frac{T}{h_t}\mathds{1}_{\{p_t\text{ even}\}}\Big)^2\,\Big(\inf_{q_{p_t} \in \mathbb{P}_{p_t}(t_{i-1},t_i)} \| v - q_{p_t} \|^2_{L_\omega^2(t_{i-1},t_i)} 
			+ \mathcal{E}_{p_t}^i(v)\Big)
			\\
			&
			+
			C_1
			\Big(1+\frac{T}{h_t}\mathds{1}_{\{p_t\text{ even}\}}\Big)^2
			\frac{h_t}{p_t^2T}
			\sum_{j=1}^{i-1}
			\|v-\mathcal{P}_{h_t}^{p_t}v\|^2_{L_\omega^2(t_{j-1},t_j)},
		\end{aligned}
\end{equation}
where the constants~$C_0, C_1>0$ are independent of $h_t$, $p_t$, $i$, and $T$, 
and $\mathcal{E}_{p_t}^i(v)$ is defined by
\begin{equation*}
		\begin{aligned}
			\mathcal{E}_{p_t}^i(v) :=\;&
			\frac{h_t^2}{p_t^2}
			\inf_{q_{p_t-1}\in\mathbb{P}_{p_t-1}(t_{i-1},t_i)}
			\|v'-q_{p_t-1}\|^2_{L_\omega^2(t_{i-1},t_i)}
			+ \frac{h_t^2}{p_t^2}
			\inf_{q_{p_t-1}\in\mathbb{P}_{p_t-1}(t_0,t_1)}
			\|v'-q_{p_t-1}\|^2_{L_\omega^2(t_0,t_1)}
			\\
			&+\frac{h_t^3}{p_t^2} T
			\sum_{j=2}^{i-1}
			\Big(
			\inf_{q_{p_t-1}\in\mathbb{P}_{p_t-1}(t_{j-2},t_j)}
			\|v''-q_{p_t-1}\|^2_{L_\omega^2(t_{j-2},t_j)}
			+\frac{1}{T^2}
			\inf_{q_{p_t-1}\in\mathbb{P}_{p_t-1}(t_{j-2},t_{j-1})}
			\|v'-q_{p_t-1}\|^2_{L_\omega^2(t_{j-2},t_{j-1})}
			\Big).
		\end{aligned}
\end{equation*}
We now apply the discrete Gr\"onwall inequality\footnote{Let $\{a_i\}_{i\ge1}$ and $\{b_i\}_{i\ge1}$ be sequences of nonnegative real numbers, and let $\Lambda \ge 0$. Assume that $a_i \le b_i + \Lambda \sum_{j=1}^{i-1} a_j$, for $i=1,\ldots,N_t$.
Then, the discrete Gr\"onwall inequality gives
\begin{equation*}
	\sum_{i=1}^{N_t} a_i \le  e^{\Lambda N_t} \sum_{i=1}^{N_t} b_i.
\end{equation*}
} to~\eqref{eq:50new} with index~$i$ up to $N_t$. Since $N_t=\frac{T}{h_t}$, the Gr\"onwall exponent $\Lambda N_t$ satisfies
\begin{equation*}
	\Lambda N_t=C_1\Big( 1+\frac{T}{h_t} \mathds{1}_{\{p_t \text{ even}\}}\Big)^2\frac{h_t}{p_t^2 T}N_t = C_1\Big( 1+\frac{T}{h_t} \mathds{1}_{\{p_t \text{ even}\}}\Big)^2\frac{1}{p_t^2}\lesssim 1,
\end{equation*}
where, in the last step,  we used $T/h_t \le C_up_t$, see~\eqref{eq:reg1}, 
in the even case. Consequently, we deduce
\begin{equation*}
	\sum_{i=1}^{N_t} \| v - \mathcal{P}_{h_t}^{p_t} v \|^2_{L_\omega^2(t_{i-1},t_i)}  \lesssim \Big( 1+\frac{T}{h_t} \mathds{1}_{\{p_t \text{ even}\}}\Big)^2 \Big(\sum_{i=1}^{N_t} \inf_{q_{p_t} \in \mathbb{P}_{p_t}(t_{i-1},t_i)} \| v - q_{p_t} \|^2_{L_\omega^2(t_{i-1},t_i)} + \sum_{i=1}^{N_t} \mathcal{E}_{p_t}^i(v)\Big)
\end{equation*}
Then, the estimate in \textbf{\emph{(i)}} is obtained by expanding the definition of~$\mathcal{E}_{p_t}^i$, interchanging the order of summation, using~$N_t=T/h_t$, and combining the two contributions containing~$v'$.\\
\textbf{Proof of~\emph{(ii)}.} Let $p_t \ge 1$ be odd and fixed. 
The proof is analogous to that of \textbf{\emph{(i)}}, using~\eqref{eq:hversion} in place of~\eqref{eq:42pp}, and~\eqref{eq:fixedp} in place of~\eqref{eq:rem3a}.
\end{proof}
\begin{remark}[Necessity of $p_t$ odd for the $h$-version]
In the $h$-version~\eqref{eq:reg2}, we restrict to odd~$p_t$. Indeed, for even~$p_t$, Lemma~\ref{lem:new2} introduces the factor~$1+\frac{T}{h_t}$ in~\eqref{eq:ebound}. In the $hp$-version, this term is controlled by the assumption $N_t=T/h_t \le C_u p_t$ in~\eqref{eq:reg1}. However, under~\eqref{eq:reg2}, $p_t$ is fixed and $N_t = T/h_t \to \infty$ as $h_t \to 0$. Hence, the exponent in the discrete Gr\"onwall inequality is no longer uniformly bounded. Consequently, the present argument does not yield the desired estimate for even $p_t$.
\end{remark}
The following corollary is an immediate consequence of Theorem~\ref{th:4}.
\begin{cor}[Estimate of the projection error for higher regularity] \label{cor:2} 
Let the weight $\omega$ be as in \eqref{hp:H4}. 
Then, for~$\mathcal{P}_{h_t}^{p_t}$ as in Definition~\ref{def:2}, 
we have the following error estimates.

\noindent 
\textbf{(i) $hp$-version.} 
Consider the regime in \eqref{eq:reg1}. 
Then, for any~$v \in H^{s+2}(0,T)$ for some integer $1 \le s \le p_t$,
\begin{equation*}
    \| v - \mathcal{P}_{h_t}^{p_t} v \|^2_{L^2(0,T)} \lesssim \left(1+\frac{T}{h_t} \mathds{1}_{\{p_t \text{even}\}} \right)^2 h_t^{2(s+1)}\frac{1}{p_t^2} \frac{(p_t-s)!}{(p_t+s)!} \Big( | v |^2_{H^{s+1}(0,T)} + T^2 | v |^2_{H^{s+2}(0,T)} \Big),
\end{equation*}
with the hidden constant independent of $s, h_t$, $p_t$, and $T$.

\noindent 
\textbf{(ii) $h$-version.} 
Consider the asymptotic regime in~\eqref{eq:reg2} with $p_t$ odd. 
Then, for any~$v \in H^{s+2}(0,T)$ for some integer $1 \le s \le p_t$,
\begin{equation*}
    \| v - \mathcal{P}_{h_t}^{p_t} v \|^2_{L^2(0,T)} \lesssim h_t^{2(s+1)} \Big( | v |^2_{H^{s+1}(0,T)} + T^2 | v |^2_{H^{s+2}(0,T)} \Big),
\end{equation*}
with the hidden constant independent of $h_t$ and $T$.
\end{cor}

\subsection{\texorpdfstring{Error Estimates for the Operator~$\tildePpt_{h_t,p_t}$}{}}\label{sec:Pideltat}

In~\eqref{eq:13}, 
the space--time projection operator 
$\tildePpt_{h_t,p_t}: H_{0,\bullet}^2(0,T;L^2(\Omega)) \to L^2(\Omega)\otimes\Vt$ is defined. 
We highlight that the definition involves the temporal weight~$e^{-t/T}$, 
and that the corresponding weighted space is denoted by~$L^2_e(0,T)$.
We now define its temporal counterpart.
\begin{definition}\label{def:3}
For $p_t \ge 2$, we denote by~$\Ppt_{h_t,p_t}: H^2_{0,\bullet}(0,T) \to S_{h_t}^{p_t,1}(0,T) \cap H^2_{0,\bullet}(0,T)$ 
the projection operator defined by 
\begin{equation*}
	\big( (\Ppt_{h_t,p_t} v)'', v_{h_t}'\big)_{L_e^2(0,T)} + (\Ppt_{h_t,p_t}  v)'(0)v_{h_t}'(0) = ( v'', v_{h_t}')_{L_e^2(0,T)} +  v'(0)v_{h_t}'(0) \quad \text{for all~} v_{h_t} \in  S_{h_t}^{p_t,1}(0,T) \cap H^2_{0,\bullet}(0,T). 
\end{equation*} 
\end{definition}
In this section, we apply the results obtained in Section~\ref{sec:hp} for the operator~$\mathcal{P}_{h_t}^{p_t}$ in Definition~\ref{def:2} to establish approximation estimates for this temporal projection. 
The corresponding estimates for the space--time projection~$\tildePpt_{h_t,p_t}$ follow directly.

The following result is a consequence of Corollary \ref{cor:2}. 
\begin{cor}[$hp$-error estimates for $\Ppt_{h_t,p_t}$ in the $H^1$-seminorm] \label{cor:3}
For~$\Ppt_{h_t,p_t}$ as in Definition~\ref{def:3}, 
we have the following error estimates.
\\
\textbf{(i) $hp$-version.} 
Consider the regime in~\eqref{eq:reg1}. 
Then, for any~$v \in H^{s+3}(0,T) \cap H^2_{0,\bullet}(0,T)$ for some integer $1 \le s \le p_t-1$,
\begin{equation} \label{eq:H1}
    \| v' - (\Ppt_{h_t,p_t} v)' \|^2_{L^2(0,T)} 
\lesssim 
\left(1+\frac{T}{h_t} \mathds{1}_{\{p_t \text{ odd}\}} \right)^2
\frac{h_t^{2(s+1)}}{p_t^2} 
\frac{(p_t-1-s)!}{(p_t-1+s)!} 
\Big( | v |^2_{H^{s+2}(0,T)} + T^2 | v |^2_{H^{s+3}(0,T)} \Big),
\end{equation}
with the hidden constant independent of $s$, $h_t$, $p_t$, and $T$.

\noindent  
\textbf{(ii) $h$-version.} Consider the asymptotic regime in~\eqref{eq:reg2} with $p_t$ even. 
Then, for any~$v \in H^{s+3}(0,T) \cap H^2_{0,\bullet}(0,T)$ for some integer $1 \le s \le p_t-1$,
\begin{equation*}
    \| v' - (\Ppt_{h_t,p_t} v)' \|^2_{L^2(0,T)} \lesssim h_t^{2(s+1)} \Big( | v |^2_{H^{s+2}(0,T)} + T^2 | v |^2_{H^{s+3}(0,T)} \Big),
\end{equation*}
with the hidden constant independent of $h_t$ and $T$.
\end{cor}
\begin{proof}
Set~$\omega(t):=e^{{-}t/T}$. 
We define the auxiliary projection operator 
$Q_{h_t}^{p_t} : H^2(0,T) \to S^{p_t,1}_{h_t}(0,T) \cap H^2_{0,\bullet}(0,T)$ 
by
\begin{equation*}
\begin{cases}
    (Q_{h_t}^{p_t} v)'(T) = v'(T), & \vspace{0.1cm}
    \\ \big((Q_{h_t}^{p_t} v)',  w_{h_t}''\big)_{L_\omega^2(0,T)} = (v',  w_{h_t}'')_{L_\omega^2(0,T)} & \quad \text{for all~} w_{h_t} \in S^{p_t,1}_{h_t}(0,T) \cap H^2_{0,\bullet}(0,T).
\end{cases}
\end{equation*}
We note that, upon the change of variables~$s=T-t$, 
the weight transforms into~$\omega(s)=e^{{-1}}\,e^{s/T}$  
Since multiplication of the weight by a positive constant does not change the weighted~$L^2$-projection, 
the operator $\mathcal{P}_{h_t}^{p_t-1}$ from Definition~\ref{def:2} associated with the weight~$e^{t/T}$ 
(i.e.~\ref{hp:H4} with~$\kappa=1$)
satisfies
\begin{equation*}
    Q_{h_t}^{p_t} v(t) = 
    \int_{T-t}^T \mathcal{P}_{h_t}^{p_t-1} \hat v(s) \dd s, \qquad \hat v(s) := v'(T-s).
\end{equation*}
Thus, we have
\begin{equation}\label{eq:QP}
  \| v' - (Q_{h_t}^{p_t} v)' \|_{L^2(0,T)} = \| \hat v - \mathcal{P}_{h_t}^{p_t-1} \hat v \|_{L^2(0,T)}, \qquad \hat v(s) := v'(T-s).
\end{equation}
By~\cite[{Prop. 4.3}]{FerrariPerugia2026}, we have
\begin{equation*}
\begin{aligned}
    \| v' - (\Ppt_{h_t,p_t} v)' \|_{L^2(0,T)} &
    \le (1+2e) \| v' - (Q_{h_t}^{p_t}v)'\|_{L^2(0,T)}.
\end{aligned}
\end{equation*}
This, together with~\eqref{eq:QP}, gives
\[
\| v' - (\Ppt_{h_t,p_t} v)' \|_{L^2(0,T)}\le (1+2e)  \| \hat v - \mathcal{P}_{h_t}^{p_t-1} \hat v \|_{L^2(0,T)}, \qquad \hat v(s) := v'(T-s),
\]
and we conclude by applying Corollary~\ref{cor:2}.
\end{proof}
We recall the following result from \cite{FerrariPerugia2026}
\begin{lemma}[{\cite[Lemma 4.2]{FerrariPerugia2026}}] \label{lem:fp}
Given~$f \in H^1(0,T)$ with~$f(T)=0$, consider the problem: find $\phi \in H^2_{0,\bullet}(0,T)$ such that
\begin{equation} \label{eq:76bis}
	(w'',\phi')_{L_{e}^2(0,T)} + w'(0)\phi'(0) = (f, w')_{L_{e}^2(0,T)} \quad \text{for all}~w \in H_{0,\bullet}^2(0,T). 
\end{equation}
Then, there exists a unique solution~$\phi \in H^3(0,T) \cap H^2_{0,\bullet}(0,T)$, and it satisfies
\begin{align} \label{phi_stab}
	\| \phi''' \|_{L^2(0,T)} & \lesssim \| f'\|_{L^2(0,T)}.
\end{align}
where the hidden constant is independent of $T$. 
\end{lemma}
\begin{proposition}[Abstract error estimates for $\Ppt_{h_t,p_t}$ in the $H^2$-seminorm and $L^2$-norm] \label{prop:prop7}
	For any~$v \in H_{0,\bullet}^2(0,T)$ and $p_t \ge 3$, we have
\begin{equation*}
\begin{aligned}
	\| v'' - (\Ppt_{h_t,p_t} v)'' \|_{L^2(0,T)} &  \lesssim \inf_{w_{h_t} \in S_{h_t}^{p_t,1}(0,T)} \Big( \|v'' - w_{h_t}'' \|_{L^2(0,T)} +  \frac{p_t^2}{h_t} \| v' - w_{h_t}' \|_{L^2(0,T)} \Big),
	\\ & \hspace{6.5cm} + \frac{p_t^2}{h_t} \| v' - (\Ppt_{h_t,p_t} v)' \|_{L^2(0,T)},
	\\ \| v - \Ppt_{h_t,p_t} v \|_{L^2(0,T)} & \lesssim \frac{h_t^2}{p_t^2} \Big(\| v'' - (\Ppt_{h_t,p_t} v)'' \|_{L^2(0,T)} +|v'(0)-(\Ppt_{h_t,p_t} v)'(0)|\Big),
\end{aligned}
\end{equation*}
with hidden constants independent of $h_t$, $p_t$, and $T$. 
The $h$-version of these estimates is valid for any~$p_t\ge 2$, see~\cite[Prop.~4.4]{FerrariPerugia2026}.
\end{proposition}
\begin{proof} 
The triangle inequality and the Markov-inverse inequality in~\cite[Corollary~3.94]{Schwab1998} give for any~$ w_{h_t}\in S_{h_t}^{p_t,1}(0,T)$,
\begin{equation*}
\begin{aligned}
	\| v'' - (\Ppt_{h_t,p_t} v)'' \|_{L^2(0,T)} & \le \| v'' - w_{h_t}'' \|_{L^2(0,T)} + \|  (\Ppt_{h_t,p_t} v)'' - w_{h_t}'' \|_{L^2(0,T)}
	\\ & \lesssim \| v'' - w_{h_t}'' \|_{L^2(0,T)} + \frac{p_t^2}{h_t}  \| (\Ppt_{h_t,p_t} v)' - w_{h_t}' \|_{L^2(0,T)} 
	\\ & \lesssim \|v'' - w_{h_t}'' \|_{L^2(0,T)} + \frac{p_t^2}{h_t} \Big( \| v' - (\Ppt_{h_t,p_t} v)' \|_{L^2(0,T)} + \| v' - w_{h_t}' \|_{L^2(0,T)} \Big),
\end{aligned}
\end{equation*}
where the hidden constant is independent of $h_t$, $p_t$, and $T$. 
This proves the first estimate.
To prove the second estimate, 
we apply a duality argument using Lemma~\ref{lem:fp}. 
Consider problem~\eqref{eq:76bis} with right-hand side
\begin{equation*}
    f(t) := e^{t/T} \int_t^T (v-\Ppt_{h_t,p_t} v)(s) \, \dd s.
\end{equation*}
Since~$f \in H^1(0,T)$ and~$f(T)=0$, by Lemma~\ref{lem:fp}, the problem is well posed and its unique solution~$\phi \in H^3(0,T) \cap H_{0,\bullet}^2(0,T)$ satisfies the stability estimate in~\eqref{phi_stab}. From~$f'(t) = T^{-1} f(t) - e^{t/T} (v- \Ppt_{h_t,p_t} v)(t)$, this estimate becomes
\begin{equation} \label{eq:37new}
\begin{aligned}
     \| \phi''' \|_{L^2(0,T)} & \lesssim \| v- \Ppt_{h_t,p_t} v \|_{L^2(0,T)},
\end{aligned}
\end{equation}
where the hiddden constant is independent of~$T$. 
From the definition of~$f$, 
using integration by parts together with~$f(T)=0$ and~$(v -  \Ppt_{h_t,p_t} v)(0)=0$, 
the formulation of problem~\eqref{eq:76bis},  
Definition~\ref{def:3} of~$\Ppt_{h_t,p_t}$, 
and the Cauchy--Schwarz inequality, 
we obtain, with hidden constant independent of~$T$,
\begin{align*}
    \| v - \Ppt_{h_t,p_t} v \|_{L^2(0,T)}^2 & = (f, (v -   \Ppt_{h_t,p_t} v)')_{L_e^2(0,T)} 
    \\ & = ((v - \Ppt_{h_t,p_t} v)'', \phi')_{L_e^2(0,T)} + (v -  \Ppt_{h_t,p_t} v)'(0) \phi'(0)
    \\ & \lesssim \Big(\| v'' - (\Ppt_{h_t,p_t} v)'' \|_{L^2(0,T)} +|(v -  \Ppt_{h_t,p_t} v)'(0)| \Big) 
    \inf_{w_{h_t} \in S_{h_t}^{p_t,1}(0,T)} \big( \| \phi' - w_{h_t}' \|_{L^2(0,T)} 
    \\ & \hspace{10.5cm} + | \phi'(0) - w_{h_t}'(0)|\big)
\end{align*}
where, in the last step, we have also used the equivalence between the weighted and the standard $L^2(0,T)$ norm.
Then, we use the approximation property in $S_{h_t}^{p_t,1}(0,T)$ of~\cite[Corollary~2]{BeiraoBuffaRivasSangalli2011} (here we use~$p_t\ge 3$), together with the stability estimates \eqref{eq:37new}, to conclude
\begin{align*}
	\| v - \Ppt_{h_t,p_t} v \|_{L^2(0,T)}^2 & \lesssim \frac{h_t^2}{p_t^2} \Big(\| v'' - (\Ppt_{h_t,p_t} v)'' \|_{L^2(0,T)} +|(v -  \Ppt_{h_t,p_t} v)'(0)|\Big)\| \phi''' \|_{L^2(0,T)} 
	\\ & \lesssim \frac{h_t^2}{p_t^2} \Big(\| v'' - (\Ppt_{h_t,p_t} v)'' \|_{L^2(0,T)}+|(v -  \Ppt_{h_t,p_t} v)'(0)| \Big)\| v - \Ppt_{h_t,p_t} v \|_{L^2(0,T)},
\end{align*}
which completes the proof.
\end{proof}
The following result can be deduced 
from Proposition~\ref{prop:prop7} and Corollary~\ref{cor:3} 
along the lines of~\cite[proof of Prop.~4.4]{FerrariPerugia2026}.
%%%%%%%%%%%%%%%%%%%%%%%%%%%%%%%%%%%%%%%%
\begin{cor}[$hp$-error estimates for $\Ppt_{h_t,p_t}$ in the $H^2$-seminorm and $L^2$-norm] \label{cor:4}
For~$\Ppt_{h_t,p_t}$ as in Definition~\ref{def:3}, we have the following error estimates.\\
\textbf{(i) $hp$-version.} 
Assume~$p_t\ge 3$. 
Consider the  regime in~\eqref{eq:reg1} and 
let $v \in H^{s+3}(0,T) \cap H_{0,\bullet}^2(0,T)$ for some integer $1 \le s \le p_t-1$. 
Then, it holds true
\begin{align} \label{eq:H2}
	\| v'' - (\Ppt_{h_t} v)'' \|^2_{L^2(0,T)} & \lesssim \left(1+\frac{T}{h_t} \mathds{1}_{\{p_t \text{ odd}\}} \right)^2 
	h_t^{2s} p_t^2 \frac{(p_t-1-s)!}{(p_t-1+s)!} \Big( | v |^2_{H^{s+2}(0,T)} + T^2 | v |^2_{H^{s+3}(0,T)} \Big),
	\\ \| v - \Ppt_{h_t} v \|^2_{L^2(0,T)} & \lesssim \left(1+\frac{T}{h_t} \mathds{1}_{\{p_t \text{ odd}\}} \right)^2 
	h_t^{2(s+2)} \frac{(p_t-1-s)!}{(p_t-1+s)!} \Big( | v |^2_{H^{s+2}(0,T)} + T^2 | v |^2_{H^{s+3}(0,T)} \Big) \label{eq:L2}
\end{align}
with the hidden constant independent of $s$, $h_t$, $p_t$ and $T$.

\noindent 
\textbf{(ii) $h$-version.} 
{Assume~$p_t\ge 2$.} 
Consider the asymptotic regime in~\eqref{eq:reg2} with $p_t$ even 
and let $v \in H^{s+3}(0,T)\cap H_{0,\bullet}^2(0,T)$ for some integer $1 \le s \le p_t-1$. 
Then, it holds true
\begin{equation*}
\begin{aligned}
    \| v'' - (\Ppt_{h_t} v)'' \|^2_{L^2(0,T)} & \lesssim h_t^{2s} \Big( | v |^2_{H^{s+2}(0,T)} + T^2 | v |^2_{H^{s+3}(0,T)} \Big),
    \\ \| v - (\Ppt_{h_t} v) \|^2_{L^2(0,T)} & \lesssim h_t^{2(s+2)} \Big( | v |^2_{H^{s+2}(0,T)} + T^2 | v |^2_{H^{s+3}(0,T)} \Big),
\end{aligned}
\end{equation*}
with the hidden constant independent of $h_t$ and $T$.
\end{cor}
\begin{remark}[Root-exponential $p$~convergence of $\Ppt_{h_t,p_t}$ under Gevrey regularity] 
Consider the one-element case with~$h_t =~T$ of~\eqref{eq:reg1}, 
and suppose that $v \in H^2_{0,\bullet}(0,T)$ is Gevrey-$\delta$ regular in time for some $\delta>1$, i.e.\ 
there exist $d, C>0$ and $s_0 \in \N$ such that $|v|_{H^{s}(0,T)} \le C d^s (s!)^{\delta}$ for all $s \ge s_0$. 
Then, the bounds in the three estimates~\eqref{eq:H2}, \eqref{eq:H1}, and~\eqref{eq:L2} 
share the same factorial structure. 
Applying the Gevrey bound to 
$|v|^2_{H^{s+2}(0,T)} + T^2|v|^2_{H^{s+3}(0,T)} \lesssim (2d)^{2s}(s!)^{2\delta}$ 
gives, 
for every integer $1 \le s \le p_t-1$ with $s \ge s_0$,
\begin{align*}
	\| v'' - (\Ppt_{h_t} v)'' \|^2_{L^2(0,T)} & \lesssim p_t^{2}\, \frac{(p_t-1-s)!}{(p_t-1+s)!}\, \widetilde d^{\,2s}(s!)^{2\delta},
	\\ \| v' - (\Ppt_{h_t} v)' \|^2_{L^2(0,T)}  & \lesssim  \frac{1}{p_t^{2}}\, \frac{(p_t-1-s)!}{(p_t-1+s)!}\, \widetilde d^{\,2s} (s!)^{2\delta},
	\\ \| v - (\Ppt_{h_t} v) \|^2_{L^2(0,T)} & \lesssim \frac{(p_t-1-s)!}{(p_t-1+s)!}\, \widetilde d^{\,2s} (s!)^{2\delta},
\end{align*}
with $\widetilde d := 2d\,T$, 
where the constant implicit in $\lesssim$ does not depend on $s$ and $p_t$. 
Each right-hand side is of the form in Proposition~\ref{prop:a1} with $\alpha = \delta$. 
Choosing $s = \big\lceil ((p_t-1)/\widetilde d)^{1/\delta} \big\rceil$, 
we conclude that there exists $\beta>0$, independent of~$p_t$, such that
\begin{align*}
	\| v'' - (\Ppt_{h_t} v)'' \|^2_{L^2(0,T)} & \lesssim \exp\big(-\beta\, p_t^{1/\delta}\big),
	\\ \| v' - (\Ppt_{h_t} v)' \|^2_{L^2(0,T)}  & \lesssim \exp\big(-\beta\, p_t^{1/\delta}\big),
	\\ \| v - (\Ppt_{h_t} v) \|^2_{L^2(0,T)} & \lesssim \exp\big(-\beta\, p_t^{1/\delta}\big),
\end{align*}
as $p_t \to \infty$. 
The temporal projection error thus converges root-exponentially in the polynomial degree~$p_t$ 
in all three norms simultaneously, hence faster than any algebraic rate in~$p_t$.
\end{remark}

\section{Fully Discrete Space--Time Galerkin Discretization} \label{sec:xtErrBd}
In this section, we present the fully discrete method and its error analysis. 
In Section~\ref{sec:1.2end}, we introduce conforming discretization spaces for the spatial variable 
and prove an abstract space--time estimate in terms of space--time projector operators. 
Then, in Section~\ref{sec:rates}, we derive error estimates for the fully discrete solution.
\subsection{Space--Time Galerkin Discretization}
\label{sec:1.2end}
For the time discretization, 
we consider the spline space~$S_{h_t}^{p_t,1}(0,T)$ on a mesh defined as in Section~\ref{sec:hp}. 
For the space discretization, we consider a finite dimensional space
\begin{equation*}
    \Vx\subset H_0^m(\Omega)
\end{equation*}
depending on a mesh parameter~$h_{\bx}>0$ and an approximation degree~$p_{\bx} \in \N$ sufficiently large; 
see Remark~\ref{rem:px} below. 
The space--time Galerkin approximation of~\eqref{eq:9} reads as follows: 
find~$U_{\bh} \in \Vx \otimes \Vt$ such that
\begin{equation} \label{eq:11end}
\mathcal{A}(U_{\bh}, W_{\bh}) 
=  
(F,\partial_t W_{\bh})_{L^2_e(Q_T)} 
+ 
(v_0, \partial_t W_{\bh}(\cdot,0))_{L^2(\Omega)} - \int_0^T \a\big(u_0, \partial_t W_{\bh}(\cdot,t)\big) e^{-t/T} \dd t
\end{equation}
for all~$W_{\bh} \in \Vx \otimes \Vt$. 
From the coercivity in \eqref{eq:10}, the problem is well-posed for any choice of discrete spaces $\Vx$ and $\Vt$. 

\begin{remark}\label{rem:px}
	For~$m=1$, it is sufficient to assume $p_{\bx}\ge 1$ in any spatial dimension. For~$m=2$, the lowest-order $C^1$-conforming single-triangle finite element space on unstructured triangular meshes in two dimensions is the quintic Argyris element. On tensor-product meshes in any dimension, tensor-product spline spaces provide~$C^{m-1}$-continuity whenever~$p_{\bx}\ge m$.
\end{remark}
 
For the analysis of the fully discrete space--time Galerkin discretization~\eqref{eq:11end},  in addition to the operator~$\tildePpt_{h_t,p_t}$ defined in \eqref{eq:13}, we introduce the projection operator 
$\tildePg_{h_{\bx},{p_{\bx}}} :     L^2(0,T; H^m_0(\Omega))
\to \Vx \otimes L^2(0,T)$, 
defined by
\begin{equation} \label{eq:12end}
\int_0^T \a\big((\tildePg_{h_{\bx},p_{\bx}} - \Id) W(\cdot,t), W_{h_{\bx}}(\cdot,t)\big) e^{-t/T} \dd t 
= 0 
\qquad \text{for all~} W_{h_{\bx}} \in \Vx \otimes L^2(0,T).
\end{equation}
Assumptions~\eqref{eq:1} and~\eqref{eq:cont} 
imply the following stability estimate: for all~$W\in L^2(0,T; H^m_0(\Omega))$,
\begin{equation}\label{eq:stabPispace}
|\tildePg_{h_{\bx},p_{\bx}}W(\cdot,t)|_{_{H^m(\Omega)}}
\lesssim 
|W(\cdot,t)|_{H^m(\Omega)} \qquad \text{for a.e.~$t\in (0,T)$},
\end{equation}
where the constant implicit in $\lesssim$ 
only depends on~$C_{\text{ell}}$, $C_{\text{cont}}$, 
and on the Poincar\'e inequality constant.

In the next proposition, 
we derive an abstract error estimate in terms of the projection errors.
\begin{proposition}[Abstract estimate for the space--time discretization]\label{prop:abstractxt}
Assume that the solution~$U$ of~\eqref{eq:9} satisfies $\L U \in H^2_{0,\bullet}(0,T;L^2(\Omega))$ and $v_0 \in H^m_0(\Omega)$. Then the discrete solution~$U_{\bh}$ of~\eqref{eq:11end} satisfies the following estimate:
\begin{equation} \label{eq:14end}
\begin{aligned}
	& \| U_{\bh} - \tildePg_{h_{\bx},p_{\bx}} \tildePpt_{h_t,p_t} U \|_{\mathcal{V}^m(Q_T)}
	\\ & \quad 
	\le
	\frac{2e}{\min\{1,C_{\elll}\}} \left({\sqrt{T}}\,\|(\Id - \tildePg_{h_{\bx},p_{\bx}})\partial_t^2 U \|_{L^2(Q_T)}  +  \|(\Id^{\bx} - \tildePg_{h_{\bx},p_{\bx}}) v_0 \|_{L^2(\Omega)}
  + \sqrt{T} \,\|(\Id - \tildePpt_{h_t,p_t}) \L U \|_{L^2(Q_T)}\right).
\end{aligned}
\end{equation}
\end{proposition}
\begin{proof} 
The proof extends that of Proposition~\ref{prop:semidiscr}, 
using the commutativity of~$\tildePg_{h_{\bx},{p_{\bx}}}$ with $\partial_t^2$ and $\partial_t$, 
and of~$\tildePpt_{h_t,p_t}$ with~$\L$; see \cite[Lemma 4.1]{FerrariPerugia2026} for details. 
We report it here for completeness. 
The coercivity property~\eqref{eq:10}, 
together with the consistency of problem~\eqref{eq:11end} with \eqref{eq:9}, 
gives
\begin{equation} \label{eq:17end}
\begin{aligned}
	\frac{\min\{1,C_{\elll}\}}{2e} \| U_{\bh} - \tildePg_{h_{\bx},{p_{\bx}}} \tildePpt_{h_t,{p_t}} U \|^2_{\V^m(Q_T)} & \le \A(U_{\bh} - \tildePg_{h_{\bx},{p_{\bx}}} \tildePpt_{h_t,{p_t}} U, U_{\bh} - \tildePg_{h_{\bx},{p_{\bx}}} \tildePpt_{h_t,{p_t}} U)
	\\ & = \A(U - \tildePg_{h_{\bx},{p_{\bx}}} \tildePpt_{h_t,p_t} U, U_{\bh} - \tildePg_{h_{\bx},p_{\bx}} \tildePpt_{h_t,p_t} U).
\end{aligned}
\end{equation}
Setting for convenience~$W_{\bh} := U_{\bh} - \tildePg_{h_{\bx},p_{\bx}} \tildePpt_{h_t,p_t} U$, 
we write 
\begin{equation}\label{eq:17bisend}
\begin{aligned}
\A(U - \tildePg_{h_{\bx},{p_{\bx}}} \tildePpt_{h_t,{p_t}} U, W_{\bh})&=\left[\left(\partial_t^2 (\Id - \tildePg_{h_{\bx},{p_{\bx}}}\tildePpt_{h_t,{p_t}}) U, \partial_t W_{\bh}\right)_{L^2_e(Q_T)} + \left(\partial_t (\Id - \tildePg_{h_{\bx},{p_{\bx}}}\tildePpt_{h_t,p_t}) U(\cdot,0), \partial_t W_{\bh}(\cdot,0)\right)_{L^2(\Omega)}\right]\\
&\quad+\int_0^T \a\big((\Id - \tildePg_{h_{\bx},p_{\bx}}\tildePpt_{h_t,p_t}) U(\cdot,t), \partial_t W_{\bh}(\cdot,t)\big)\, e^{-t/T}\, \dd t\\
&=:(I)+(II).
\end{aligned}
\end{equation}
We first estimate~$(I)$. From the definition of $\tildePpt_{h_t,p_t}$ 
in~\eqref{eq:13} and the commutativity of~$\tildePg_{h_{\bx},{p_{\bx}}}$ 
with $\partial_t^2$ and $\partial_t$, 
we have 
\begin{equation*}
\begin{aligned}
	(I)= \left((\Id - \tildePg_{h_{\bx},{p_{\bx}}}) \partial_t^2 U, \partial_t W_{\bh}\right)_{L^2_e(Q_T)} + \left((\Id^{\bx} - \tildePg_{h_{\bx},{p_{\bx}}}) \partial_t  U(\cdot,0), \partial_t W_{\bh}(\cdot,0)\right)_{L^2(\Omega)}.
\end{aligned}
\end{equation*}
Then, by using the Cauchy--Schwarz inequality,~\eqref{eq:7}, 
and recalling that~$\partial_t U(\cdot,0) = v_0$ in $L^2(\Omega)$, 
we obtain
\begin{equation} \label{eq:18end}
\begin{aligned}
(I) \le \left(\sqrt{T} \,\| (\Id - \tildePg_{h_{\bx},{p_{\bx}}}) \partial_t^2 U \|_{L^2(Q_T)}  
+ 
 \| (\Id^{\bx} - \tildePg_{h_{\bx},p_{\bx}}) v_0 \|_{L^2(\Omega)} \right) \| W_{\bh} \|_{\V^m(Q_T)}.
\end{aligned}
\end{equation}
For~$(II)$, 
from the definition of~$\tildePg_{h_{\bx},p_{\bx}}$ in~\eqref{eq:12end}, 
the first identity in~\eqref{eq:1}, 
and the commutativity of~$\tildePpt_{h_t,p_t}$ with~$\L$, 
we get
\begin{equation*}
\begin{aligned}
(II)  = \int_0^T \a\big((\Id - \tildePpt_{h_t,p_t}) U(\cdot,t), \partial_t W_{\bh}(\cdot,t)\big)\, e^{-t/T}\, \dd t 
&= ( \L (\Id - \tildePpt_{h_t,p_t}) U, \partial_t W_{\bh})_{L^2_e(Q_T)}
\\ &
 = ((\Id - \tildePpt_{h_t,p_t}) \L U, \partial_t W_{\bh})_{L^2_e(Q_T)}.
\end{aligned}
\end{equation*}
Then, the Cauchy--Schwarz inequality and~\eqref{eq:7} 
give
\begin{equation} \label{eq:19end}
\begin{aligned}
(II) \le \sqrt{T} \, \| (\Id - \tildePpt_{h_t,p_t})  \L U \|_{L^2_e(Q_T)} \| W_{\bh} \|_{\V^m(Q_T)}.
\end{aligned}
\end{equation}
Combining \eqref{eq:17end}--\eqref{eq:19end}, we obtain \eqref{eq:14end}.
\end{proof}

\subsection{Space--Time Error Estimates}\label{sec:rates}
We introduce the spatial counterpart to the 
space--time projector~$\tildePg_{h_{\bx},p_{\bx}}$ 
which was defined in~\eqref{eq:12end}: 
let~$\Pg_{h_{\bx},{p_{\bx}}} : H^m_0(\Omega) \to \Vx$ 
be defined by
\begin{equation}\label{eq:Phpx} 
	\a\big((\Pg_{h_{\bx},p_{\bx}} - \Id) w, w_{h_{\bx}}\big) = 0 
	\qquad \text{for all~} w_{h_{\bx}} \in \Vx.
\end{equation}
Assume that the finite-dimensional space $V_{h_{\bx}}^{p_{\bx}}(\Omega) \subset H_0^m(\Omega)$ 
satisfies the following approximation property: 
for all $w \in H^{s_{\bx}+1}(\Omega) \cap H_0^m(\Omega)$ with $m \le s_{\bx} \le p_{\bx}$ 
it holds true
\begin{align*}
 	\| (\Id - \Pg_{h_{\bx},p_{\bx}} ) w \|_{H^m(\Omega)} 
\lesssim 
	h_{\bx}^{s_{\bx}+1-m} \| w \|_{H^{s_{\bx}+1}(\Omega)},
\end{align*}
where the constant implicit in $\lesssim$ may depend on $p_{\bx}$. 
This property is satisfied, for instance, 
for standard finite element spaces of degree~$p_{\bx}\ge 1$ when~$m=1$, 
or for tensor-product $C^{m-1}$-spline spaces and~$p_{\bx}\ge m$ on tensor product domains $\Omega$. 
The corresponding estimate for the space--time projection~$\tildePg_{h_{\bx},p_{\bx}}$ 
follows directly: 
for all~$W\in L^2(0,T;H^{s_{\bx}+1}(\Omega))\cap L^2(0,T;H^m_0(\Omega))$ with $m \le s_{\bx} \le p_{\bx}$ 
it holds true
\begin{align} \label{eq:86}
	\| (\Id - \tildePg_{h_{\bx},p_{\bx}} ) W \|_{L^2(0,T;H^m(\Omega))} \lesssim h_{\bx}^{s_{\bx}+1-m} \| W \|_{L^2(0,T;H^{s_{\bx}+1}(\Omega))},
\end{align}
In the following theorem, we prove error estimates in the~$L^2(0,T;H^m(\Omega))$ norm. 
\begin{theorem}[Space--time error estimates] \label{prop:projxt}
For a fixed $p_{\bx} \in \N$ (see Section~\eqref{sec:1.2end}), 
let~$s_{\bx}$ be an integer such that~$m \le s_{\bx} \le p_{\bx}$.
Assume that the solution~$U$ of \eqref{eq:9} satisfies $U \in H^2(0,T;H^{s_{\bx}+1}(\Omega))$ 
and the datum $v_0 \in H^{s_{\bx}+1}(\Omega)\cap H^m_0(\Omega)$. 
Then we have the following error estimates.

\noindent 
\textbf{(i) $hp$-version in time.} In the regime in~\eqref{eq:reg1}, let $1 \le s_t \le p_t-1$ be an integer. If $U$ also satisfies~$U \in H^{s_t+3}(0,T;H_0^m(\Omega))$ and $\L U \in H^{s_t+3}(0,T;L^2(\Omega))$, 
then we have
\begin{equation*} 
	\begin{aligned}
		| U-U_{\bh} |_{L^2(0,T;H^m(\Omega))} & \lesssim h_{\bx}^{s_{\bx}+1-m} 
                        \big({\| U \|_{L^2(0,T;H^{s_{\bx}+1}(\Omega))}} + 
                        T\,\| \partial_t^2 U \|_{L^2(0,T;H^{s_{\bx}+1}(\Omega))} + 
                        \sqrt{T} \,\| v_0 \|_{H^{s_{\bx}+1}(\Omega)}\big)
		\\ & \quad + \left(1+\frac{T}{h_t} \mathds{1}_{\{p_t \text{ odd}\}} \right)
		h_t^{s_t+2} \sqrt{\frac{(p_t-1-s_t)!}{(p_t-1+s_t)!}} 
                            \Big( \| \partial_t^{s_t+2} U \|_{L^2(0,T;H^m(\Omega))} 
	\\ & \quad + T \| \partial_t^{s_t+3} U \|_{L^2(0,T;H^m(\Omega))} + T\, 
             \| \partial_t^{s_t+2} \L U \|_{L^2(Q_T)} + T^2 \, \| \partial_t^{s_t+3} \L U \|_{L^2(Q_T)} \Big),  
	\end{aligned}
\end{equation*}
with an implicit constant independent of $T$, $h_{\bx}$, $s_{\bx}$, $h_t$, $s_t$, and $p_t$. 

\noindent 
\textbf{(ii) $h$-version.} In the asymptotic regime in~\eqref{eq:reg2} with $p_t$ even, 
          let $1 \le s_t \le p_t-1$ be an integer. 
          If $U$ also satisfies~$U \in H^{s_t+3}(0,T;H_0^m(\Omega))$ 
          and $\L U \in H^{s_t+3}(0,T;L^2(\Omega))$, then we have
\begin{equation*} 
	\begin{aligned}
		| U-U_{\bh} |_{L^2(0,T;H^m(\Omega))} 
                & \lesssim h_{\bx}^{s_{\bx}+1-m} \big(\| U \|_{L^2(0,T;H^{s_{\bx}+1}(\Omega))} 
                +T \,\| \partial_t^2 U \|_{L^2(0,T;H^{s_{\bx}+1}(\Omega))} 
                + \sqrt{T} \,\| v_0 \|_{H^{s_{\bx}+1}(\Omega)}\big)
		\\ & \quad + h_t^{s_t+2} \Big( \| \partial_t^{s_t+2} U \|_{L^2(0,T;H^m(\Omega))} + T \| \partial_t^{s_t+3} U \|_{L^2(0,T;H^m(\Omega))} 
		\\ & \quad + T\, \| \partial_t^{s_t+2} \L U \|_{L^2(Q_T)} + T^2 \, 
                      \| \partial_t^{s_t+3} \L U \|_{L^2(Q_T)} \Big), 
	\end{aligned}
\end{equation*}
with an implicit constant independent of $T$, $h_{\bx}$, $s_{\bx}$, $h_t$, and $s_t$ (depending on $p_t$). 
\end{theorem}
\begin{proof}
Using the triangle inequality, we obtain
\begin{equation*}
	| U-U_{\bh} |_{L^2(0,T;H^m(\Omega))} \le | U- \tildePg_{h_{\bx},p_{\bx}} \tildePpt_{h_t,p_t} U |_{L^2(0,T;H^m(\Omega))} + | U_{\bh} - \tildePg_{h_{\bx},p_{\bx}} \tildePpt_{h_t,p_t} U |_{L^2(0,T;H^m(\Omega))}.
\end{equation*}
To estimate the first term, we use the triangle inequality and \eqref{eq:stabPispace} to deduce
\begin{equation*}
\begin{aligned}
	&| U- \tildePg_{h_{\bx},p_{\bx}} \tildePpt_{h_t,p_t} U |_{L^2(0,T;H^m(\Omega))} \le | (\Id - \tildePg_{h_{\bx},p_{\bx}}) U |_{L^2(0,T;H^m(\Omega))}  + | \tildePg_{h_{\bx},p_{\bx}} (U-  \tildePpt_{h_t,p_t} U) |_{L^2(0,T;H^m(\Omega))}  
	\\ & \lesssim | (\Id - \tildePg_{h_{\bx},p_{\bx}}) U |_{L^2(0,T;H^m(\Omega))}  + | U-  \tildePpt_{h_t,p_t} U |_{L^2(0,T;H^m(\Omega))}.
\end{aligned}
\end{equation*}
For the second term, recalling the definition of the norm $\| \cdot \|_{\V^m(Q_T)}$ in~\eqref{eq:7} and applying Proposition~\ref{prop:abstractxt}, we get
\begin{equation*}
\begin{aligned}
	&| U_{\bh} - \tildePg_{h_{\bx},p_{\bx}} \tildePpt_{h_t,p_t} U |_{L^2(0,T;H^m(\Omega))}\\
	 & \qquad \lesssim \sqrt{T} \| U_{\bh} - \tildePg_{h_{\bx},p_{\bx}} \tildePpt_{h_{t},p_t} U \|_{\mathcal{V}^m(Q_T)}
	\\ & \qquad \lesssim T\,\|(\Id - \tildePg_{h_{\bx},p_{\bx}})\partial_t^2 U \|_{L^2(Q_T)}  
           + \sqrt{T} \,\|(\Id^{\bx} - \tildePg_{h_{\bx},p_{\bx}}) v_0 \|_{L^2(\Omega)} 
           + T\,\|(\Id - \tildePpt_{h_t,p_t}) \L U \|_{L^2(Q_T)}.
\end{aligned}
\end{equation*}
Combining the two estimates above, we obtain
\begin{equation*}
\begin{aligned}
	| U- U_{\bh} |_{L^2(0,T;H^m(\Omega))} & \lesssim | (\Id - \tildePg_{h_{\bx},p_{\bx}}) U |_{L^2(0,T;H^m(\Omega))}  + | U-  \tildePpt_{h_t,p_t} U |_{L^2(0,T;H^m(\Omega))} 
	\\ & \quad + T\,\|(\Id - \tildePg_{h_{\bx},p_{\bx}})\partial_t^2 U \|_{L^2(Q_T)}  
           +  \sqrt{T} \,\|(\Id^{\bx} - \tildePg_{h_{\bx},p_{\bx}}) v_0 \|_{L^2(\Omega)} + 
              T\,\|(\Id - \tildePpt_{h_t,p_t}) \L U \|_{L^2(Q_T)}.
\end{aligned}
\end{equation*}
Then, we only need to estimate all terms on the right-hand side. 
For the terms containing the projector~$\tildePg_{h_{\bx},p_{\bx}}$, 
using \eqref{eq:86} and Poincar\'e inequality, 
we obtain
\begin{equation*}
\begin{aligned}
	| (\Id - \tildePg_{h_{\bx},p_{\bx}}) U |_{L^2(0,T;H^m(\Omega))} & \lesssim h_{\bx}^{s_{\bx}+1-m} \| U \|_{L^2(0,T;H^{s_{\bx}+1}(\Omega))},
	\\ \|(\Id - \tildePg_{h_{\bx},p_{\bx}})\partial_t^2 U \|_{L^2(Q_T)} & \lesssim  \|(\Id - \tildePg_{h_{\bx},p_{\bx}})\partial_t^2 U \|_{L^2(0,T;H^m(\Omega))} \lesssim h_{\bx}^{s_{\bx}+1-m} \| \partial_t^2 U \|_{L^2(0,T;H^{s_{\bx}+1}(\Omega))},
	\\ \|(\Id^{\bx} - \tildePg_{h_{\bx},p_{\bx}}) v_0 \|_{L^2(\Omega)} & \lesssim \|(\Id^{\bx} - \tildePg_{h_{\bx},p_{\bx}}) v_0 \|_{H^m(\Omega)} \lesssim h_{\bx}^{s_{\bx}+1-m} \| v_0 \|_{H^{s_{\bx}+1}(\Omega)}.
\end{aligned}
\end{equation*}
The terms containing the projector~$\tildePpt_{h_t,p_t}$ are estimated using the temporal estimates in Corollary~\ref{cor:4}, and the proof of the error estimates in both~\emph{\textbf{(i)}} and~\emph{\textbf{(ii)}} is complete.
\end{proof}
\begin{cor}[Space--time error bound under temporal Gevrey regularity]\label{cor:Gevrey}
Assume the spatial Gevrey regularity~\eqref{eq:3} for the initial 
data $u_0,v_0$ and the temporal Gevrey-regularity~\eqref{eq:gevF}
for the source~$F$.
Furthermore, assume that the number~$N_t\in \N$ of time steps
and the polynomial degree~$p_{\bx} \in \N$ 
of the space discretization (see Section~\eqref{sec:1.2end}) are fixed. 
Assume also that the solution~$U$ of \eqref{eq:9} satisfies $U \in H^2(0,T;H^{p_{\bx}+1}(\Omega))$.
Then we have the following error estimate as $p_t\to\infty$ and $h_{\bx}\to 0$: there exists $C>0$ (depending on $T$, but not on $h_{\bx}$, $p_t$) 
such that
\begin{equation*} 
	\begin{aligned}
	| U-U_{\bh} |_{L^2(0,T;H^m(\Omega))} 
           & \leq C 
           \left(h_{\bx}^{p_{\bx}+1-m}  
                  + \exp(-\beta p_t^{1/\delta}) 
                  \right)
	\end{aligned}
\end{equation*}
for some constant~$\beta>0$ independent of~$p_t$.
\end{cor}
\begin{proof}
The result is obtained by combining Theorem~\ref{prop:projxt} 
with the estimate in~\eqref{eq:Gevrey_high} and Remark~\ref{hpG}.	
\end{proof}

\begin{remark}[Error estimates in~$L^2(Q_T)$]\label{rem:L2}
Under the assumptions of Corollary~\ref{cor:Gevrey}, 
suppose, in addition, that the following 
elliptic regularity condition holds for the spatial differential operator and for $\Omega$: 
for any~$f\in L^2(\Omega)$, the problem of finding~$\varphi\in H^m_0(\Omega)$ 
such that~$a(v,\varphi)=(f,v)_{L^2(\Omega)}$ for all~$v\in H^m_0(\Omega)$ 
satisfies~$\varphi\in H^{2m}(\Omega)$ and there exists~$C>0$ 
such that ~$|\varphi|_{H^{2m}(\Omega)}\le C \|f\|_{L^2(\Omega)}$ 
(see, e.g. \cite[\S 2.5.2]{GazzolaGrunauSweers2010}).
Then, 
provided that $p_{\bx} \ge 2m-1$ (see, e.g. \cite[Theorem 3.3]{TagliabueDedeQuarteroni2013}), 
the following error estimate holds: 
there exists 
 $C>0$
(depending on $T$, but not on $h_{\bx}$, $p_t$) 
such that
\[
\| U-U_{\bh} \|_{L^2(Q_T)} 
      \leq 
      C \left(h_{\bx}^{p_{\bx}+1}
                  + \exp(-\beta p_t^{1/\delta} 
                  )\right)
\]
for some constant~$\beta>0$ independent of~$p_t$.
\end{remark}
\begin{remark}[Balancing the spatial and temporal discretizations: algebraic convergence in space] \label{rem:new}
Under the assumptions of Corollary~\ref{cor:Gevrey}, 
the spatial error decays algebraically in $h_{\bx}$, 
whereas the temporal one decays root-exponentially in $p_t$. 
The two errors are of comparable size if
\begin{equation*}
	p_t \; \approx \; \left(\log\! \left( h_{\bx}^{-1} \right)\right)^{\delta}. 
\end{equation*}
The cost of the method is thus 
dominated by the spatial discretization: exponential convergence in time implies that the cost of solving the IBVP \eqref{eq:Evol} 
over a time-interval $(0,T)$ numerically
to accuracy $O(h_{\bx}^{p_x+1-m})$ in $L^2(0,T;H^m(\Omega))$ requires, 
up to log-terms, a number of DOFs of one elliptic problem only.
We quantify the algorithmic cost in the next section.
\end{remark}

\emph{Space--time Gevrey regularity} implies, 
with the present $hp$-timestepping scheme and a spectral discretization 
in~$\Omega$, exponential convergence in space and time.

\begin{remark}[Spatiotemporal Gevrey regularity]\label{rmk:xtGreg}
It is classical \cite[Chap.~11]{LM3} that solutions of \eqref{eq:Evol} 
can exhibit Gevrey-regularity concurrently in $\boldsymbol{x}$ and $t$. 
Sufficient conditions have been detailed e.g. in \cite[Chap.~11.1]{LM3}.
Importantly, these results cover also mixed boundary conditions, 
with inhomogeneous, Gevrey-regular boundary and initial data 
\cite[Chap.~11.1, Eqn.~(1.2),~(1.17)]{LM3}.
Boundary conditions are specified in terms of a regular system 
$\{ B_j \}_{j=0,\ldots,2m-1}$ of linear boundary differential operators
$B_j$ of order $j$, which 
constitute a normal system of boundary operators
for the spatial differential operator $A$.
The PDE is then subject to either Dirichlet boundary conditions
determined by the boundary operators
$\{ B_j \}_{j=0,1,...,m-1}$ 
or to Neumann conditions given by the 
boundary operators $\{ B_j \}_{j=m,m+1,...,2m-1}$.

Assume that $s\geq 1$, $ms>1$, and that the inhomogeneous initial and boundary data~$u_0$, $v_0$, and $\{ g_j \}_{j=0,1,...,2m-1}$, as well as the forcing $F$, are Gevrey-$s$ regular in the sense of~\cite[Chap.~11, Eqn.~(1.17)]{LM3} and satisfy compatibility conditions  \cite[Chap.~11, Eqn.~(1.18)]{LM3}. Assume also that the boundary $\partial\Omega$ is Gevrey-$s$ regular\footnote{It is well-known \cite{BMPS21,Plam98}
	that in nonsmooth domains solutions of the acoustic wave equation, i.e. \eqref{eq:Evol} with $m=1$, in space dimension $n=2$, develop point singularities.}. Then, the unique solution $U$ of~\eqref{eq:Evol},\eqref{eq:Cauchy} belongs to $\cD_{ms,s}(\overline{Q}_T)$. 
Specifically \cite[page~250, last line of proof]{LM3},
there are constants $c_*,L_*$ such that
\begin{equation}\label{eq:xtGsRg}
\forall \boldsymbol{\alpha}\in \N_0^n, \; \forall \ell \in \N_{0},\;
\forall (\boldsymbol{x},t) \in \overline{Q}_T: \quad 
| D^{\boldsymbol{\alpha}}_{\boldsymbol{x}} D^\ell_t U(\boldsymbol{x},t) | \leq c_*L_*^{|\boldsymbol{\alpha}|+\ell} (|\boldsymbol{\alpha}|!)^s (\ell!)^{ms}
\;.
\end{equation}
\end{remark}

\begin{cor} [Space--time error bound under spatiotemporal Gevrey-$s$ regularity]\label{cor:xtGs}
For $m=1$ and $s>1$ (i.e. second order, elliptic operator $A$),
the regularity \eqref{eq:xtGsRg} implies exponential convergence 
if a \emph{mapped spectral element method} is employed for space discretization.
Consider a finite partition $\cP = \{ \Omega_j \}_{1\leq j \leq J}$ of $\Omega$ such that 
each subdomain $\Omega_j = M_j(\hat{\Omega})$ with $\hat{\Omega} = (-1,1)^n$ 
and $M_j$, $j=1,...,J$ a diffeomorphism which is Gevrey-$s$ regular and non-degenerate 
up to $\partial \Omega_j$
and such that the collection $\{M_j \}_{1 \le j \le J}$ is 
exactly compatible across interfaces 
$F_{ij} = \overline{\Omega_i} \cap \overline{\Omega_j}$. The space-discretization of~\eqref{eq:Evol} is then based on 
$$
V^{p_{\bx}}_{\cP}(\Omega)
:= 
\{ v \in H^1_0(\Omega) | \; \forall j\in 1,...,J:\; v|_{\Omega_j} \circ M_j \in \Q^{p_{\bx}}(\hat{\Omega}) \}
\;
$$
where $\mathbb{Q}^{p_{\bx}}(\hat{\Omega})$ 
denotes the space of tensor-product polynomials of degree at most $p_{\bx}$ 
in each coordinate variable on the reference domain $\hat{\Omega}$. 

Then, 
there exists $C>0$ 
(depending on $T$, but not on $h_{\bx}$, $p_{\bx}$, $p_t$) 
such that
\begin{equation}
        \begin{aligned}
        | U-U_{\bh} |_{L^2(0,T;H^m(\Omega))} 
           & \leq 
           C \left(\exp(-\beta{p_{\bx}^{1/s}})  
                  + \exp(-\beta p_t^{1/s} 
                  )\right)
        \end{aligned}
\label{eq:xtGs}
\end{equation}
as $p_{\bx}, p_t\to\infty$, for some constant~$\beta>0$ independent of~$p_{\bx}$, $p_t$.
\end{cor}
\begin{proof}
One argues as in the proof of Corollary~\ref{cor:Gevrey}.
With the Gevrey-regularities in $x$ and in $t$ in \eqref{eq:xtGsRg} 
and the mapped spectral element space discretization
based on the space $V^{p_{\bx}}_{\cP}(\Omega)$
(remark that exact interpatch compatibility of the maps $M_j$ 
ensures one common set of collocation points on the interface $F_{ij}$,
from either $\Omega_i$ or $\Omega_j$ which, in turn, ensure interpatch continuity
of the patch-wise spectral interpolants)
one obtains the claimed error bound as in the proof of Theorem~\ref{prop:projxt}:
with $\Pg_{\cP,{p_{\bx}}} : H^1_0(\Omega) \to V^{p_{\bx}}_{\cP}(\Omega)$ 
defined as in \eqref{eq:Phpx}, with the space $V^{p_{\bx}}_{\cP}(\Omega)$
satisfying the following approximation property: 
for all $w \in H_0^1(\Omega)$ such that \eqref{eq:xtGsRg} holds 
for the constant extension in time of $w$ and with~$\ell=0$,
it holds true that
$$
\| (\Id - \Pg_{\cP,p_{\bx}} ) w \|_{H^m(\Omega)} \lesssim \exp( -\beta p_{\bx}^{1/s}) \;.
$$
Proceeding as in the proof of Corollary~\ref{cor:Gevrey}, we obtain \eqref{eq:xtGs}.
\end{proof}
We remark that the restriction to $m=1$ is only due to the need for $H^m(\Omega)$ 
interpatch conformity in the construction of a (lifted under the maps $M_j$)
Gauss-Lobatto tensorized spectral interpolant in $\hat{\Omega} = (-1,1)^n$, 
for which we have the exponential bounds \eqref{eq:xtGs}.

\section{Numerical Experiments}
\label{sec:numerical}

We present numerical tests to verify the theoretical convergence results.
Before doing so, we describe the solver used in the experiments and the computational complexity in both cases of algebraic and root-exponential convergence in space.

\subsection{Matrix Form and Solver}
\label{sc:MatSolv}
Let us fix bases~$\{\varphi_j^{\bx}\}_{j=1}^{\dimx}$ 
and~$\{\varphi_\ell^t\}_{\ell=1}^{\dimt}$ of the discrete spaces~$\Vx$ and~$\Vt$, respectively. 
We define the matrices $\mathbf{M}_{\bx}, \mathbf{B}_{\bx} \in \mathbb{R}^{\dimx \times \dimx}$ and $\mathbf{C}_t, \mathbf{D}_t \in \mathbb{R}^{\dimt \times \dimt}$, 
as well as the vector~$\mathbf{F}\in \mathbb{R}^{\dimx\dimt}$ as
\begin{itemize}
	\item \textbf{spatial matrices}: for $j_1,j_2 = 1,\ldots,\dimx$,
	\begin{align*}
		\mathbf{M}_{\bx}[j_2,j_1] = (\varphi^{\bx}_{j_1}, \varphi_{j_2}^{\bx})_{L^2(\Omega)},
		\quad\quad \mathbf{B}_{\bx}[j_2,j_1] = a(\varphi_{j_1}^{\bx}, \varphi_{j_2}^{\bx}),
	\end{align*}
	\item \textbf{temporal matrices}: for $\ell_1, \ell_2 = 1,\ldots,\dimt$,
	\begin{align*}
		\mathbf{D}_t[\ell_2,\ell_1] & = \int_0^T (\varphi_{\ell_1}^t)''(t)  (\varphi_{\ell_2}^t)'(t) e^{-t/T} \dd t + (\varphi_{\ell_1}^t)'(0) (\varphi_{\ell_2}^t)'(0), 
		\\ \mathbf{C}_t[\ell_2,\ell_1] & = \int_0^T \varphi_{\ell_1}^t(t) (\varphi_{\ell_2}^t)'(t) e^{-t/T} \dd t.
	\end{align*}
	\item \textbf{right-hand side vector}: for~$j_2 = 1,\ldots,\dimx$ and~$\ell_2 = 1,\ldots,\dimt$,
	\begin{equation*}
		\mathbf{F}[(\ell_2-1)\dimx + j_2] := (F, \varphi_{j_2}^{\bx} (\varphi_{\ell_2}^t)')_{L_e^2(Q_T)} + (\varphi_{\ell_2}^t)'(0) (v_0, \varphi_{j_2}^{\bx} )_{L^2(\Omega)} - \a\big(u_0, \varphi_{j_2}^{\bx}\big) \int_0^T (\varphi_{\ell_2}^t)'(t) \, e^{-t/T} \dd t.
	\end{equation*}
\end{itemize}
The matrix form of system~\eqref{eq:11end} is
\begin{equation}\label{eq:linsystem}
	(\mathbf{D}_{t} \otimes \mathbf{M}_{\bx} + \mathbf{C}_{t} \otimes \mathbf{B}_{\bx}) \mathbf{U}_{\bh} = \mathbf{F}
\end{equation}
where~$\otimes$ denotes the Kronecker product.
The vector~$\mathbf{U}_{\bh}$ collects the coefficients of the discrete unknown~$U_{\bh}$ with respect to the chosen basis of~$\Vx \otimes \Vt$ ordered appropriately. \medskip

As in~\cite{Tani2017,LangerZank2021} (see also~\cite{LoliSangalli2025,Zank2025}), in the numerical experiments, we solve~\eqref{eq:linsystem} by employing a variant of the \emph{Bartels–Stewart method} \cite{BartelsStewart1972}, which relies on the complex Schur decomposition of the matrix $ \mathbf{D}_t^{-1} \mathbf{C}_t$ as 
\begin{equation*}
	\mathbf{D}_t^{-1} \mathbf{C}_t  = \mathbf{Q}_t \mathbf{R}_t \mathbf{Q}_t^H,
\end{equation*}
where~$\mathbf{Q}_t$ is a unitary matrix, $\mathbf{R}_t$ is an upper triangular matrix, and the superscript~$H$ denotes the conjugate transpose.
The main steps of the method are summarized in Algorithm~\ref{alg:1}.

\begin{algorithm}[ht!]
	\caption{Solver for system~\eqref{eq:linsystem}} \label{alg:1}
	\begin{algorithmic}[1]
		\State{\textbf{Compute} the complex Schur decomposition $\mathbf{Q}_t,\mathbf{R}_t$ of $\mathbf{D}_t^{-1} \mathbf{C}_t$}
		\vspace{0.1cm}
		\State{\textbf{Solve} for $\mathbf{Y}_{\bh}$ the system $\left(\mathbf{D}_{t} \otimes \mathbf{Id}_{\bx} \right) \mathbf{Y}_{\bh} = \mathbf{F}$}
		\vspace{0.1cm}
		\State{\textbf{Update} $\mathbf{Y}_{\bh} \leftarrow \left(\mathbf{Q}_t^H \otimes \mathbf{Id}_{\bx}\right) \mathbf{Y}_{\bh}$}
		\vspace{0.1cm}
		\State{\textbf{Solve} for $\mathbf{Z}_{\bh}$ the system $\left(\mathbf{Id}_t \otimes \mathbf{M}_{\bx} + \mathbf{R}_t \otimes \mathbf{B}_{\bx} \right) \mathbf{Z}_{\bh} =\mathbf{Y}_{\bh}$}
		\vspace{0.1cm}
		\State{\textbf{Compute} the final solution~$\mathbf{U}_{\bh} = 
			(\mathbf{Q}_t \otimes \mathbf{Id}_{\bx}) \mathbf{Z}_{\bh}$}
	\end{algorithmic}
\end{algorithm}
We emphasize that the complex Schur decomposition of $\mathbf{D}_t^{-1} \mathbf{C}_t$ needs to be computed only once. The system matrix in Step~4 has a block upper-triangular structure, so the system can be solved by a (block)-back substitution. Moreover, Step~2 requires solving a set of completely independent linear systems with the same matrix~$\mathbf{D}_t$, while Steps~3 and~5 only involve matrix-vector products.
The computational cost of the procedure can be quantified as follows.  
\begin{itemize}
	\item Step~1: the Schur decomposition requires $\mathcal{O}((\dimt)^3)$ Floating Point Operations (FLOPs).
	\item Step~2: the LU factorization of the matrix~${\mathbf{D}}_t$ and the solution of the corresponding~$\dimx$ independent linear systems requires a total of~$\mathcal{O}((\dimt)^3 + \dimx (\dimt)^2)$ FLOPs.
	\item Steps~3 and~5: the $\dimx$ matrix-vector multiplications involving either~$\mathbf{Q}_t^H$ or~$\mathbf{Q}_t$ contribute a total cost for each step of~$\mathcal{O}(\dimx (\dimt)^2)$ FLOPs.
	\item Step~4: the system to be solved has block upper-triangular matrix, where each block has size~$\dimx \times \dimx$. Denote by~$\Upsilon_{\bx}$ the cost of solving the linear system corresponding to one of the~$\dimt$ blocks on the diagonal, and by~$\Theta_{\bx}$ the cost of a matrix-vector product involving one of the~$\dimt(\dimt-1)/2$ off-diagonal blocks. 
Then, the total computational cost of Step~4 asymptotically scales as
$\mathcal{O}(\Theta_{\bx} (\dimt)^2 + \Upsilon_{\bx} \dimt)$ FLOPs.
\end{itemize}
Summing all contributions, 
the total computational cost of Algorithm~\ref{alg:1} asymptotically scales as
\begin{equation*}
	\mathcal{O}((\dimt)^3 + \dimx (\dimt)^2 + \Theta_{\bx} (\dimt)^2 + \Upsilon_{\bx} \dimt) \quad \text{FLOPs}.
\end{equation*}

\paragraph{Algebraic convergence in space.}
Suppose we use finite elements with a fixed polynomial degree $p_{\bx}$ in space and $C^1$ splines on a fixed mesh with~$N_t$ elements in time. Hence, 
\begin{equation*}
	\dimx = \mathcal{O}(h_{\bx}^{-n}), \quad\quad \dimt = \mathcal{O}(p_t),
\end{equation*}
where we recall that $n\in\{1,2,3\}$ is the spatial dimension of $\Omega$.
The spatial matrices~$\mathbf{M}_{\bx}$ and~$\mathbf{B}_{\bx}$ are sparse, symmetric, and positive definite. Therefore, 
in the block upper-triangular system in Step~4, the off-diagonal blocks are sparse and the blocks on the diagonal are sparse and symmetric, hence the corresponding linear systems can be solved, e.g., with sparse direct solvers as in~\cite[\S2.2]{Zank2025}. 
Therefore, we have $\Theta_{\bx} = \mathcal{O}(\dimx)=\mathcal{O}(h_{\bx}^{-n})$ 
and $\Upsilon_{\bx} = \mathcal{O}((\dimx)^{\frac{n+1}{2}})$ 
(see~\cite[Table~1]{Zank2025}), hence~$\Upsilon_{\bx} =\mathcal{O}(h_{\bx}^{-\frac{n(n+1)}{2}})$. 
In this case, the total cost of Algorithm~\ref{alg:1} asymptotically scales as
\begin{equation*}
	\mathcal{O}(p_t^3 + h_{\bx}^{-n} p_t^2 + h_{\bx}^{-\frac{n(n+1)}{2}} p_t) \quad \text{FLOPs}.
\end{equation*}
Under the assumptions of Corollary \ref{cor:Gevrey}, then (see also Remark \ref{rem:new}) the total cost asymptotically scales as
\begin{equation*}
	\begin{cases}
		\mathcal{O}\big(h_{\bx}^{-1} \left(\log(h_{\bx}^{-1})\right)^{2\delta
		})\big)  &\text{FLOPs} \quad \text{\ if~$n=1$},\\
		\mathcal{O}\big(h_{\bx}^{-3} \left(\log(h_{\bx}^{-1})\right)^{\delta}		
		\big)  &\text{FLOPs} \quad \text{\ if~$n=2$},\\
		\mathcal{O}\big(h_{\bx}^{-6} \left(\log(h_{\bx}^{-1})\right)^{\delta}
		 \big)  &\text{FLOPs} \quad  \text{\ if~$n=3$}.
	\end{cases}
\end{equation*}
\paragraph{Root-exponential convergence in space.}
Suppose now we use finite elements in space and $C^1$ splines in time on fixed meshes with $N_{\bx}$ elements in space and $N_t$ elements in time, respectively. Hence, 
\begin{equation*}
	\dimx = \mathcal{O}(p_{\bx}^n), \quad\quad \dimt = \mathcal{O}(p_t).
\end{equation*}
As in the previous case, 
the spatial matrices~$\mathbf{M}_{\bx}$ and~$\mathbf{B}_{\bx}$ are 
sparse, symmetric, and positive definite. 
Therefore, we have 
$\Theta_{\bx} = \mathcal{O}(p_{\bx}^{2n})$ and $\Upsilon_{\bx} =\mathcal{O}(p_{\bx}^{3n})$ (see \cite[Table 1]{Zank2025}). 
In this case, the cost of Algorithm~\ref{alg:1} scales as
\begin{equation*}
\mathcal{O}(p_t^3 + p_{\bx}^n p_t^2 + p_{\bx}^{2n}p_t^2 + p_{\bx}^{3n} p_t ) \quad \text{FLOPs}.
\end{equation*}
Under the assumptions of Corollaries \ref{cor:Gevrey} and \ref{cor:xtGs} 
(see also Remark \ref{rmk:xtGreg}), we choose to use $p_{\bx}=p_t=p$ large. 
With this choice, the total cost scales asymptotically, when $p\to\infty$,
 as $\mathcal{O}(p^{3n+1})$.
\subsection{Numerical Tests}
\label{sc:tests}
The $h$-convergence of method~\eqref{eq:11end} was tested in \cite{FerrariPerugia2026} for the case $m=1$. Here, we focus on the $p$-convergence, which is the main novelty of the present analysis. On a fixed temporal mesh, Corollary~\ref{cor:Gevrey} predicts a root-exponential decay of the error in~$p_t$, whose rate depends on the Gevrey regularity in time of the solution. We numerically test Corollaries \ref{cor:Gevrey} and \ref{cor:xtGs}, measuring the error in $L^2(Q_T)$, for problem \eqref{eq:2} in $Q_T=\Omega \times (0,T)$ with $\Omega=(0,1)^n$ and $T=1$ in two cases: 
the acoustic wave equation, i.e., $m=1$ and $\L = -\Delta_{\bx}$, with $n\in\{1,2\}$, 
and the bending vibrations of a clamped beam, i.e., $m=2$ and $\L=\partial_x^4$, with $n=1$. 
We consider data whose Gevrey index is prescribed a priori, so that the decay of the error in $p_t$ can be compared with the predicted rate. In Example~1 (Section \ref{ex:1}) the temporal regularity of the solution is determined by the source term, in Example~2 (Section \ref{ex:2}) by the initial condition, for $m=1$ and $m=2$, and in Example 3 (Section \ref{ex:3}) by both. In Examples 1 and 2, we increase the polynomial degree $p_t$ in time on a fixed temporal mesh, with a fixed spatial discretization that is sufficiently fine for the spatial error to be negligible. In Example 3, we increase the polynomial degrees in space and time together, $p_{\bx}=p_t$, on fixed meshes in space and time.

\paragraph{Discretization.} 
For the time variable $t$, 
we use the space~$\Vt = S_{h_t}^{p_t,1}(0,T) \cap H^2_{0,\bullet}(0,T)$ of $C^1$ splines of degree~$p_t$, 
on a uniform mesh with~$N_t=10$ elements for~$m=1$ and~$N_t=500$ elements for~$m=2$ (see Section~\ref{ex:2}). 
We test with~$p_t=2,\ldots,16$ in all the examples. 
In the spatial variable, 
we use splines in~$H^m_0(\Omega)$ on a uniform mesh with~$N_{\bx}$ elements in each direction (tensor-product splines for~$n=2$). 
For~$m=1$, we use maximal regularity splines of degree~$p_{\bx}=8$ in Examples~1 and~2, 
with~$N_{\bx}=512$ in Example~1 ($n=2$) and~$N_{\bx}=1024$ in Example~2 ($n=1$), and $C^0$ piecewise polynomials of degree~$p_{\bx}=p_t$ with~$N_{\bx}=10$ in Example~3. 
For~$m=2$, we use maximal regularity splines of degree~$p_{\bx}=8$ with~$N_{\bx}=256$, 
omitting the first two and the last two B-splines, which gives a subspace of~$H^2_0(0,1)$ (see Remark~\ref{rem:px}). 
In all examples, we compute the discrete solution~$U_{\bh}$ of~\eqref{eq:11end}, 
which approximates~$U-u_0$, where~$U$ is the exact solution of \eqref{eq:2} and~$u_0$ 
also denotes the constant extension in time of the initial condition~$u_0$. 
We report the relative error $\|U-U_{\bh}-u_0\|_{L^2(Q_T)}/\|U\|_{L^2(Q_T)}$. 
The elliptic regularity assumption of Remark~\ref{rem:L2} is satisfied in all examples, 
since~$\Omega$ is convex for~$m=1$ and one-dimensional for~$m=2$. 
Hence, by Remark~\ref{rem:L2}, in Examples~1 and~2 we expect a decay of the error 
as~$\text{exp}(-\beta p_t^{1/\delta})$ in~$p_t$, 
where~$\delta$ is the Gevrey index in time of the solution, 
up to the spatial contribution~$\mathcal{O}(h_{\bx}^{p_{\bx}+1})$. 
In Example~3, the spatial and temporal errors decrease concurrently and, 
by Corollary~\ref{cor:xtGs}, we expect a decay as~$\text{exp}(-\beta p^{1/s 
})$ in~$p=p_{\bx}=p_t$.
Here~$s$ is the Gevrey index of the solution jointly in space and time. 
In the figures, we use the exponents~$1/\delta$ and~$1/s$.
\footnote{The numerical examples were implemented in Matlab, using 
Matlab's standard IEEE double floating point precision throughout.
The source-codes are available at \cite{Ferrari2026}.}

%%%%%%%%%%%%%%%%%%%%%%%%%%%%%%%%%%%%%%%%%%%%%%%%%%%%%%%%%%%%%%%%
\paragraph{Test data with prescribed Gevrey regularity.} 
For~$\sigma>0$, $a<b$, and $\kappa>0$, we define the bump function
\begin{equation}\label{eq:bump}
	B_\sigma(s;a,b,\kappa)
	:=\begin{cases}
		\text{exp} (-\kappa^{\sigma}\big[(s-a)^{-\sigma}+(b-s)^{-\sigma}\big]), & a<s<b,\\
		0, & \text{otherwise}.
	\end{cases}
\end{equation}
The function~$B_\sigma(\cdot\,;a,b,\kappa)$ belongs to~$C^\infty(\R)$ and has support~$[a,b]$. Moreover, $B_\sigma(s;a,b,\kappa)=\psi_\sigma((s-a)/\kappa)\,\psi_\sigma((b-s)/\kappa)$, with~$\psi_\sigma$ as in Proposition~\ref{prop:bump} in Appendix~\ref{app:AuxRes}, where we show that~$\psi_\sigma\in G^{1+1/\sigma}(\R)$\footnote{Let~$I\subseteq\R$ be an interval and~$\delta\ge 1$. Here, we say that~$f\in C^\infty(I)$ belongs to~$G^\delta(I)$ if there exist~$C,d>0$ such that
	\begin{equation*}
		\sup_{s\in I}|f^{(\ell)}(s)|\le C\,d^{\ell}\,(\ell!)^{\delta}
		\qquad\text{for all } \ell\in\N_0.
	\end{equation*}
} (see also~\cite[Example~1.4.9]{Rodino1993}). 
Since Gevrey classes are closed under products and affine changes of variables~\cite[Propositions~1.4.5 and~1.4.6]{Rodino1993}, we have~$B_\sigma(\cdot\,;a,b,\kappa)\in G^{1+1/\sigma}(\R)$. 
Therefore, Gevrey regularity with any index~$\delta>1$ can be prescribed by choosing $\sigma=1/(\delta-1)$. We use the values in Table~\ref{tab:sigma-delta}.
\begin{table}[ht]
	\centering
	\begin{tabular}{cccc}
		\hline
		$\delta$ & $\sigma=1/(\delta-1)$ & $1/\delta$ & $1/(2\delta)$ \\
		\hline
		$1.25$ & $4$   & $0.8$ & $0.4$ \\
		$1.5$  & $2$   & $2/3$ & $1/3$ \\
		$2$    & $1$   & $1/2$ & $1/4$ \\
		$3$    & $1/2$ & $1/3$ & $1/6$ \\
		\hline
	\end{tabular}
	\caption{Choice of the parameter~$\sigma$ in~\eqref{eq:bump} for a prescribed 
Gevrey index~$\delta$ of the data, and exponents of the decay~$\text{exp}(-\beta p_t^{1/\delta})$ 
predicted by Corollary~\ref{cor:Gevrey} for~$m=1$ and of 
the decay~$\text{exp}(-\beta p_t^{1/(2\delta)})$ predicted for~$m=2$ 
when the index~$\delta=\delta_0$ comes from the initial condition.}
	\label{tab:sigma-delta}
\end{table}
The parameter~$\kappa$ is a length scale: it affects the constants $C$ and~$d$ in the bound of footnote~6, 
but not the Gevrey index $\delta$. 
We take~$\kappa=0.3$ and~$[a,b]=[0.15,0.85]$, 
so that the maximum of~$B_\sigma$ lies between~$0.1$ and~$0.5$ 
for all the values of~$\sigma$ in Table~\ref{tab:sigma-delta}. 
We define
\begin{equation} \label{eq:testA-phi-g}
	\varphi_\sigma(\bx) := \prod_{i=1}^{n}B_\sigma(x_i;0.15,0.85,0.3),
	\qquad
	g_\sigma(t) := B_\sigma(t;0.15,0.85,0.3),
\end{equation}
and we consider the data in Table~\ref{tab:test-data}.

\begin{table}[ht]
	\centering
	\begin{tabular}{lcccccc}
		\hline
		Example & $m$ & $u_0$ & $v_0$ & $F$ & temporal Gevrey index  \\
		\hline
		1 ($n=2$) & $1$ & $0$ & $0$ & $\varphi_1\,g_{\sigma_F}''-\Delta_{\bx}\varphi_1\,g_{\sigma_F}$
		& $\delta_F$ \\
		2 ($n=1$) & $1$ & $\varphi_{\sigma_0}$ & $0$ & $0$
		& $\delta_0$  \\
		2 ($n=1$) & $2$ & $\varphi_{\sigma_0}$ & $0$ & $0$
		& $2\delta_0$  \\
		3 ($n=1$) & $1$ & $\varphi_{\sigma_0}$ & $0$ & $10\,(\varphi_{\sigma_F}\,g_{\sigma_F}''-\varphi_{\sigma_F}''\,g_{\sigma_F})$
		& $\max\{\delta_0,\delta_F\}$ \\
		\hline
	\end{tabular}
	\caption{Test data. In all cases, $\varphi_\sigma$ and~$g_\sigma$ are given in~\eqref{eq:testA-phi-g}, $\sigma_F=1/(\delta_F-1)$, and $\sigma_0=1/(\delta_0-1)$.}
	\label{tab:test-data}
\end{table}

\subsubsection{Example 1. Temporal regularity from the source term} \label{ex:1}

Let~$m=1$ and~$n=2$. Fix~$\delta_F>1$ and~$\sigma_F=1/(\delta_F-1)$. We take
\begin{equation}\label{eq:test1}
	u_0 = v_0 = 0, \qquad F(\bx,t)=\varphi_1(\bx)\,g_{\sigma_F}''(t)-\Delta_{\bx}\varphi_1(\bx)\,g_{\sigma_F}(t),
\end{equation}
with $\varphi_\sigma$ and $g_\sigma$ as in \eqref{eq:testA-phi-g}, so that the exact solution is~$U(\bx,t)=\varphi_1(\bx)\,g_{\sigma_F}(t)$. The source~$F$ belongs to~$C_0^\infty(Q_T)$, since its support is contained in~$[0.15,0.85]^{3}$, and, since~$\partial_t^\ell F=\varphi_1\, g_{\sigma_F}^{(\ell+2)}-\Delta_{\bx}\varphi_1\, g_{\sigma_F}^{(\ell)}$, it satisfies~\eqref{eq:gevF} with Gevrey index~$\delta_F$. The initial conditions are trivially compatible, since~$F$ vanishes for~$t\le 0.15$. Thus, Corollary~\ref{cor:Gevrey} and Remark~\ref{rem:L2} apply with~$\delta=\delta_F$.

\begin{figure}[ht]
	\centering
	\includegraphics[width=\textwidth]{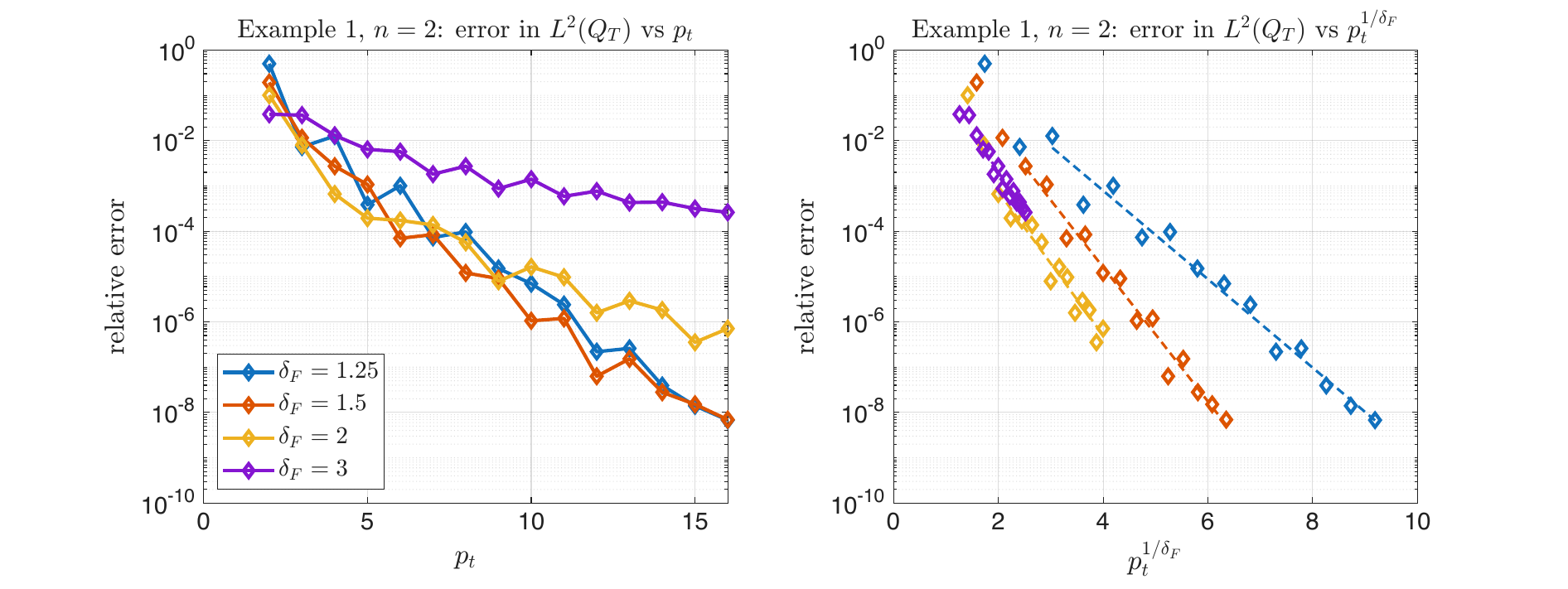}
	\caption{Example 1. 
        Relative error in~$L^2(Q_T)$ for~$N_t=10$, $p_{\bx}=8$, $N_{\bx}=512$, 
        plotted against~$p_t$ (left) and against~$p_t^{1/\delta_F}$ (right). 
        The dashed lines are least-squares fits  
        of~$\log(\text{error})$ by~$c-\beta p_t^{1/\delta_F}$ on~$p_t\ge 4$.}
	\label{fig:ex1}
\end{figure}

In Figure~\ref{fig:ex1}, we report the relative error for~$\delta_F\in\{1.25,1.5,2,3\}$ and~$p_t=2,\ldots,16$; with~$N_{\bx}=512$ and~$p_{\bx}=8$, the spatial contribution to the error is negligible. We observe that, when plotted against~$p_t^{1/\delta_F}$ (right panel), the errors lie on straight lines, up to oscillations, in agreement with the decay predicted by Corollary~\ref{cor:Gevrey} and Remark~\ref{rem:L2}.

\subsubsection{Example 2. Temporal regularity from the initial condition} \label{ex:2}

Let~$n=1$. Fix~$\delta_0>1$ and~$\sigma_0=1/(\delta_0-1)$. We take
\begin{equation}\label{eq:test2}
	u_0=\varphi_{\sigma_0},\qquad v_0=0,\qquad F=0,
\end{equation}
with~$\varphi_\sigma$ as in~\eqref{eq:testA-phi-g}. The initial datum~$u_0$ belongs to~$C_0^\infty(0,1)$ and satisfies~\eqref{eq:3} with Gevrey index~$\delta_0$, so that, by Theorem~\ref{th:tregmain}, the solution has temporal Gevrey index~$m\delta_0$.
In this example, the temporal regularity of~$U$ comes entirely from the spatial regularity of the initial datum.

\paragraph{Acoustic wave equation ($m=1$).}

Let~$\L=-\partial_x^2$. Corollary~\ref{cor:Gevrey} applies with~$\delta=\delta_0$. The exact solution is given by d'Alembert's formula
\begin{equation}\label{eq:test2-wave}
	U(x,t)=\tfrac12\big[\tilde u_0(x-t)+\tilde u_0(x+t)\big],
\end{equation}
where~$\tilde u_0$ is the odd, $2$-periodic extension of~$u_0$.

\begin{figure}[ht]
	\centering
	\includegraphics[width=\textwidth]{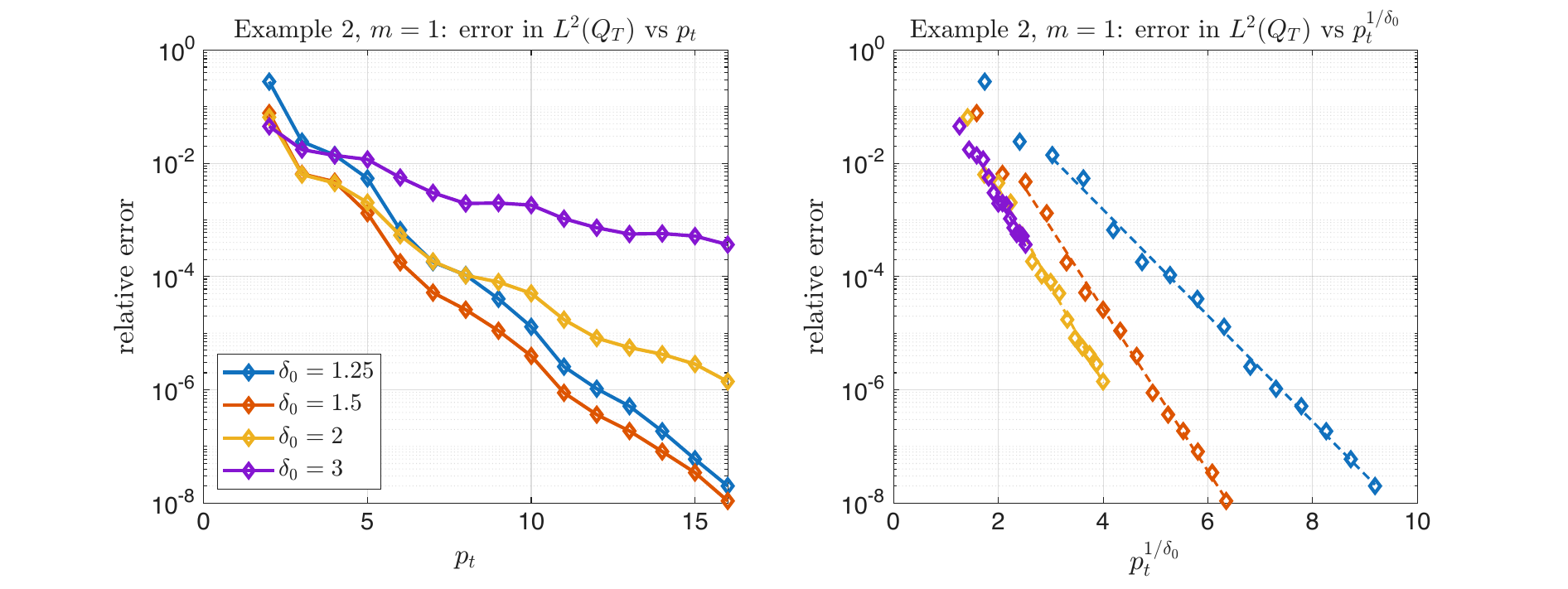}
	\caption{Example 2, $m=1$. 
        Relative error in~$L^2(Q_T)$ for~$N_t=10$, $p_{\bx}=8$, $N_{\bx}=1024$, 
        plotted versus~$p_t$ (left) and versus~$p_t^{1/\delta_0}$ (right). 
        The dashed lines are least-squares fits as in Figure~\ref{fig:ex1}.}
	\label{fig:ex2-wave}
\end{figure}

The results are shown in Figure~\ref{fig:ex2-wave}. As in Example~1, the error decays root-exponentially, and it lies close to a straight line when plotted against~$p_t^{1/\delta_0}$.

\paragraph{Clamped beam ($m=2$).}

Let~$\L=\partial_x^4$, i.e., $\a(u,v)=(u'',v'')_{L^2(0,1)}$ in~$H^2_0(0,1)$, with the clamped boundary conditions~$U=\partial_x U=0$ at~$x\in\{0,1\}$. In this case, Corollary~\ref{cor:Gevrey} applies with~$\delta=2\delta_0$, and it predicts the error decay~$\text{exp}(-\beta p_t^{1/(2\delta_0)})$.
The exact solution is given by an expansion in the eigenfunctions of~$\L$
\begin{equation}\label{eq:test2-beam}
	U(x,t)=\sum_{k=1}^\infty (u_0,W_k)_{L^2(0,1)}\cos(\beta_k^2 t)\,W_k(x),
\end{equation}
where~$\beta_k^4$, $k\in\N$, are the eigenvalues of~$\L$, with~$\beta_k$ the positive roots of~$\cos\beta\cosh\beta=1$, and the~$L^2(0,1)$-orthonormal eigenfunctions are
\begin{equation*}
	W_k(x)=\cosh(\beta_k x)-\cos(\beta_k x)-s_k\big(\sinh(\beta_k x)-\sin(\beta_k x)\big),
	\qquad
	s_k=\frac{\cosh\beta_k-\cos\beta_k}{\sinh\beta_k-\sin\beta_k}.
\end{equation*}
To avoid numerical cancellation, eigenfunctions have been scaled. 
The coefficients~$(u_0,W_k)_{L^2(0,1)}$ 
are computed by Gauss--Legendre quadrature, 
and the series~\eqref{eq:test2-beam} is truncated after~$400$ terms.
We remark that with~$600$ terms, the errors do not change. For details, see the code in \cite{Ferrari2026}.

\begin{figure}[h]
	\centering
	\includegraphics[width=\textwidth]{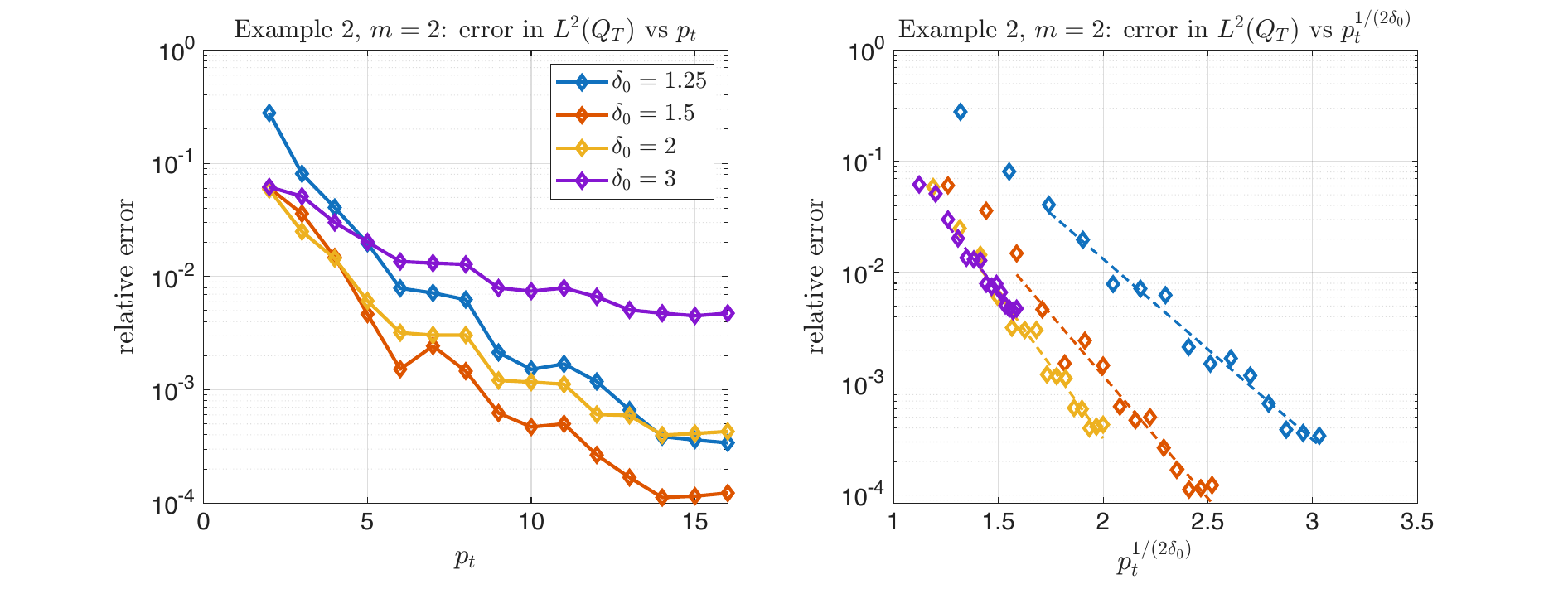}
	\caption{Example 2, $m=2$. 
        Relative error in~$L^2(Q_T)$ for~$N_t=500$, $p_{\bx}=8$, $N_{\bx}=256$, 
        plotted versus~$p_t$ (left) and versus~$p_t^{1/(2\delta_0)}$ (right).
The dashed lines are least-squares fits of~$\log(\text{error})$ by~$c-\beta p_t^{1/(2\delta_0)}$ on~$p_t\ge 4$.
        The saturation of the error for~$p_t\ge 14$ is not due to the spatial discretization error, 
        but to the temporal resolution of the modes in~\eqref{eq:test2-beam}.
}
\label{fig:ex2-beam}
\end{figure}

We use~$N_t=500$ time elements. 
The results are shown in Figure~\ref{fig:ex2-beam}. 
The error decays root-exponentially, 
but much more slowly than for~$m=1$ with the same initial datum. 
Plotted against~$p_t^{1/(2\delta_0)}$, the errors lie, up to oscillations, 
on straight lines.
This is consistent with the temporal Gevrey index~$2\delta_0$ 
predicted by Theorem~\ref{th:tregmain}. 
The non-monotonic convergence displayed in Figure~\ref{fig:ex2-beam} is due to the time discretization.
Each mode in~\eqref{eq:test2-beam} oscillates in time with frequency which grows quadratically in~$k$. 
For fixed~$h_t$, a mode is approximated accurately only if~$p_t$ is large enough compared with~$k^2 h_t$,
as can be expected from temporal scale-resolution. 
Hence, the error decreases each time~$p_t$ becomes large enough to resolve one more mode, 
and it can slightly increase in between.

\subsubsection{Example 3. Combined data and \texorpdfstring{$p_{\bx}=p_t$}{px=pt}} 
\label{ex:3}
Let~$n=1$ and~$m=1$. 
Fix~$\delta_0,\delta_F>1$, $\sigma_0=1/(\delta_0-1)$, and~$\sigma_F=1/(\delta_F-1)$. 
We take
\begin{equation}\label{eq:test3}
	u_0=\varphi_{\sigma_0},\qquad v_0=0, \qquad
	F(x,t)=10\,\big(\varphi_{\sigma_F}(x)\,g_{\sigma_F}''(t)-\varphi_{\sigma_F}''(x)\,g_{\sigma_F}(t)\big),
\end{equation}
with~$\varphi_\sigma$ and~$g_\sigma$ as in~\eqref{eq:testA-phi-g}. 
By linearity, the exact solution is~$10\,\varphi_{\sigma_F}\, g_{\sigma_F}$ plus~\eqref{eq:test2-wave}.

In this example, we increase the polynomial degrees in space and time together, $p_{\bx}=p_t=p$, on fixed meshes with~$N_t=10$ and~$N_{\bx}=10$ elements, using $C^0$ piecewise polynomials in space, i.e., a spectral element method as in Corollary~\ref{cor:xtGs}. 
The solution satisfies~\eqref{eq:xtGsRg} with~$s=\max\{\delta_0,\delta_F\}$, and Corollary~\ref{cor:xtGs}, together with the Poincar\'e inequality, predicts the decay~$\text{exp}(-\beta p^{1/(\max\{\delta_0,\delta_F\})})
$.

\begin{figure}[h]
	\centering
	\includegraphics[width=\textwidth]{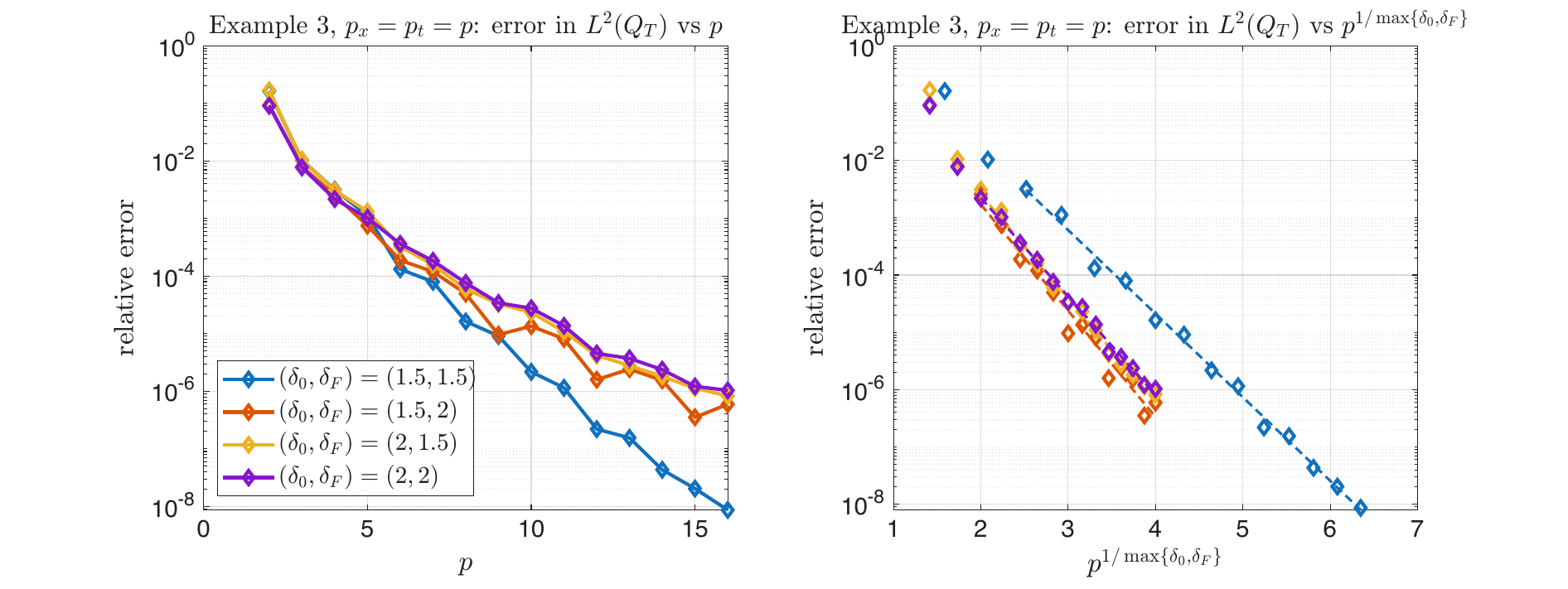}
	\caption{Example 3: 
        relative error in~$L^2(Q_T)$ for~$p_{\bx}=p_t=p$, $N_t=10$, and~$N_{\bx}=10$, 
        plotted versus~$p$ (left) and versus~$p^{1/\max\{\delta_0,\delta_F\}}$ (right). 
The dashed lines are least-squares fits as in Figure~\ref{fig:ex1}.}
	\label{fig:ex3}
\end{figure}

We consider pairs~$(\delta_0,\delta_F)\in\{1.5,2\}^2$ and~$p=2,\ldots,16$, 
see Figure~\ref{fig:ex3}. 
The errors for the three pairs with~$\max\{\delta_0,\delta_F\}=2$ 
are close to each other and decay more slowly than the error for~$(1.5,1.5)$. 
Plotted versus~$p^{1/\max\{\delta_0,\delta_F\}}$, 
all error curves are close to straight lines. 
This is in qualitative agreement with Corollary~\ref{cor:xtGs}, 
the decay rate is determined by the less regular datum.

\section{Conclusion and Extensions} \label{sec:extensions}

In this paper, we have established root-exponential convergence in time for a class of conforming space--time $hp$-discretizations of linear evolution equations that are second order in time, and derived abstract error bounds for fully discrete approximations incorporating general conforming spatial Galerkin discretizations. 
The analysis relies on Gevrey regularity in time which we establish by an elementary spectral argument.

The analysis presented in this work admits several extensions.
\begin{itemize}
	
\item \textbf{Generality of the convergence analysis.} 
The analysis extends without modification to settings 
in which assumption~\eqref{eq:20} remains valid.
	
\item \textbf{Spatially variable coefficients.}
Although we assumed constant coefficients in the divergence-form elliptic operator~$A$ when establishing the temporal regularity of solutions to~\eqref{eq:Evol}, this assumption is made for convenience only. The arguments extend to operators with spatially variable coefficients, in view of the regularity results in~\cite[Thm.~11.1.2]{LM3}.
	
\item \textbf{Boundary conditions.}
We have established a complete convergence proof, including the temporal regularity analysis, 
for homogeneous Dirichlet boundary conditions on~$\partial\Omega$. 
The corresponding temporal regularity for Neumann boundary conditions follows from~\cite[Thm.~11.1.2]{LM3}.

\item \textbf{Extensions to other wave operators.} 
Temporal regularity arguments similar to those developed for scalar spatial operators can be developed 
for elastic wave equations, 
as well as for the time-harmonic Maxwell operator $\varepsilon^{-1}\curl\bigl(\mu^{-1}\curl\,\cdot\,\bigr) $ 
(not covered in \cite{LM3}), 
acting on the divergence-free subspace 
$ \bigl\{\bv\in H_0(\mathrm{curl};\Omega): \operatorname{div}(\varepsilon\bv)=0\bigr\}$, 
as the argument of Appendix~\ref{sec:homog} only requires self-adjointness, 
a positive lower bound on the spectrum, and a stability estimate analogous to~\eqref{eq:20}.
	
\item \textbf{Boundary control problems.} The joint space--time Gevrey regularity considered in Section~\ref{sec:xtErrBd} is precisely the type of regularity needed to establish space--time Gevrey regularity of the backward solution arising in the boundary control problem in~\cite{GlowinskiLiLions1990}.

\end{itemize}

\section*{Statement on the use of AI}
The manuscript was conceived and written by the authors.
The numerical experiments were implemented with the assistance of 
Claude Opus 5.5 (Anthropic), 
starting from the code \cite{XTWavesExp} developed by the authors for \cite{FerrariPerugia2026}.
The proof of Proposition \ref{prop:expweight}  was generated by Claude Opus 5.5. 
The authors checked every step in detail. OpenAI GPT6-Astra was used to review the completed manuscript. 
This final review improved english, shortened one mathematical argument in the Appendix 
and otherwise did not change any of the major results or proofs. The authors verified all statements, proofs, code and numerical results, 
and take responsibility for the content of the publication.

\section*{Acknowledgments.}
MF is a member of the Gruppo Nazionale per il Calcolo Scientifico (GNCS) of the Istituto Nazionale di Alta Matematica (INdAM).

\bibliographystyle{plain}
\bibliography{references}

\appendix

\section{Proof of Gevrey Time-Regularity} \label{sec:4}

In this appendix, we prove Theorem~\ref{th:tregmain}. 
As anticipated in Remark~\ref{rem:LM3}, 
the result actually follows from the abstract regularity theory of \cite{LM3,Rodino1993}. 
Here we provide a self-contained, elementary argument for the problem at hand. 
To this end, we first establish stability estimates for 
$q$-fold compositions of the operator~$\L$ under the assumptions of Section~\ref{sec:modelpbl}.
\begin{lemma}[Stability estimate of~$\L^q$] \label{lem:12}
	There exists a constant~$C_{\L}>0$ that only depends on $\L$ such that
\begin{equation}\label{eq:20}
    \|\L^q u\|_{L^2(\Omega)} \le (C_{\L})^{q}\, \|u\|_{H^{2mq}(\Omega)} \qquad \text{for all $q \in \mathbb{N}$ and all $u \in C_0^\infty(\Omega)$.}
\end{equation}
\end{lemma}
\begin{proof}
We write explicitly 
\begin{equation*}
	\L u = \sum_{|\bgamma| \le 2m} a_{\bgamma} \partial^{\bgamma}_{\bx} u, 
\end{equation*}
where~$\bgamma$ is a multi-index of dimension~$n$ and~$a_{\bgamma} \in \R$ are constant coefficients. 
Since the coefficients are constant, $\L^q$ is itself a linear differential operator of order $2mq$ with constant coefficients. A repeated application gives
\begin{equation*}
	\L^q u = \sum_{|\bgamma_1| \le 2m} a_{\bgamma_1} \cdots \sum_{|\bgamma_q| \le 2m}  a_{\bgamma_q} \partial_{\bx}^{\bgamma_1 + \cdots + \bgamma_q} u.
\end{equation*}
Setting 
$\balpha := \bgamma_1 + \cdots + \bgamma_q \in \mathbb{N}_0^n$, 
one has $|\balpha| \le 2mq$ and 
hence $\|\partial_{\bx}^{\balpha} u\|_{L^2(\Omega)} \le \|u\|_{H^{2mq}(\Omega)}$. 
This, together with the triangle inequality, yields
\begin{equation*}
    \|\L^q u\|_{L^2(\Omega)} \le \|u\|_{H^{2mq}(\Omega)} \sum_{|\bgamma_1| \le 2m} |a_{\bgamma_1}| \cdots \sum_{|\bgamma_q| \le 2m} |a_{\bgamma_q}| = C_{\L}^q\, \|u\|_{H^{2mq}(\Omega)},
\end{equation*}
with $C_{\L} := \sum_{|\bgamma| \le 2m} |a_{\bgamma}|$, which gives \eqref{eq:20}.
\end{proof}
\begin{remark}[Constant coefficient assumption]\label{rem:constcoeff}
The assumption that $\L$ has constant coefficients is made to ensure the validity of estimate~\eqref{eq:20}. This bound plays a crucial role in the time regularity analysis of the weak solution of~\eqref{eq:2}. Our analysis extends with no modification to elliptic operators~$\L$ with non-constant coefficients depending only on the spatial variables, provided that~\eqref{eq:20} and the continuity property~\eqref{eq:cont} remain valid.
\end{remark}
In Section~\ref{sec:homog}, we consider the unforced case ($F=0$),
 and then extend the temporal Gevrey-regularity 
to Gevrey-regular forcing ($F \ne 0$) in Section~\ref{sec:inhomog}.
\subsection{Unforced Case} \label{sec:homog}
Let $U$ be a solution to the following weak problem: 
find $U \in L^2(0,T;H^m_0(\Omega)) \cap H^2(0,T;[H_0^m(\Omega)]')$ 
such that
\begin{equation} \label{eq:21}
\begin{cases}
    \displaystyle{\langle \partial_t^2 U(\cdot,t), w \rangle_{[H_0^m(\Omega)]' \times H_0^m(\Omega)} + \a(U(\cdot,t), w) = 0} & \quad \text{for all~} w \in H^m_0(\Omega), \, \text{a.e.~} t \in (0,T), \\
    \a( U(\cdot,0),  \psi) = \a( u_0, \psi)  & \quad \text{for all~} \psi \in H^m_0(\Omega), \\
    (\partial_t U(\cdot,0),z)_{L^2(\Omega)} = (v_0,z)_{L^2(\Omega)} & \quad \text{for all~} z \in L^2(\Omega). \\
\end{cases}
\end{equation}
The regularity of $U$ implies that $U \in H^1(0,T; L^2(\Omega))$ 
(see, e.g., \cite[Theorem 2.3, Page~15]{LionsMagenes1972}). 

\begin{theorem}[Gevrey time-regularity of solutions with vanishing source $F$]\label{th:timereg}
Assumption in~\eqref{eq:3} implies the following temporal solution regularity property: there exist constants~$d, C>0$ and $\ell_0 \in \mathbb{N}$ independent of~$T$ 
such that
\begin{equation} \label{eq:22}
    \| \partial_t^\ell U \|_{L^2(Q_T)} \le C \sqrt{T} d^{\ell} (\ell!)^{m\delta_0}
    \qquad \text{for all } \ell \ge \ell_0.
\end{equation}
\end{theorem}
\begin{proof} 
We split the proof into three steps.\smallskip
	
\noindent	
\emph{Step 1: Spectral expansion.}	
Consider the eigenvalue problem: 
find $(\varphi,\mu) \in H_0^m(\Omega) \times \mathbb{R}$, $\varphi\ne 0$, 
such that
\begin{equation*}
    \a( \varphi,  \psi) = \mu (\varphi,  \psi)_{L^2(\Omega)} \quad \text{for all~} \psi \in H_0^m(\Omega).
\end{equation*}
Since $\a(\cdot,\cdot)$ is bilinear, symmetric, continuous, and coercive, 
there exists a sequence of positive eigenvalues $\{\mu_j\}_{j \in \mathbb{N}}$ 
with $\mu_j \to +\infty$ whose associated eigenfunctions $\{\varphi_j\}_{j \in \mathbb{N}}$ 
form an orthonormal basis of $L^2(\Omega)$, 
which is orthogonal with respect to~$a(\cdot,\cdot)$ 
and complete in~$H_0^m(\Omega)$ (see, e.g. \cite[Th. 6.11]{Brezis2010}). 
In particular, $U$ admits the expansion
\begin{equation*}
U(\bx,t) = \sum_{j=1}^\infty u_j(t) \varphi_j(\bx) \quad \text{with convergence in~} 
L^2(0,T;H^m_0(\Omega)) \cap H^2(0,T;[H^m_0(\Omega)]').
\end{equation*}
Note that
\begin{equation*}
\partial_t^2 U(\bx,t) = \sum_{j=1}^\infty \partial_t^2 u_j(t) \varphi_j(\bx) \quad \text{with convergence in~} L^2(0,T;[H^m_0(\Omega)]'). 
\end{equation*}
For $k \in \mathbb{N}$, 
we test the three equations in~\eqref{eq:21} 
with eigenfunctions of spatial operator by choosing
$w = \varphi_k$, $\psi = \varphi_k$, and $z = \varphi_k$, 
respectively, 
and use the $L^2(\Omega)$-orthonormalization
$(\varphi_k,\varphi_l)_{L^2(\Omega)} = \delta_{kl}$ 
to deduce
\begin{equation*}
\begin{cases}
	\partial_t^2 u_k(t) + \mu_k u_k(t) = 0 & \text{for a.e.~} t \in (0,T),
	\\ u_k(0) = (u_0, \varphi_k)_{L^2(\Omega)} =: u_{0,k}, &
	\\ \partial_t u_k(0) = (v_0,\varphi_k)_{L^2(\Omega)}=:v_{0,k},
\end{cases}
\end{equation*}
where we have used the 
identity~$\langle \varphi_j, \varphi_k \rangle_{[H_0^m(\Omega)]' \times H_0^m(\Omega)} = \delta_j^k$, 
since we identify $\varphi_j \in [H_0^m(\Omega)]'$ with $v \mapsto (\varphi_j,v)_{L^2(\Omega)}$.
The unique solution of this system is
\begin{equation}\label{eq:uk}
    u_k(t) = \cos(\sqrt{\mu_k} t) u_{0,k} + \frac{\sin(\sqrt{\mu_k} t)}{\sqrt{\mu_k}}  v_{0,k}.
\end{equation}

In order to estimate~$ \| \partial_t^\ell U \|_{L^2(Q_T)}$, we start by observing that
\begin{equation*}
    \partial_t^\ell U(\bx,t) = \sum_{j=1}^\infty \partial_t^\ell u_j(t) \varphi_j(\bx),
\end{equation*}
where, 
taking into account~\eqref{eq:uk} and the identities
$$
\partial_t^\ell \cos(\omega t) = \omega^\ell \cos(\omega t + \frac{\ell \pi}{2}) \; \mbox{and}\;\;
\partial_t^\ell \sin(\omega t) = \omega^\ell \sin(\omega t + \frac{\ell \pi}{2}),
$$ 
we arrive at
\begin{equation*}
    \partial_t^\ell u_k(t) = (\sqrt{\mu_k})^\ell \Bigg[ \Big(u_{0,k} \cos\Bigl(\frac{\ell \pi}{2}\Bigr) + \frac{v_{0,k}}{\sqrt{\mu_k}} \sin\Bigl(\frac{\ell \pi}{2}\Bigr)\Big)  \cos(\sqrt{\mu_k} t)+ \Big(- u_{0,k} \sin\Bigl(\frac{\ell \pi}{2}\Bigr) + \frac{v_{0,k}}{\sqrt{\mu_k}} \cos\Bigl(\frac{\ell \pi}{2}\Bigr)\Big)  \sin(\sqrt{\mu_k} t) \Bigg].
\end{equation*}
Since, for $\ell\geq 1$ and for a.e. $t \in (0,T)$,
\begin{equation*}
    |\partial_t^\ell u_k(t)| \le 2(\sqrt{\mu_k})^\ell \Bigg(|u_{0,k}|  + \frac{|v_{0,k}|}{\sqrt{\mu_k}} \Bigg),
\end{equation*}
we get
\begin{equation*}
\| \partial_t^\ell u_k \|_{L^2(0,T)} 
\le 
2\sqrt{T} (\sqrt{\mu_k})^\ell \Bigg(|u_{0,k}|  + \frac{|v_{0,k}|}{\sqrt{\mu_k}} \Bigg).
\end{equation*}
By Parseval's identity, it follows that
\begin{equation} \label{eq:23}
	\| \partial_t^\ell U \|^2_{L^2(Q_T)} = \sum_{j=1}^\infty \| \partial_t^\ell u_j \|^2_{L^2(0,T)}  \le  4T \sum_{j=1}^\infty \mu_j^{\ell} \Bigg(|u_{0,j}|  + \frac{|v_{0,j}|}{\sqrt{\mu_j}} \Bigg)^2 \le  8T \sum_{j=1}^\infty \Big( \mu_j^{\ell}\, |u_{0,j}|^2 + \mu_j^{\ell-1}\, |v_{0,j}|^2 \Big).
\end{equation}

\noindent	
\emph{Step 2: Estimate of~$|u_{0,j}|$ and~$|v_{0,j}|$.}	
From the first equation in~\eqref{eq:1}, 
taking into account that~$u_0 \in C_0^\infty(\Omega)$, 
we obtain
\begin{equation*}
\begin{aligned}
u_{0,j} 
= \mu_j^{-1} \a(u_0,  \varphi_j) 
= \mu_j^{-1} (\L u_0, \varphi_j)_{L^2(\Omega)} 
=  \frac{1}{\mu_j^{2}}\a(\L u_0,  \varphi_j) 
= \frac{1}{\mu_j^{2}} (\L^2 u_0, \varphi_j)_{L^2(\Omega)}.
\end{aligned}
\end{equation*}
Iterating this argument and using the Cauchy--Schwarz inequality, we obtain
\begin{equation}\label{eq:u0}
\begin{aligned}
|u_{0,j}| = \frac{1}{\mu_j^{q}} |(\L^q u_0, \varphi_j)_{L^2(\Omega)}| 
\le 
\frac{1}{\mu_j^{q}} \| \L^q u_0 \|_{L^2(\Omega)} \qquad \text{for all $q \in \mathbb{N}$}.
\end{aligned}
\end{equation}
Similarly, 
we have
\begin{equation*}
	\begin{aligned}
	v_{0,j} = (v_0,\varphi_j)_{L^2(\Omega)} = \frac{1}{\mu_j} \a(v_0,  \varphi_j) = \frac{1}{\mu_j}(\L v_0, \varphi_j)_{L^2(\Omega)} =  \frac{1}{\mu_j^2}\a(\L v_0,  \varphi_j) = \frac{1}{\mu_j^2} (\L^2 v_0, \varphi_j)_{L^2(\Omega)},
	\end{aligned}
\end{equation*}
from which we deduce
\begin{equation}\label{eq:v0}
\begin{aligned}
|v_{0,j}| = \frac{1}{\mu_j^r} |(\L^r v_0, \varphi_j)_{L^2(\Omega)}| 
\le 
\frac{1}{\mu_j^r} \| \L^r v_0 \|_{L^2(\Omega)} \qquad \text{for all $r \in \mathbb{N}$}.
\end{aligned}
\end{equation}
Combining the stability estimate in~\eqref{eq:20} 
with the Gevrey regularity assumption~\eqref{eq:3}, 
we obtain
\begin{equation*}
\| \L^q u_0 \|_{L^2(\Omega)} \le C_{\L}^q \| u_0 \|_{H^{2mq}(\Omega)} 
\le 
C_{\L}^q \sum_{|\balpha| \le 2mq} \| \partial^{\balpha}_{\bx} u_0 \|_{L^2(\Omega)} 
\le 
C_{\L}^q C_0^{\mathcal{G}} \sum_{|\balpha| \le 2mq} d_0^{|\balpha|}(\balpha!)^{\delta_0}.
\end{equation*}
Using $\balpha! \le |\balpha|!$, 
$|\{\balpha \in \N_0^n : |\balpha|=\ell\}| \le 2^{\ell+n-1}$, 
and the monotonicity of $\ell \mapsto \hat d_0^\ell (\ell!)^{\delta_0}$ 
for $\ell \geq 1$ with $\widehat d_0 := \max\{1,d_0\}$, 
\begin{equation*}
\sum_{|\balpha| \le 2mq} d_0^{|\balpha|}(\balpha!)^{\delta_0} 
\le 
\sum_{|\balpha| \le 2mq} d_0^{|\balpha|}(|\balpha|!)^{\delta_0} 
\le 
\sum_{\ell=0}^{2mq} 2^{\ell+n-1} d_0^{\ell} (\ell!)^{\delta_0} 
\le 
2^n (2\widehat d_0\,)^{2mq}((2mq)!)^{\delta_0}.
\end{equation*}
Inserting these estimates into~\eqref{eq:u0}, we have
\begin{equation}\label{eq:u0new}
	|u_{0,j}| \le \frac{1}{\mu_j^{q}}\| \L^q u_0 \|_{L^2(\Omega)} 
                  \le \frac{1}{\mu_j^{q}} 2^n C_0^{\mathcal{G}} K_0^q((2mq)!)^{\delta_0},
\end{equation}
with $K_0 := C_{\L} (2\widehat d_0\,)^{2m}$. 
A similar bound can be derived for $\| \L^r v_0 \|_{L^2(\Omega)}$, which, inserted into~\eqref{eq:v0}, gives
\begin{equation}\label{eq:v0new}
	|v_{0,j}| \le \frac{1}{\mu_j^{r}} \| \L^r v_0 \|_{L^2(\Omega)} \le \frac{1}{\mu_j^{r}} 2^n C_0^{\mathcal{G}} K_0^r\, ((2mr)!)^{\delta_0}.
\end{equation}

\noindent	\emph{Step 3: Choice of~$q$ and~$r$} and conclusion.
Let~$\ell\ge 2$. Select
\begin{equation*}
	q := \Big\lceil \frac{\ell}{2} \Big\rceil, \qquad r := \Big\lceil \frac{\ell-1}{2} \Big\rceil.
\end{equation*}
These choices guarantee
\begin{equation} \label{eq:25bis}
	0 \le 2q - \ell \le 1, \quad 0 \le 1 + 2r - \ell \le 1, \quad 2mq \le m(1+\ell), \quad 2mr \le m\ell.
\end{equation}
We first bound the two sums on the right-hand side of~\eqref{eq:23}. 
Set $C_\mu:=\max\{1,\mu_1^{-1/2}\}$. 
Since $\mu_j\ge\mu_1>0$, by~\eqref{eq:25bis} we have
\begin{equation} \label{eq:new1}
	\mu_j^{\ell} = \mu_j^{-(2q-\ell)} \, \mu_j^{2q} \le \mu_1^{-(2q-\ell)} \mu_j^{2q} \le C_\mu^2\, \mu_j^{2q},
\end{equation}
and, analogously,
\begin{equation} \label{eq:new2}
	\mu_j^{\ell-1} = \mu_j^{-(1+2r-\ell)} \mu_j^{2r} \le \mu_1^{-(1+2r-\ell)} \mu_j^{2r} \le C_\mu^2\, \mu_j^{2r}.
\end{equation}
Moreover, from the identities in~\eqref{eq:u0} and~\eqref{eq:v0} and Parseval's identity, we have
\begin{equation} \label{eq:parseval}
	\sum_{j=1}^\infty \mu_j^{2q}\, |u_{0,j}|^2 = \| \L^q u_0 \|^2_{L^2(\Omega)},  \qquad  \sum_{j=1}^\infty \mu_j^{2r}\, |v_{0,j}|^2 = \| \L^r v_0 \|^2_{L^2(\Omega)}.
\end{equation}
Combining \eqref{eq:parseval} with \eqref{eq:new1} and \eqref{eq:new2}, we obtain
\begin{equation*}
\sum_{j=1}^\infty \mu_j^{\ell}\, |u_{0,j}|^2 \le C_\mu^2 \sum_{j=1}^\infty \mu_j^{2q}\, |u_{0,j}|^2 = C_\mu^2\, \| \L^q u_0 \|^2_{L^2(\Omega)}, \qquad 
\sum_{j=1}^\infty \mu_j^{\ell-1}\, |v_{0,j}|^2 \le C_\mu^2\, \| \L^r v_0 \|^2_{L^2(\Omega)}.
\end{equation*}
Inserting these two bounds into~\eqref{eq:23} gives
\begin{equation*}
	\| \partial_t^\ell U \|^2_{L^2(Q_T)} \le 8\, C_\mu^2\, T \Big( \| \L^q u_0 \|^2_{L^2(\Omega)} + \| \L^r v_0 \|^2_{L^2(\Omega)} \Big),
\end{equation*}
and hence
\begin{equation}\label{eq:estim_dlU}
\| \partial_t^\ell U \|_{L^2(Q_T)}  \le 2\sqrt{2}\, C_\mu \sqrt{T} \Big( \| \L^q u_0 \|_{L^2(\Omega)} + \| \L^r v_0 \|_{L^2(\Omega)} \Big).
\end{equation}
It remains to bound the right-hand side of~\eqref{eq:estim_dlU}. From~\eqref{eq:u0new} and~\eqref{eq:v0new}, we have
\begin{equation*}
	\| \L^q u_0 \|_{L^2(\Omega)} \le 2^n C_0^{\mathcal{G}} K_0^q\, ((2mq)!)^{\delta_0}, \qquad \| \L^r v_0 \|_{L^2(\Omega)} \le 2^n C_0^{\mathcal{G}} K_0^r\, ((2mr)!)^{\delta_0}.
\end{equation*}
Inserting these bounds into~\eqref{eq:estim_dlU} and using~\eqref{eq:25bis}, 
we deduce (using $\lesssim$ with a hidden constant independent of~$\ell$ and~$T$, 
and assuming without loss of generality~$K_0\ge1$)
\begin{equation*}
	\begin{aligned}
		\| \partial_t^\ell U \|_{L^2(Q_T)} 
              & \lesssim \sqrt{T} \Bigg(K_0^{q} ((2mq)!)^{\delta_0} + K_0^{r} ((2mr)!)^{\delta_0} \Bigg)
		\lesssim \sqrt{T} \Bigg(K_0^{ \frac{1}{2}+\frac{\ell}{2} } ( (m(1+\ell))! )^{\delta_0} 
                      + K_0^{\frac{\ell}{2}} ((m\ell)! )^{\delta_0} \Bigg)
		\\ & \le 2 \sqrt{T}\, K_0^{\frac{1}{2}} \, K_0^{\frac{\ell}{2}} \big((m(1+\ell))! \big)^{\delta_0}.
	\end{aligned}
\end{equation*}
Since the binomial coefficient $\binom{{m(1+\ell)}}{m\ell}$ is bounded above by~$2^{{m(1+\ell)}}$, 
$ \big(m(1+\ell)\big)! \le 2^{m}\, m!\; 2^{m\ell}\, (m\ell)!$.
The $m$-multinomial coefficient
$\binom{m\ell}{\ell,\ldots,\ell} = (m\ell)!/(\ell!)^m$ is bounded above by~$m^{m\ell}$.
Therefore $(m\ell)! \le m^{m\ell} (\ell!)^m$ and
\begin{equation*}
	\| \partial_t^\ell U \|_{L^2(Q_T)} \lesssim \sqrt{T}\, d^{\,\ell}\, (\ell!)^{m\delta_0}
	\qquad \text{with~} d := K_0^{1/2}\, (2m)^{m\delta_0},
\end{equation*}
where the constant hidden in $\lesssim$ is independent of~$\ell$,
which leads to \eqref{eq:22}.
\end{proof}

\subsection{Inhomogeneous Forcing $F\ne 0$} \label{sec:inhomog}
If in \eqref{eq:Evol} there is a nontrivial forcing $F(t)$, 
similar estimates hold. 
By superposition and the results in the preceding section, 
it suffices to consider $u_0=v_0=0$.

Let $U$ be a solution to the following weak problem: 
find $U \in L^2(0,T;H^m_0(\Omega)) \cap H^2(0,T;[H_0^m(\Omega)]')$ such that
\begin{equation} \label{eq:21tris}
\begin{cases}
    \displaystyle{\langle \partial_t^2 U(\cdot,t), w \rangle_{[H_0^m(\Omega)]' \times H_0^m(\Omega)} + \a(U(\cdot,t), w) = (F(\cdot,t),w)_{L^2(\Omega)}} & \quad \text{for all~} w \in H^m_0(\Omega), \, \text{a.e.~} t \in (0,T), \\
    \a( U(\cdot,0),  \psi) = 0  & \quad \text{for all~} \psi \in H^m_0(\Omega), \\
    (\partial_t U(\cdot,0),z)_{L^2(\Omega)} = 0 & \quad \text{for all~} z \in L^2(\Omega). 
\end{cases}
\end{equation}
\begin{theorem}[Gevrey time-regularity of solutions with vanishing initial data $u_0, v_0$]\label{th:timeregtris}
Assume that the forcing $F \in C_0^\infty(Q_T)$ 
admits the temporal Gevrey-regularity~\eqref{eq:gevF}, 
and let $U$ be the solution of~\eqref{eq:21tris}. 

Then, there exists $C>0$ independent of~$T$ such that
\begin{equation} \label{eq:22tris}
\| \partial_t^\ell U \|_{L^2(Q_T)} 
\le C \,T\sqrt{T} C_F^{\mathcal{G}} d_F^{\,\ell}(\ell!)^{\delta_F} \qquad \text{for all } \ell \in \N_0.
\end{equation}
\end{theorem}
\begin{proof} 
As in the proof of Theorem~\ref{th:timereg}, we expand $U(\bx,t) = \sum_{j=1}^{\infty} u_j(t)\varphi_j(\bx)$ and $F(\bx,t) = \sum_{j=1}^{\infty} f_j(t)\varphi_j(\bx)$, with $f_j(t) := (F(\cdot,t),\varphi_j)_{L^2(\Omega)}$. For every $k \in \N$, we obtain
\begin{equation*}
\begin{cases}
    \partial_t^2 u_k(t) + \mu_k u_k(t) = f_k(t) & \text{for a.e.~} t \in (0,T), \\
    u_k(0) = 0,& \\
    \partial_t u_k(0) = 0.
\end{cases}
\end{equation*}
The unique solution of this scalar initial value problem is
\begin{equation*}
    u_k(t) = \frac{1}{\sqrt{\mu_k}} \int_0^t \sin\big(\sqrt{\mu_k}\,(t-s)\big) f_k(s) \dd s.
\end{equation*}
Since $F \in C_0^\infty(Q_T)$, then for every~$k \in \N$, $f_k \in C^\infty([0,T])$ with $\partial_t^\ell f_k(0) = 0$ for all $\ell \in \N_0$. 
We claim that $\partial_t^j u_k(0) = 0$ for all $j \in \N_0$. 
This is readily verified for $j=0,1$. 
Differentiating the equation gives 
$\partial_t^{j+2}u_k(0) = \partial_t^j f_k(0) - \mu_k \partial_t^j u_k(0) = 0$, 
and the result follows by induction. 
Consequently, for every $\ell \in \N_0$, 
the function $w_k^\ell := \partial_t^\ell u_k$ satisfies
\begin{equation*}
\begin{cases}
    \partial_t^2 w_k^\ell(t) + \mu_k w_k^\ell(t) = \partial_t^\ell f_k(t) & \text{for a.e.~} t \in (0,T), \\
    w_k^\ell(0) = 0, & \\
    \partial_t w_k^\ell(0) = 0. &
\end{cases}
\end{equation*}
We deduce, for all $\ell \ge 0$,
\begin{equation*}
	\partial_t^\ell u_k(t) = \frac{1}{\sqrt{\mu_k}} \int_0^t \sin\big(\sqrt{\mu_k}\,(t-s)\big) \partial_s^\ell f_k(s)\, \dd s.
\end{equation*}
This latter implies
\begin{equation} \label{eq:uk2}
	\| \partial_t^\ell u_k \|_{L^2(0,T)} 
	\le \frac{T}{\sqrt{2\mu_k}} \|\partial_t^\ell f_k\|_{L^2(0,T)} 
	\le \frac{T}{\sqrt{2\mu_1}} \|\partial_t^\ell f_k\|_{L^2(0,T)}.
\end{equation}
By orthonormality, inequality~\eqref{eq:uk2}, and the assumption in~\eqref{eq:gevF}, we deduce
\begin{equation*}
	\| \partial_t^\ell U \|_{L^2(Q_T)}^2 
	= \sum_{j=1}^\infty \| \partial_t^\ell u_j \|_{L^2(0,T)}^2 \le \frac{T^2}{2\mu_1} \sum_{j=1}^\infty \| \partial_t^\ell f_j \|_{L^2(0,T)}^2 
	= \frac{T^2}{2\mu_1} \|\partial_t^\ell F\|_{L^2(Q_T)}^2 
	\le \frac{T^3}{2\mu_1} \big(C_F^{\mathcal{G}}\big)^2 d_F^{2\ell} 
	(\ell!)^{2\delta_F}.
\end{equation*}
By the coercivity in~\eqref{eq:1} and the Poincar\'e inequality, 
$\mu_1 \ge C_{\elll}/C_P^2$, with $C_P$ 
the constant in $\|v\|_{L^2(\Omega)} \le C_P |v|_{H^m(\Omega)}$ for $v \in H_0^m(\Omega)$, 
and we obtain the claim.
\end{proof}

\section{Auxiliary Results} \label{app:AuxRes}
\begin{proposition} \label{prop:a1}
Let $\alpha>1$, $d>0$, $p_t\in \N$, and $q \in \mathbb{Z}$, 
and set $c_q := 2+\max(-q,0)$. 
For integers~$0\le s\le p_t$, 
define
\begin{equation} \label{eq:a1}
f(s) := \frac{1}{p_t^{q}}\frac{(p_t-s)!}{(p_t+s)!} d^{2s} (s!)^{2\alpha}, \quad 
s^* := \left\lceil \left(\frac{p_t}{d}\right)^{1/\alpha} \right\rceil.
\end{equation}
Set
\begin{equation} \label{eq:a2}
	\kappa_0 := \frac{6}{5}, \quad \beta_0 := \frac{\alpha-\log(2\kappa_0)}{2}>0
\end{equation}
and
\begin{equation*}
	\gamma := \max\left(2, \left(\frac{4}{d}\right)^{\frac{\alpha}{\alpha-1}}, \frac{4}{d}, \left(\frac{\alpha}{\log\kappa_0}\right)^{\alpha}, \frac{1}{d}\left(\frac{2\alpha}{\beta_0}\right)^{\alpha},\; d\left(\frac{4\,c_q\,\alpha}{e\,\beta_0}\right)^{2\alpha}\right).
\end{equation*}
Then, for $p_t \ge \gamma d$, we have $1 < s^* \le p_t/2$ and
\begin{equation} \label{eq:a3}
	f(s^*) \le \exp(-\beta p_t^{1/\alpha}), \qquad \beta := \frac{\beta_0}{2}\, d^{-1/\alpha} > 0.
\end{equation}
\end{proposition}
\begin{proof}
Let $p_t$ such that $p_t \ge \gamma d$ and define $x := (p_t/d)^{1/\alpha}$, so that $x \le s^* \le x+1$. 
First, we show $s^* \in (1,p_t/2]$. Since $\gamma \ge 2$, 
we have $p_t \ge 2d$, hence $s^* \ge x \ge 2^{1/\alpha} > 1$. 
Since $\gamma \ge (4/d)^{\alpha/(\alpha-1)}$, we obtain
\begin{equation*}
p_t^{(\alpha-1)/\alpha} 
\ge \left(\gamma d\right)^{(\alpha-1)/\alpha} 
\ge \left(\left(\frac{4}{d}\right)^{\alpha/(\alpha-1)} d\right)^{(\alpha-1)/\alpha} 
= 4 d^{-1/\alpha},
\end{equation*}
which gives $x = p_t^{1/\alpha} d^{-1/\alpha} \le p_t/4$. 
Since $\gamma \ge 4/d$, we also have $1 \le p_t/4$. 
Combining, we deduce
\begin{equation} \label{eq:a4}
	s^* \le x+1 \le \frac{p_t}{4} + \frac{p_t}{4} = \frac{p_t}{2}.
\end{equation}
By \eqref{eq:a4}, for $1\le j \le 2s^*$ we have $p_t - s^* + j \ge p_t - s^* \ge p_t/2$, so that
\begin{equation} \label{eq:a5}
	\frac{(p_t-s^*)!}{(p_t+s^*)!} = \prod_{j=1}^{2s^*} \frac{1}{p_t-s^*+j} \le \left(\frac{2}{p_t}\right)^{2s^*}.
\end{equation}
For integer $n\ge1$, Stirling's approximation gives $n! \le en(n/e)^n$, hence
\begin{equation}\label{eq:a6}
	(s^*!)^{2\alpha} \le (es^*)^{2\alpha} e^{-2\alpha s^*} (s^*)^{2\alpha s^*}.
\end{equation}
Substituting \eqref{eq:a5} and \eqref{eq:a6} into \eqref{eq:a1}, we deduce
\begin{equation} \label{eq:a7}
	f(s^*) \le \frac{(e s^*)^{2\alpha}}{p_t^{q}} \left(\frac{2d}{p_t}\right)^{2s^*} e^{-2\alpha s^*} (s^*)^{2\alpha s^*} = \frac{(e s^*)^{2\alpha}}{p_t^{q}} \left(\frac{2d}{p_t} e^{-\alpha} (s^*)^{\alpha}\right)^{2s^*}.
\end{equation}
We have the inequality
\begin{equation} \label{eq:a8}
	(1+t)^{\alpha} \le e^{\alpha t},
\end{equation}
which follows from $1+t \le e^{t}$. Since $s^* \le x+1 = x(1+x^{-1})$, by \eqref{eq:a8} with $t=x^{-1}$,
\begin{equation} \label{eq:a9}
	(s^*)^\alpha \le x^\alpha (1+x^{-1})^\alpha \le x^\alpha e^{\alpha/x} = \frac{p_t}{d} e^{\alpha/x}.
\end{equation}
Since $\gamma \ge (\alpha/\log\kappa_0)^\alpha$, we get $x \ge \gamma^{1/\alpha} \ge \alpha/\log\kappa_0$, and thus $e^{\alpha/x}\le\kappa_0$ which with \eqref{eq:a9} gives
\begin{equation} \label{eq:a10}
	(s^*)^\alpha \le \frac{p_t}{d} \kappa_0.
\end{equation}
Combining \eqref{eq:a10} and \eqref{eq:a7} we get
\begin{equation} \label{eq:a11}
	f(s^*) \le \frac{(e s^*)^{2\alpha}}{p_t^{q}} \big(2\kappa_0 e^{-\alpha}\big)^{2s^*}.
\end{equation}
  From \eqref{eq:a2}, we have $(2\kappa_0 e^{-\alpha})^{2s^*} = e^{-4\beta_0 s^*} \le e^{-2\beta_0 s^*}$. Then, \eqref{eq:a11} reads
\begin{equation}\label{eq:a12}
	f(s^*) \le \frac{(e s^*)^{2\alpha}}{p_t^{q}} e^{-2\beta_0 s^*}.
\end{equation}
The map $s \mapsto (es)^{2\alpha}e^{-\beta_0 s}$ has its maximum over $s\ge1$ at $s=2\alpha/\beta_0>1$ (from \eqref{eq:a2}, we have $\beta_0 \in (0,\alpha/2)$), giving
\begin{equation*}
	M := \sup_{s\ge1} (es)^{2\alpha} e^{-\beta_0 s} = \left(\frac{2\alpha}{\beta_0}\right)^{2\alpha},
\end{equation*}
hence
\begin{equation*}
	(e s^*)^{2\alpha} e^{-2\beta_0 s^*} \le M e^{-\beta_0 s^*},
\end{equation*}
and \eqref{eq:a12} becomes
\begin{equation} \label{eq:a13}
	f(s^*) \le \frac{M}{p_t^{q}} e^{-\beta_0 s^*}.
\end{equation}
We claim that
\begin{equation}\label{eq:a13a}
\frac{M}{p_t^{q}}\, e^{-\frac{\beta_0}{2}s^*} \le 1, 
\qquad\text{or equivalently}\qquad 
\log M - q\log p_t \le \frac{\beta_0}{2}\,s^*.
\end{equation}
Since $\gamma \ge (2\alpha/\beta_0)^\alpha/d$, 
we have $p_t \ge \gamma d \ge (2\alpha/\beta_0)^\alpha = \sqrt{M}$, so $\log M \le 2\log p_t$ 
and therefore
\begin{equation*}
	\log M - q\log p_t \le \big(2+\max(-q,0)\big)\log p_t =: c_q \log p_t.
\end{equation*}
The inequality $\log y \le 1/(e\theta) y^{\theta}$, valid for all $y,\theta>0$ (the function $y\mapsto \log y - 1/(e\theta) y^\theta$ attains its maximum $0$ at $y=e^{1/\theta}$), applied with $y=p_t$ and $\theta = 1/(2\alpha)$, gives
\begin{equation}\label{eq:a13b}
	\log p_t \le \frac{2\alpha}{e}\,p_t^{1/(2\alpha)}.
\end{equation}
Since $\gamma \ge d\big(\frac{4c_q\alpha}{e\beta_0}\big)^{2\alpha}$, we have $p_t \ge \gamma d \ge d^2\big(\frac{4c_q\alpha}{e\beta_0}\big)^{2\alpha}$, that is,
\begin{equation*}
	p_t^{1/(2\alpha)} \ge \frac{4c_q\alpha}{e\,\beta_0}\,d^{1/\alpha}, \qquad\text{or equivalently}\qquad c_q\,\frac{2\alpha}{e} \le \frac{\beta_0}{2}\,d^{-1/\alpha}\,p_t^{1/(2\alpha)}.
\end{equation*}
Combining with \eqref{eq:a13b}, we deduce
\begin{equation*}
	c_q \log p_t \le \frac{\beta_0}{2}\,d^{-1/\alpha}\,p_t^{1/\alpha} \le \frac{\beta_0}{2}\,s^*,
\end{equation*}
where the last step uses $s^* \ge x = d^{-1/\alpha}p_t^{1/\alpha}$. This proves \eqref{eq:a13a}, and \eqref{eq:a13} becomes
\begin{equation}\label{eq:a14}
	f(s^*) \le e^{-\frac{\beta_0}{2} s^*}.
\end{equation}
Since $s^* \ge x = d^{-1/\alpha} p_t^{1/\alpha}$, inequality \eqref{eq:a14} yields \eqref{eq:a3}.
\end{proof}

\begin{proposition} \label{prop:bump}
For~$\sigma>0$, let
\begin{equation*}
	\psi_\sigma(s):=
	\begin{cases}
		\exp(-s^{-\sigma}), & s>0,
		\\ 0, & s\le 0.
	\end{cases}
\end{equation*}
Then, there exists~$d>0$ such that
\begin{equation}\label{eq:psi-gevrey}
	|\psi_\sigma^{(\ell)}(s)|\le d^{\,\ell}\,(\ell!)^{1+1/\sigma} \qquad\text{for all } s\in\R \text{ and } \ell\in\N_0.
\end{equation}
\end{proposition}
\begin{proof}
For~$s>0$, set~$u_\sigma(s):=s^{-\sigma}$, so that
\begin{equation}\label{eq:u-prop}
	s^{-\ell}=u_\sigma^{\ell/\sigma}(s), \qquad u_\sigma'(s)=-\sigma\,\frac{u_\sigma(s)}{s}.
\end{equation}
We claim that, for all~$\ell\in\N_0$,
\begin{equation}\label{eq:psi-der}
	\psi_\sigma^{(\ell)}(s)=s^{-\ell}\,Q_\ell(u_\sigma(s))\,e^{-u_\sigma(s)}, \qquad s>0,
\end{equation}
where~$Q_\ell$ is a polynomial of degree at most~$\ell$, defined by
\begin{equation} \label{eq:127}
	Q_0=1,\qquad
	Q_{\ell+1}(u)=-\ell\,Q_\ell(u)-\sigma u\,Q_\ell'(u)+\sigma u\,Q_\ell(u).
\end{equation}
For~$\ell=0$, \eqref{eq:psi-der} is the definition of~$\psi_\sigma$. If~\eqref{eq:psi-der} holds for some~$\ell$, then, by the product rule and~\eqref{eq:u-prop},
\begin{equation*}
	\begin{aligned}
		\psi_\sigma^{(\ell+1)}(s)
		&= -\ell s^{-\ell-1}Q_\ell(u_\sigma(s))e^{-u_\sigma(s)}
		+ s^{-\ell}\big(Q_\ell'(u_\sigma(s))-Q_\ell(u_\sigma(s))\big)e^{-u_\sigma(s)}\,u_\sigma'(s)\\
		&= s^{-(\ell+1)}\Big(-\ell\,Q_\ell(u_\sigma(s))-\sigma u_\sigma(s)\,Q_\ell'(u_\sigma(s))+\sigma u_\sigma(s)\,Q_\ell(u_\sigma(s))\Big)e^{-u_\sigma(s)}\\
		&= s^{-(\ell+1)}\,Q_{\ell+1}(u_\sigma(s))\,e^{-u_\sigma(s)}.
	\end{aligned}
\end{equation*}
Writing~$Q_\ell(u)=\sum_{j=0}^{\ell}a_{j,\ell}u^j$, from~\eqref{eq:psi-der} and~\eqref{eq:u-prop} we get
\begin{equation}\label{eq:psi-sum}
	|\psi_\sigma^{(\ell)}(s)|\le\sum_{j=0}^{\ell}|a_{j,\ell}|\,u_\sigma^{j+\ell/\sigma}(s)e^{-u_\sigma(s)}, \qquad s>0.
\end{equation}
For~$0\le j\le\ell$, let~$\alpha:=j+\ell/\sigma\le\ell(1+1/\sigma)$. Then, for all~$u>0$,
\begin{equation}\label{eq:term}
	u^{\alpha}e^{-u} \le\Big(\frac{\alpha}{e}\Big)^{\alpha} \le 2^{\alpha}\Big(\frac{j}{e}\Big)^{j}\Big(\frac{\ell}{\sigma e}\Big)^{\ell/\sigma} = 2^{\alpha}\Big(\frac{j}{e}\Big)^{j}\sigma^{-\ell/\sigma}\Big(\Big(\frac{\ell}{e}\Big)^{\ell}\Big)^{1/\sigma} \le 2^{\ell(1+1/\sigma)}\,\sigma^{-\ell/\sigma}\,j!\,(\ell!)^{1/\sigma}.
\end{equation}
In the first inequality, we have used that~$u\mapsto u^{\alpha}e^{-u}$ attains its maximum on~$(0,\infty)$ at~$u=\alpha$. In the second one, we have used the convexity of~$t\mapsto t\log t$ on~$[0,\infty)$, which gives~$\frac{x+y}{2}\log\frac{x+y}{2}\le\frac12(x\log x+y\log y)$, i.e., $(x+y)^{x+y}\le 2^{x+y}x^xy^y$, with~$x=j$ and~$y=\ell/\sigma$. In the last one, we have used~$(n/e)^n\le n!$, which follows from~$e^n=\sum_{k\ge0}n^k/k!\ge n^n/n!$, with~$n=j$ and~$n=\ell$. Inserting~\eqref{eq:term} into~\eqref{eq:psi-sum}, we obtain
\begin{equation}\label{eq:psi-N}
	|\psi_\sigma^{(\ell)}(s)|\le 2^{\ell(1+1/\sigma)}\,\sigma^{-\ell/\sigma}\,(\ell!)^{1/\sigma}\,N_\ell, \quad s>0,
	\qquad\text{with } N_\ell:=\sum_{j=0}^{\ell}|a_{j,\ell}|\,j!.
\end{equation}
It remains to estimate~$N_\ell$. Setting~$a_{j,\ell}:=0$ for~$j<0$ and~$j>\ell$, and comparing the coefficients of~$u^j$ in~\eqref{eq:127}, we get
\begin{equation*}
	a_{j,\ell+1}=-(\ell+\sigma j)\,a_{j,\ell}+\sigma\,a_{j-1,\ell}, \qquad j=0,\ldots,\ell+1 .
\end{equation*}
Since~$\ell+\sigma j\le(1+\sigma)\ell$ for~$j\le\ell$, this gives
\begin{equation*}
	\begin{aligned}
		N_{\ell+1} & \le \sum_{j=0}^{\ell}(\ell+\sigma j)\,|a_{j,\ell}|\,j! +\sigma\sum_{j=1}^{\ell+1}|a_{j-1,\ell}|\,j!
		\le (1+\sigma)\ell\,N_\ell+\sigma\sum_{i=0}^{\ell}(i+1)\,|a_{i,\ell}|\,i!
		\\ & \le \big((1+\sigma)\ell+\sigma(\ell+1)\big)N_\ell \le (1+2\sigma)(\ell+1)\,N_\ell .
	\end{aligned}
\end{equation*}
Since~$N_0=1$, by induction~$N_\ell\le(1+2\sigma)^{\ell}\,\ell!$ for all~$\ell\in\N_0$. 
Together with~\eqref{eq:psi-N}, this yields~\eqref{eq:psi-gevrey} for~$s>0$, with
\begin{equation*}
	d:=2^{1+1/\sigma}\,\sigma^{-1/\sigma}\,(1+2\sigma).
\end{equation*}
This establishes the assertion for $s>0$. For $s<0$, $\psi_\sigma(s) = 0$.
As $s\downarrow 0$, for every integer $\ell > 0$
$$
\lim_{s \downarrow 0} s^{-\ell} Q_{\ell}(s^{-\sigma}) \exp(-s^{-\sigma}) = 0 .
$$
This completes the proof.
\end{proof}

\end{document}